\documentclass[11pt,letterpaper,twoside]{article}
\usepackage[T1]{fontenc}
\usepackage[american]{babel}
\usepackage{lmodern}

\usepackage[letterpaper,textwidth=410pt,textheight=640pt,
  hcentering,vcentering,headheight=23pt,headsep=16pt,footskip=30pt]{geometry}
\usepackage[tbtags]{amsmath}
\usepackage{amssymb,amsthm,mathtools}
\usepackage{graphicx,xcolor,fancyhdr,needspace}
\usepackage[stretch=25,shrink=25]{microtype}
\usepackage[font=small,labelfont=bf,labelsep=period]{caption}
\usepackage[noadjust]{cite}
\usepackage{tikz}
\usetikzlibrary{arrows.meta,calc,positioning}
\definecolor{SteinBlue}{HTML}{005DCE}
\definecolor{SteinRed}{HTML}{D92525}
\definecolor{SteinGray}{HTML}{56616F}
\definecolor{SteinGrid}{HTML}{D8DEE7}
\usepackage[hyphens]{url}
\definecolor{SteinNavy}{HTML}{112F4B}
\definecolor{SteinLink}{HTML}{115BA0}
\definecolor{SteinSlate}{HTML}{42586B}
\definecolor{SteinRule}{HTML}{B5CBDC}
\usepackage[colorlinks=true,linktoc=all,linkcolor=SteinLink,
  citecolor=SteinLink,urlcolor=SteinLink,bookmarksopen=true,
  bookmarksopenlevel=1]{hyperref}
\hypersetup{
 pdftitle={An Exposition on Stein's Lp Inequality for the Vector of Riesz Transforms},
 pdfauthor={Rodrigo Ba\~nuelos and Adam Os\k{e}kowski}}

\renewcommand{\headrulewidth}{0.4pt}
\renewcommand{\headrule}{\hbox to\headwidth{\color{SteinRule}%
  \leaders\hrule height\headrulewidth\hfill}}
\AddToHook{env/tikzpicture/begin}{%
  \renewcommand{\normalsize}{\fontsize{10}{12}\selectfont}%
  \renewcommand{\small}{\fontsize{9}{11}\selectfont}%
  \renewcommand{\footnotesize}{\fontsize{8}{9.5}\selectfont}%
  \renewcommand{\scriptsize}{\fontsize{7}{8}\selectfont}}

\makeatletter
\renewcommand{\section}{\@startsection{section}{1}{0pt}%
  {-21pt plus 2pt minus 3pt}{10pt minus 2pt}%
  {\raggedright\Large\bfseries\boldmath\color{SteinNavy}}}
\renewcommand{\subsection}{\@startsection{subsection}{2}{0pt}%
  {-14pt plus 2pt minus 2pt}{6pt minus 1pt}%
  {\raggedright\large\bfseries\boldmath\color{SteinNavy}}}
\renewcommand{\subsubsection}{\@startsection{subsubsection}{3}{0pt}%
  {-12pt plus 2pt minus 2pt}{5pt minus 1pt}%
  {\raggedright\normalsize\bfseries\boldmath\color{SteinNavy}}}
\renewcommand{\@seccntformat}[1]{%
  \textcolor{SteinLink}{\csname the#1\endcsname.}\enspace}
\renewcommand{\l@section}[2]{%
  \addvspace{1.65pt}{\bfseries\@dottedtocline{1}{0em}{1.5em}{#1}{#2}}}
\renewcommand{\@dotsep}{3}
\renewcommand{\tableofcontents}{%
  \section*{\contentsname}%
  \begingroup
    \linespread{1}\fontsize{9.2}{9.18}\selectfont
    \color{SteinSlate}\@starttoc{toc}%
  \endgroup\clearpage}
\renewcommand{\@maketitle}{%
  \begingroup\centering
    {\bfseries\boldmath\color{SteinNavy}\fontsize{20}{23}\selectfont
      \@title\par}\vspace{11pt}%
    {\large\@author\par}\vspace{15pt}%
    {\color{SteinRule}\hrule height .5pt}%
  \endgroup\vspace{21pt}}
\makeatother
\renewenvironment{abstract}{%
  \begingroup
  {\centering\large\bfseries\color{SteinNavy}Abstract\par}\vspace{6pt}%
  \fontsize{11}{16.5}\selectfont\setlength{\parskip}{6pt}%
  \noindent\ignorespaces
}{\par\endgroup}
\newcommand{\proofoutline}[1]{%
  \subsection*{#1}\addcontentsline{toc}{subsection}{#1}}
\newcommand{\printauthor}[3]{%
  \par\medskip\noindent\textbf{#1}\par\nobreak
  \if\relax\detokenize{#2}\relax\else\noindent#2\par\nobreak\fi
  \noindent\href{mailto:#3}{\texttt{#3}}\par}

\numberwithin{equation}{section}
\newtheorem{theorem}{Theorem}[section]
\newtheorem{lemma}[theorem]{Lemma}
\newtheorem{proposition}[theorem]{Proposition}
\newtheorem{corollary}[theorem]{Corollary}
\theoremstyle{definition}
\newtheorem{remark}[theorem]{Remark}
\newtheorem*{unnumberedremark}{Remark}
\newtheorem{exercise}[theorem]{Exercise}
\theoremstyle{plain}
\newcommand{\R}{\mathbb R}

\newcommand{\T}{\mathbb T}
\newcommand{\E}{\mathbb E}
\newcommand{\Prob}{\mathbb P}
\newcommand{\RR}{\mathbf R}
\newcommand{\RT}{\mathbf R_{\T}}
\newcommand{\vsup}{S_*}
\newcommand{\dd}{\,\mathrm d}
\newcommand{\norm}[1]{\left\lVert#1\right\rVert}

\DeclareMathOperator{\tr}{tr}
\DeclareMathOperator{\Div}{div}
\renewcommand{\Re}{\operatorname{Re}}
\renewcommand{\Im}{\operatorname{Im}}
\newcommand{\arxivref}[1]{\href{https://arxiv.org/abs/#1}{arXiv:\,#1}}

\allowdisplaybreaks[2]
\title{An Exposition on Stein's $L^p$ Inequality\\for the Vector of Riesz Transforms}
\author{Rodrigo Ba\~nuelos and Adam Os\k{e}kowski}
\date{}
\makeatletter
\renewcommand{\tableofcontents}{%
  \section*{\textcolor{black}{\contentsname}}%
  \begingroup
    \normalsize
    \color{black}
    \hypersetup{linkcolor=black}
    \@starttoc{toc}%
  \endgroup}
\makeatother
\begin{document}
\maketitle
\thispagestyle{empty}

\begin{abstract}

Each Riesz transform on $\mathbb{R}^d$ has the same $L^p$ norm as the Hilbert transform on the line. What about the Euclidean length of the vector of all $d$ transforms? We review several proofs of Stein's dimension-free inequality and study its best constant $S_d(p)$ for real-valued functions.

We prove that $S_d(p)$ strictly exceeds the Pichorides constant $C_p$ for every $d\ge2$ and $1<p<\infty$, $p\ne2$. This inequality was also proved independently by Y. Huang and by K. Domelevo and S. Petermichl. For $1<p<2$, even the planar norm $S_2(p)$ exceeds $\sup_d S_d(p')$, where $p'=p/(p-1)$. The sharp constant in Davis's Brownian stopping-time inequality lies strictly between these two quantities.

For $p>2$ and $d\ge2$, $S_d(p)$ exceeds $C_p$ by less than $1.38\%$, and the difference tends to zero uniformly in $d$ as $p\to\infty$. When $p$ is a power of two, we obtain sharper bounds by adapting the classical argument based on Cotlar's identity. For $1<p<2$ we apply Burkholder's function directly to a harmonic gradient. With $p^*=\max\{p,p'\}$, we prove that $\sup_d S_d(p)<p^*-1$ for $4/3\le p<\infty$, $p\ne2$. In dimensions two and three we have $S_d(p)<p^*-1$ for all $1<p<\infty$, $p\ne2$.

The exact norm for $p\ne2$ remains unknown even in the plane. For rational $p\ge3$ we express $S_2(p)$ in terms of a single value of the discrete Hilbert transform. The input sequence comes from the Fourier series of the angular function of the least Bellman majorant. For $p=4$ we also give a limit formula for $S_2(4)^4$ in terms of the probabilistic discrete Hilbert transform.

This exposition updates the discussion of Stein's inequality in R. Ba\~nuelos' lecture notes "Cotlar martingale transforms and related singular integrals" (arXiv:2604.09365). We have tried to make the presentation of both the classical material and the new results as self-contained as possible.
\end{abstract}

\makeatletter
\begin{NoHyper}
\renewcommand{\@makefntext}[1]{\noindent#1}
\footnotetext{%
  }
\end{NoHyper}
\makeatother

\clearpage
\pdfbookmark[1]{Contents}{contents}
\tableofcontents

%


\section{Introduction}\label{sec:intro}\label{ch:introduction}

\subsection{Stein's inequality and the sharp-constant problem}

In $L^2(\R^d)$ the vector of Riesz transforms is an isometry.
Each coordinate also has norm one. Is the norm of the vector
still the same as that of a single coordinate in $L^p(\R^d)$?
If the two norms differ, how large can the difference be, and
what role does the dimension play?

For a real-valued function $f\in C_0^\infty(\R^d)$, the Riesz transforms
are the singular integrals
\begin{equation}\label{intro:kernel}
 R_jf(x)=b_d\,\operatorname{p.v.}\int_{\R^d}
       \frac{y_j}{|y|^{d+1}}f(x-y)\dd y,
 \qquad
 b_d=\frac{\Gamma((d+1)/2)}{\pi^{(d+1)/2}},\qquad 1\le j\le d.
\end{equation}
With the Fourier transform convention
$\widehat f(\xi)=\int_{\R^d}f(x)e^{-ix\cdot\xi}\dd x$, these operators
have the multipliers
\begin{equation}\label{intro:multiplier}
 \widehat{R_jf}(\xi)=-i\frac{\xi_j}{|\xi|}\widehat f(\xi).
\end{equation}
We write $\RR f=(R_1f,\ldots,R_df)$ and denote by $S_d(p)$ the best
constant in the inequality
\begin{equation}\label{intro:stein}
 \|\,|\RR f|\,\|_p=
 \left\|\left(\sum_{j=1}^d|R_jf|^2\right)^{1/2}\right\|_p
 \le S_d(p)\|f\|_p,\qquad 1<p<\infty.
\end{equation}
The norm on the left is the $L^p$ norm of the Euclidean length of
$\RR f$. Unless otherwise stated, all scalar functions in these notes
are real-valued. By density, the optimal constant is unchanged when
$f$ ranges over all of $L^p(\R^d)$.

Classical Calder\'on--Zygmund singular integral theory gives
$S_d(p)<\infty$ for every fixed $d$ and every $1<p<\infty$.
The dependence of the constant on the dimension is a separate question.
In his landmark 1983 paper~\cite{Stein}, Stein proved that
\begin{equation}\label{intro:dimension-free}
 \vsup(p):=\sup_{d\ge2}S_d(p)<\infty,
 \qquad 1<p<\infty.
\end{equation}
His proof uses dimension-free Littlewood--Paley inequalities.
Stein's theorem led to a variety of analytic and probabilistic proofs,
and to analogous questions for operators in other geometric settings.

The classical proofs suggest several ways to study the best
constant. The method of rotations brings us back to the Hilbert
transform. The stochastic representation leads to sharp
inequalities for martingales. We shall also use the differential
relations among the components of a harmonic gradient.

\subsection{The Pichorides constant and the vector-norm conjecture}

The one-dimensional operator provides both the first example and a
natural lower bound. When $d=1$, the Riesz transform is the Hilbert
transform $H$. Put
\[
 C_p=\cot\frac{\pi}{2p^*},\qquad
 p^*=\max\{p,p'\},\qquad p'=\frac p{p-1}.
\]
Pichorides~\cite{Pich} and, independently, B.~Cole (see~\cite{Gam}) proved that
$S_1(p)=\|H\|_{p\to p}=C_p$. Iwaniec and Martin~\cite{IM}
showed that every coordinate Riesz transform has the same norm,
\[
 \|R_j\|_{L^p(\R^d)\to L^p(\R^d)}=C_p.
\]
The upper estimate also follows from the orthogonal-martingale
inequalities of Ba\~nuelos and Wang~\cite{BW}. Consequently,
$S_d(p)\ge C_p$. Plancherel's theorem gives the exact identity
$S_d(2)=1$ in every dimension.

In~\cite[Problem~6]{Found} it was conjectured that the best
dimension-free constant in Stein's inequality is $C_p$.
Since $S_d(p)\ge C_p$, this amounts to asking whether
$S_d(p)=C_p$ for every $d$. By dimension reduction,
\begin{equation}\label{intro:monotonicity}
 C_p=S_1(p)\le S_2(p)\le S_d(p),\qquad d\ge2.
\end{equation}
Thus a strict inequality in the plane settles the question in
every higher dimension. We prove that $S_2(p)>C_p$ for every
$1<p<\infty$, $p\ne2$. This was also proved independently by
Y.~Huang (personal communication)~\cite{Separation} and by
K.~Domelevo and S.~Petermichl~\cite{DPVector}. We compare the
three proofs in Section~\ref{intro:related}.

How much larger than $C_p$ can the norm of the vector be?
For $p>2$ it exceeds $C_p$ by less than $1.38\%$ in every
dimension $d\ge2$. For $p$ sufficiently close to one, it exceeds
$C_p$ by more than $25\%$ even in the plane. We explain these
estimates in Sections~\ref{intro:numerical} and~\ref{intro:related}.

The operator $R_1+iR_2$ is often called
the complex Hilbert transform or the complex Riesz
transform (see~\cite{Cot} and the references therein).
Since for real-valued functions $f$ on $\R^2$ we have
\[
 |\RR f|=|R_1f+iR_2f|,
\]
$S_2(p)$ is also the norm of the complex Riesz transform
acting on real-valued functions. For estimates of powers
of this operator acting on complex-valued functions, see
Carbonaro, Dragi\v{c}evi\'c and Kova\v{c}~\cite{CDK}.
For consistency, we shall use the notation $\RR$ for the
vector of Riesz transforms in all dimensions, including
$d=2$.

For radial functions the conjecture with the Pichorides constant
holds for $p\ge3$, as shown by Ba\~nuelos and
Os\k{e}kowski~\cite[Theorem~1.1]{BOBessel}. The comparison between
the radial and unrestricted norms exhibits rather different
behavior as $p\downarrow1$ and as $p\to\infty$. We return
to this question in Section~\ref{sec:radial}.

\subsection{Earlier estimates and geometric extensions}

Probabilistic square functions play a central role in
Meyer's treatment of Riesz transforms in Gaussian space~\cite{Meyer}
and in Bennett's proof of the Euclidean estimates~\cite{Bennett}.
The stochastic integral representation of Gundy and Varopoulos~\cite{GV} led to a
martingale-transform proof~\cite{Ban86}. Duoandikoetxea and Rubio de
Francia~\cite{DR} used the Calder\'on--Zygmund method of
rotations~\cite{CZ}. The correct orders at both one and infinity were
obtained in~\cite{Ban88} through an exponential martingale and a
vector-valued good-$\lambda$ inequality. Burkholder's sharp
inequalities~\cite{Bur} led to the explicit estimate
\[
 \vsup(p)\le2(p^*-1),
\]
for all $1<p<\infty$, as in~\cite[Corollary~4.5]{BW}.
Dragi\v{c}evi\'c and
Volberg~\cite[Corollary~0.2]{DV} gave a Bellman-function proof of a dimension-free
Littlewood--Paley estimate which yields the same bound. See also~\cite{BO}.

For $p\ge2$, Pisier's projection onto the first Wiener
chaos~\cite{Pis} gives the bound $\sqrt{\pi/2}\,C_p$.
The Gaussian form of the rotations argument
(see~\cite{DR} and~\cite[(2.23) and Remark~2.3]{DGM}) yields
\begin{equation}\label{intro:gaussian-bound}
 \vsup(p)\le\sqrt{\frac\pi2}\,\|G\|_{L^{p'}(\gamma)}\,C_p,
 \qquad p\ge2,
\end{equation}
where $G(s)=s$ on the real line equipped with standard Gaussian
probability measure $\gamma$. In particular,
$\vsup(p)/C_p\to1$ as $p\to\infty$.
These arguments and their relation to Cotlar's identity are discussed
in~\cite{Cot}. In Section~\ref{classic:rotations} we first
replace Gaussian measure in Pisier's argument by normalized surface
measure on the sphere. We then obtain a sharper estimate for $d\ge2$ and
$p\ne2$ by applying the method of rotations to the adjoint.
We also show why a fixed radius gives the best bound in each of
these two averaging arguments.

The Euclidean theory belongs to a broader study of Riesz transforms
associated with differential operators and diffusion semigroups.
Bakry~\cite{Bakry1987} established fundamental estimates on complete
Riemannian manifolds under a lower bound on curvature. For a weighted
manifold the relevant quantity is the Bakry--\'Emery Ricci tensor.
When the lower bound is negative, the appropriate statements generally
involve a spectral shift of the operator. Ba\~nuelos and
Os\k{e}kowski~\cite{BO} obtained explicit estimates through sharp
martingale inequalities, with applications to manifolds, Lie groups,
spheres, and Gaussian space. Carbonaro and Dragi\v{c}evi\'c~\cite{CDBakry}
gave an analytic approach through Bellman functions and bilinear
embeddings.

The projection framework of Ba\~nuelos and Baudoin~\cite{BBManifolds}
also treats classes of operators on manifolds, including second-order
Riesz transforms. More recently, Domelevo, Petermichl, and
\v{S}kreb~\cite{DPSparse} developed continuous-time sparse domination
for the Bakry--Riesz vector. Their results include dimension-free
weighted estimates in the nonnegative-curvature setting. The
hypotheses and operators in these statements differ, and the improved
Euclidean constants proved below are not asserted in these settings.
The method of rotations uses Euclidean symmetry. Stochastic
representations and semigroup arguments can remain available
in other geometric settings.

\subsection{Main results}

For each coordinate the equality of the norms at $p$ and $p'$
follows by duality. For the vector, the adjoint maps vector-valued
functions to scalar functions, and duality no longer gives this
equality. Our first theorem shows that the two norms are in fact
different. Our second theorem gives dimension-free upper bounds,
which we sharpen at powers of two in our third theorem.

To specify the comparison constant for $1<p<2$, we recall
Davis's classical inequality. Let $z_p$ be the positive zero
of the parabolic cylinder function $D_p$. On a probability
space with probability measure $\Prob$, let $(B_t)_{t\ge0}$ be
a standard real Brownian motion starting at zero.
Davis~\cite{Davis} proved that
\begin{equation}\label{intro:davis}
 \|\sqrt\tau\|_{L^p(\Prob)}
 \le\frac1{z_p}\|B_\tau\|_{L^p(\Prob)}
\end{equation}
for every stopping time $\tau$ of $(B_t)_{t\ge0}$ with
$\sqrt\tau\in L^p(\Prob)$, and that $1/z_p$ is optimal.
In the same range of exponents,
Os\k{e}kowski~\cite[Theorem~1.4]{Ose}
obtained the corresponding inequality, with the same sharp
constant, for Hilbert-space-valued orthogonal martingales
under differential subordination. We recall the integral
representations and basic properties of the Davis function in
Section~\ref{strict:davis} and use them again in Section~\ref{ch:below}.

\begin{theorem}\label{thm:strict}
For $d\ge2$ and $1<p<\infty$, $p\ne2$, we have
\[
 C_p<S_2(p)\le S_d(p).
\]
Moreover, for $1<p<2$,
\begin{equation}\label{intro:below}
 C_p<S_2(p')\le\vsup(p')<\frac1{z_p}<S_2(p)\le S_d(p).
\end{equation}
\end{theorem}

Thus, for $1<p<2$, even the planar norm at $p$ exceeds the
norm at $p'$ in every dimension. In particular, $S_d(p)$ cannot
be a function of $p^*$ alone for any fixed $d\ge2$. It is perhaps
surprising that Davis's constant should enter here. The lower bound
$1/z_p<S_2(p)$ follows from a periodic Bellman function and a
cubic test on $\T^2$, without invoking Davis's martingale inequality.

\begin{theorem}\label{thm:upper}
For $2<p<\infty$ we have
\[
 \vsup(p)<\min\left\{\sqrt{\frac{37}{36}}\,C_p,\ p-1,\ \frac{2p}{\pi}\right\}.
\]
For $1<p<2$ we have
\[
 \vsup(p)<\frac{3}{2(p-1)}.
\]
\end{theorem}

Can the factor $2$ in the estimate of Ba\~nuelos and
Wang~\cite[Corollary~4.5]{BW} be removed? Above two,
Theorem~\ref{thm:upper} answers this question. Below two, the proof
gives more than the stated estimate in a substantial part of the range.

\begin{corollary}\label{cor:strict-bw}
For $4/3\le p<\infty$, $p\ne2$, we have
\[
 \vsup(p)<p^*-1.
\]
In dimensions $d=2,3$ we have $S_d(p)<p^*-1$ for every
$1<p<\infty$, $p\ne2$.
\end{corollary}

\begin{proof}
For $p>2$ this follows from Theorem~\ref{thm:upper}.
For $4/3\le p<2$, Proposition~\ref{bur:result} gives
$\vsup(p)<1/(p-1)=p^*-1$. The same proposition gives
$S_3(p)<1/(p-1)$ for all $1<p<2$, and $S_2(p)\le S_3(p)$.
\end{proof}

\begin{remark}\label{rem:continuous-square}
The strict inequality $z_p>p-1$ proved in
Section~\ref{below:davis} has a probabilistic interpretation.
For $1<p<2$, Burkholder~\cite[Theorem~3.1 and~(4.1)]{Bur88}
proved the sharp square function inequality
\[
 (p-1)\big\|[M]_\infty^{1/2}\big\|_p\le\|M_\infty\|_p
\]
for real-valued $L^p$-bounded martingales $M$ with right-continuous
paths and $M_0=0$. If we restrict attention to martingales with
continuous paths, the sharp constant on the left increases from
$p-1$ to $z_p$. This follows from Davis's inequality~\eqref{intro:davis}
and the representation of continuous martingales as time changes
of Brownian motion. Sharpness follows by taking stopped Brownian
motions~\cite{Davis}. In Section~\ref{bur:section} we use the function
from Burkholder's proof of the martingale transform inequality
directly on the harmonic gradient associated with $f$.
\end{remark}

Can we improve the estimate in Theorem~\ref{thm:upper} at
powers of two? Recall that, starting with the $L^2$ isometry,
Cotlar's identity gives the sharp Hilbert transform constants
by the recursion
\[
 C_{2p}=C_p+\sqrt{1+C_p^2},\qquad p\ge2.
\]
As we explain in Section~\ref{prelimx:cotlar}, the key step
is to square $Hf+if$. For the Riesz vector we square instead
the analytic functions whose real parts enter the construction
of our majorant. To state the improvement, write
$\Lambda_p=C_p\sqrt{1+\delta_p}$ for the upper bound in
Proposition~\ref{analytic:main}, where $\delta_p$ is given
by~\eqref{riesz:analytic-delta}.

\begin{theorem}\label{thm:dyadic}
Let $p=2^j$, $j\ge2$, and let $c_p$ be the constant determined
by~\eqref{dy:lengths}--\eqref{dy:stretch}. For $d\ge2$ and every
real-valued $f\in L^p(\R^d)$,
\begin{equation}\label{intro:dyadic}
 \norm{c_p^{-2}|\RR f|^2-f^2}_{p/2}
 \le 2C_{p/2}C_p\|f\|_p^2 .
\end{equation}
Moreover,
\begin{equation}\label{intro:dyadic-norm}
 S_d(p)\le\vsup(p)\le c_p C_p
 <\min\left\{\Lambda_p,\sqrt{\frac{145}{144}}\,C_p\right\}.
\end{equation}
\end{theorem}

As in the scalar case, $2C_{p/2}C_p=C_p^2-1$. The largest
factor occurs at $p=4$. The first three values of $c_p$, for
$p=4,8,16$, are approximately $1.003336$, $1.002131$ and
$1.000941$, respectively. In Section~\ref{ch:cotlar} we construct
$c_p$ geometrically and derive~\eqref{intro:dyadic} from the
stronger estimate~\eqref{sq:shift} for the positive part
$\big(c_p^{-2}|\RR f|^2-2f^2\big)_+$.

\begin{unnumberedremark}
We record without proof that the factor $\sqrt{37/36}$ in
Theorem~\ref{thm:upper} can be reduced to $\sqrt{129/128}$ for
all $p>2$. For $2<p\le8$ the argument uses an additional
polynomial majorant and several lengthy polynomial verifications.
For $p\ge8$ one can use the trial coefficient $a=2$
in~\eqref{analytic:trial-coefficient}. None of the results
in these notes depends on this refinement.
\end{unnumberedremark}

How might one determine $S_2(p)$ exactly? In
Section~\ref{sec:discrete} we return to the Bellman function
used to prove Theorem~\ref{thm:strict}. For $p\ge3$, the first
positive zero of its angular function determines $S_2(p)$,
just as the first positive zero of $\cos(p\theta)$ determines
$C_p$. Evaluating the angular function at $\theta=\pi/(2p)$
gives a formula for $S_2(p)^p-C_p^p$. For rational $p\ge3$,
the Fourier series of the angular function leads to a single
value of the discrete Hilbert transform of a sequence
$b\in\ell^2(\mathbb Z)$.
For example, at $p=4$, Proposition~\ref{prop:angular-dht} gives
\[
 S_2(4)^4=C_4^4+\pi C_4^2(H_{\rm dis}b)(2).
\]
The problem is to evaluate $(H_{\rm dis}b)(2)$ independently
of the unknown norm. The representation in higher dimensions
is discussed in Remark~\ref{rem:angular-dimension}.

For the history of the discrete Hilbert transform, see Ba\~nuelos
and Kwa\'snicki~\cite{BKdiscrete} and the references therein.
In Subsection~\ref{sec:angular-probabilistic} we use their probabilistic
discrete Hilbert transform to obtain a limit formula for $S_2(4)^4$.
For the angular measure $\mu$ of Subsection~\ref{sec:dht-formula},
$(H_{\rm dis}b)(2)$ gives twice the mass of $\cos(4t)\dd\mu(t)$ on
$[0,\pi/8]$. The rate of convergence also gives its second moment.

\subsection{Numerical bounds and asymptotic behavior}\label{intro:numerical}

For $p>2$, the factor $\sqrt{37/36}$ in Theorem~\ref{thm:upper}
gives the estimate of $1.38\%$ mentioned earlier. For $1<p<2$
we compare both the dimension-free bound and the sharper planar
estimate of Proposition~\ref{plan:result} with $C_p$. In the
plane we need to compare Davis's constant $1/z_p$ with $C_p$.
The best uniform bound for $1/(z_p C_p)$ is $\sqrt{\pi/2}$,
as follows from the next inequality and~\eqref{low:zero}
as $p\downarrow1$.

\Needspace{5\baselineskip}
Let $\gamma_p$ be the $L^p$ norm of a standard real Gaussian
random variable, so $\gamma_1=\sqrt{2/\pi}$ and $\gamma_2=1$.
For $1<p<2$, Davis's constant satisfies
\begin{equation}\label{intro:davis-gaussian-comparison}
 \frac1{z_p}\le\frac{C_p}{\gamma_p}
 <\sqrt{\frac\pi2}\,C_p.
\end{equation}
Indeed, let $(B_t)_{t\ge0}$ be the Brownian motion in
\eqref{intro:davis} and let $(W_t)_{t\ge0}$ be an independent
standard real Brownian motion starting at zero. Let $\tau$ be a
stopping time for the natural filtration of $(B_t)_{t\ge0}$ with
$\sqrt{\tau}\in L^p$. Here $W_\tau$ is the value of the second
Brownian motion at the time $\tau$ determined by the first.
Conditionally on the path $(B_s)_{s\ge0}$, the random variable
$W_\tau$ is Gaussian with mean zero and variance $\tau$. Thus
\[
 \E\big[|W_\tau|^p\mid\sigma(B_s:s\ge0)\big]
 =\gamma_p^p\,\tau^{p/2}.
\]
The stopped martingales $(B_{t\wedge\tau})_{t\ge0}$ and
$(W_{t\wedge\tau})_{t\ge0}$ are orthogonal and both have
quadratic variation $t\wedge\tau$. The scalar orthogonal
martingale inequality~\cite{BW,Ose} therefore gives
\[
 \gamma_p\|\sqrt\tau\|_p=\|W_\tau\|_p\le C_p\|B_\tau\|_p .
\]
The optimality of the Davis constant
in~\eqref{intro:davis} gives the first inequality
in~\eqref{intro:davis-gaussian-comparison}. The second follows
from $\gamma_p>\gamma_1=\sqrt{2/\pi}$.

For $1<p<2$ put $t=\pi(p-1)/(2p)$. Since $\sin t\le t$ and
$\cos t\ge1-2t/\pi$, we have $C_p=\cot t\ge2/(\pi(p-1))$.
Theorem~\ref{thm:upper} now gives $\vsup(p)<(3\pi/4)C_p$.
In the plane, Proposition~\ref{plan:result} and
\eqref{intro:davis-gaussian-comparison} give
$S_2(p)<9\sqrt{\pi/130}\,C_p$. Rounding these two factors
and $\sqrt{37/36}$ upwards gives the following estimates.

\begin{corollary}\label{cor:numerical-upper}
The dimension-free constant satisfies
\[
 \vsup(p)<
 \begin{cases}
  2.3562\,C_p,&1<p<2,\\
  1.0138\,C_p,&2<p<\infty.
 \end{cases}
\]
In the plane, the estimate below two improves to
\[
 S_2(p)<1.3991\,C_p,\qquad 1<p<2.
\]
\end{corollary}

Near two the dependence on $p$ gives more information.
Theorem~\ref{thm:strict} and Proposition~\ref{plan:result} give
\begin{equation}\label{intro:planar-davis}
 1<z_pS_2(p)\le\sqrt{1+\frac{16}{65}(2-p)},\qquad 1<p<2 .
\end{equation}
In particular $z_p S_2(p)\to1$ as $p\uparrow2$.
For the comparison with $C_p$, Corollary~\ref{cor:strict-bw}
gives directly
\begin{equation}\label{intro:dimension-free-near-two}
 1\le\frac{S_2(p)}{C_p}\le\frac{\vsup(p)}{C_p}
 <\frac1{(p-1)C_p},\qquad 4/3\le p<2 .
\end{equation}
The right-hand side tends to one as $p\uparrow2$.

As $p\to\infty$, the classical Gaussian estimate
\eqref{intro:gaussian-bound} already gives $S_d(p)/C_p\to1$
uniformly in $d$. Theorems~\ref{thm:strict} and~\ref{thm:upper}
give more. The difference itself tends to zero. Indeed, since
$C_p=\cot(\pi/(2p))$ for $p>2$, we have, for every $d\ge2$,
\[
 0<S_d(p)-C_p\le\vsup(p)-C_p
 <\frac{2p}{\pi}-C_p
 =\frac{\pi}{6p}+O(p^{-3})\qquad (p\to\infty).
\]
In particular, $2/\pi$ is the best possible coefficient in an
estimate $S_d(p)\le Ap$ for all $p\ge2$, even in a fixed dimension.
We return to the endpoints and the one-sided derivatives at two
in Section~\ref{sec:endpoint-ratio}.

\subsection{Related lower bounds and the martingale motivation}
\label{intro:related}

Our proof of the strict lower bound, like those of
Huang~\cite{Separation} and Domelevo and Petermichl~\cite{DPVector},
uses a periodic Bellman function. Assuming that $C_p$ is an upper
bound, Domelevo and Petermichl identify the Bellman function on a
cone and contradict its mean inequality by a two-dimensional
perturbation. For $p>2$ all three proofs use closely related
analytic powers and perturb a one-dimensional function in a
transverse direction. The contradiction comes from the sign of
a second variation. In Section~\ref{strict:above} we use the
elementary trigonometric argument in both papers to verify the
sign at the endpoint.

For $1<p<2$, Huang tests complex powers on three frequencies which,
after rescaling, form an equilateral triangle. Domelevo and Petermichl
use the frequencies $(1,0)$, $(0,1)$, and $(1,1)$ to contradict the
complex-power inequality forced by the hypothetical bound $C_p$.
In our proof, increments perpendicular to the current vector
lead to the Davis differential inequality. Comparison with the
Davis function gives $S_2(p)\ge1/z_p$. A further cubic test
rules out equality. The comparison with $\vsup(p')$ is completed
in Section~\ref{strict:comparison}.

How large a gap do these arguments give near one?
Huang's estimate yields
\[
 \liminf_{p\downarrow1}\frac{S_2(p)}{C_p}
 \ge1+\frac{\sqrt6}{72\pi}\approx1.01083.
\]
Dimension monotonicity gives the same lower bound in each higher
dimension. The quantitative comparison with $1/z_p$ in
Proposition~\ref{low:quantitative-prop} gives
\[
 \liminf_{p\downarrow1}\inf_{d\ge2}\frac{S_d(p)}{C_p}
 >\sqrt{\frac\pi2}\approx1.25331.
\]
We give the more precise estimate in Section~\ref{sec:endpoint-ratio}.
Near $p=2$, both Huang's argument and ours give a positive
lower bound for
$(S_d(p)-C_p)/|p-2|$, uniformly in the dimension.

The estimate $S_d(p)\le\sqrt d\,C_p$ for $p\ge2$, discussed
in~\cite[(5.41)]{Cot}, motivated the study of sharp inequalities
for isotropic martingales in~\cite{IsotropicNote}. In turn, the
construction of the majorants in that paper suggested our approach
to the upper bounds for $p>2$. We explain the martingale question
in Section~\ref{classic:martingales} and the role of the harmonic
functions in Remark~\ref{rem:isotropic-motivation}.

\Needspace{6\baselineskip}
\subsection{Organization of the paper}

We begin in Section~\ref{ch:tools} with the Hilbert transform
and Cotlar's identity. Two facts about the Riesz transforms
will be used throughout the paper. For the lower bounds we
pass from $\R^2$ to the torus $\T^2$
(Section~\ref{strict:reduction}). For the upper bounds we use
the fact that the Poisson extensions of $f$ and $\RR f$ are
the components of a harmonic gradient
(Section~\ref{prelim:poisson}). In Section~\ref{ch:classical}
we review the classical proofs of Stein's inequality and obtain
an improved estimate by applying the method of rotations to
the adjoint of $\RR$.

The proofs of the main results begin in Section~\ref{ch:lower}.
For ease of reference we indicate where each part is proved.

\begin{center}
\begin{tabular}{@{}p{.68\linewidth}l@{}}
\hline
Result & Proof\\
\hline
Strict lower bounds in Theorem~\ref{thm:strict}
 & Sections~\ref{strict:above} and~\ref{strict:below}\\
Theorem~\ref{thm:upper} and Corollary~\ref{cor:strict-bw} for $1<p<2$
 & Section~\ref{bur:section}\\
Theorem~\ref{thm:upper} for $p>2$
 & Section~\ref{sec:analytic}\\
Theorem~\ref{thm:dyadic} at powers of two
 & Section~\ref{ch:cotlar}\\
The inequality $\vsup(p')<1/z_p$ in Theorem~\ref{thm:strict}
 & Section~\ref{strict:comparison}\\
\hline
\end{tabular}
\end{center}

The analytic upper bounds have a common starting point.
After the martingale argument in Sections~\ref{below:davis}--\ref{upper:projection},
we give a differential criterion in Section~\ref{belowcrit:section}.
Below two we apply it first to the Davis function in the plane
and then to Burkholder's function in arbitrary dimension.
Above two we use the same criterion with a modification of
Pichorides' function. At powers of two, Cotlar's construction
suggests how to improve this choice.

In Section~\ref{strict:comparison} we bring together the estimates
of Sections~\ref{ch:lower} and~\ref{ch:analytic} to complete the
proof of Theorem~\ref{thm:strict}. The rest of
Section~\ref{ch:comparisons} deals with endpoint behavior, radial
functions, geometric extensions and open questions. Finally, in
Section~\ref{sec:discrete} we return to the Bellman function of
Section~\ref{strict:bellman} to derive the discrete Hilbert transform
formula and its probabilistic counterpart for $p=4$.

\section{The Hilbert transform and preliminary tools}\label{sec:preliminaries}\label{ch:tools}

The sharp Hilbert transform norm $C_p$ plays two roles. It is the
norm of each coordinate Riesz transform, and the scalar proof at
powers of two suggests how to approach the full vector in arbitrary dimension.
We begin with these connections. We then develop the transference
argument for the lower bounds and the harmonic-gradient identities
for the upper bounds.

\subsection{The scalar model and its sharp constant}\label{prelimx:hilbert}

For a real-valued function $f\in C_0^\infty(\R)$, define
\[
 Hf(x)=\frac1\pi\operatorname{p.v.}\int_{\R}\frac{f(x-t)}{t}\dd t.
\]
With the Fourier convention in Section~\ref{sec:intro}, its multiplier is
$-i\operatorname{sgn}\xi$. Thus $H^2=-I$ on $L^2(\R)$, and $H$ is an
isometry there. Calder\'on--Zygmund theory gives boundedness on
$L^p$ for $1<p<\infty$. The sharp estimate is due to
Pichorides~\cite{Pich} and, independently, to Cole (see~\cite{Gam}).

\begin{theorem}\label{prelimx:pichorides}
For $1<p<\infty$ and real-valued $f\in L^p(\R)$,
\[
 \|Hf\|_p\le C_p\|f\|_p,
 \qquad C_p=\cot\frac{\pi}{2p^*},\qquad
 p^*=\max\{p,p/(p-1)\}.
\]
The constant is optimal.
\end{theorem}

Duality explains the symmetry of the constant in $p$ and $p'$.
Indeed, $H^*=-H$ gives
\[
 \|H\|_{L^p\to L^p}=\|H\|_{L^{p'}\to L^{p'}},
 \qquad p'=\frac p{p-1}.
\]
For the full vector, taking the adjoint interchanges the scalar and
vector spaces, as we explain in Section~\ref{prelimx:adjoint}.

\subsection{Cotlar's identity and the powers of two}\label{prelimx:cotlar}

Cotlar's identity~\cite{Cot55} comes from squaring an analytic
function. For real $f\in C_0^\infty(\R)$, put $G=Hf+if$. With our
Fourier convention, $\widehat G$ vanishes on the positive half-line,
so $G$ is the boundary value of a function analytic in the lower
half-plane. Squaring preserves this property, and
\[
 G^2=\bigl((Hf)^2-f^2\bigr)+2i fHf.
\]
The real part of $G^2$ is therefore the Hilbert transform of its
imaginary part. The following multiplier proof makes the sign
explicit and extends the identity to $L^{2q}$.

\begin{proposition}\label{prelimx:cotlar-identity}
For real-valued $f\in L^{2q}(\R)$, $1<q<\infty$,
\begin{equation}\label{prelimx:cotlar-formula}
 (Hf)^2=f^2+2H(fHf).
\end{equation}
The equality holds in $L^q$.
\end{proposition}

\begin{proof}
Put $m(\xi)=-i\operatorname{sgn}\xi$. Away from the lines
$\xi=0$, $\eta=0$ and $\xi+\eta=0$, a direct check of the signs gives
\[
 m(\xi)m(\eta)
 =1+m(\xi+\eta)\bigl(m(\xi)+m(\eta)\bigr).
\]
For $f\in C_0^\infty(\R)$, multiply this equality by
$\widehat f(\xi)\widehat f(\eta)$ and integrate with $\xi+\eta$ fixed.
Both $\widehat f$ and $m\widehat f$ are integrable, so the Fourier
product formula applies. Symmetry in $\xi,\eta$
gives~\eqref{prelimx:cotlar-formula}.
Since $C_0^\infty(\R)$ is dense in $L^{2q}$, the boundedness of $H$
on $L^{2q}$ and $L^q$, together with H\"older's inequality,
allows passage to the limit in all three terms.
\end{proof}

Let $h_q=\|H\|_{L^q\to L^q}$. Taking $L^q$ norms in
\eqref{prelimx:cotlar-formula} and using H\"older's inequality gives
\[
 \|Hf\|_{2q}^2
 \le\|f\|_{2q}^2+2h_q\|f\|_{2q}\|Hf\|_{2q}.
\]
Solving this quadratic inequality and then taking the supremum over $f$
yields
\[
 h_{2q}\le h_q+\sqrt{1+h_q^2}.
\]
Starting with $h_2=1$ and using
\[
 \cot(\alpha/2)=\cot\alpha+\sqrt{1+\cot^2\alpha},
 \qquad 0<\alpha\le\pi/2,
\]
we obtain
\[
 h_{2^k}\le\cot\frac{\pi}{2^{k+1}},\qquad k\ge1.
\]
This recovers the sharp upper estimate in
Theorem~\ref{prelimx:pichorides} at the powers of two and, by duality,
at $p=2^k/(2^k-1)$.

Squaring and the half-angle formula describe the same geometry.
Squaring a complex number doubles its argument, so the sector
$|\theta|\le\pi/(4q)$ maps onto $|\theta|\le\pi/(2q)$.
In Section~\ref{ch:cotlar} we use this observation to pass from
$q$ to $2q$ in the proof of Theorem~\ref{thm:dyadic}. The quadratic
expression there plays the role of the real part of $G^2$.
For the full Riesz vector, the induction acts on the angle in
a majorant for the harmonic gradient.

\subsection{Coordinate Riesz transforms and the method of rotations}\label{prelimx:coordinates}

A directional Hilbert transform acts on lines parallel to a fixed
vector. Averaging these one-dimensional operators gives each coordinate
Riesz transform without a loss in the scalar norm.

For $\omega\in\mathbb S^{d-1}$, define
\[
 H_\omega f(x)=\frac1\pi\operatorname{p.v.}
       \int_{\R}\frac{f(x-t\omega)}{t}\dd t.
\]
An orthogonal change of variables and Fubini's theorem show that
\begin{equation}\label{prelimx:directional}
 \|H_\omega f\|_{L^p(\R^d)}\le C_p\|f\|_{L^p(\R^d)}.
\end{equation}
Let $\sigma$ be probability surface measure on $\mathbb S^{d-1}$ and put
\[
 \eta_d=\int_{\mathbb S^{d-1}}|\omega_1|\,\mathrm d\sigma(\omega)>0.
\]
Rotational invariance implies, for $\xi\ne0$,
\[
 \int_{\mathbb S^{d-1}}
 \omega\operatorname{sgn}(\omega\cdot\xi)\,\mathrm d\sigma(\omega)
 =\eta_d\frac{\xi}{|\xi|}.
\]
Indeed, the vector on the left is parallel to $\xi$, and its scalar
product with $\xi/|\xi|$ equals $\eta_d$. Comparing Fourier multipliers
therefore gives
\begin{equation}\label{prelimx:rotations-coordinate}
 R_jf=\eta_d^{-1}\int_{\mathbb S^{d-1}}\omega_jH_\omega f\,
                                      \mathrm d\sigma(\omega).
\end{equation}
We may first interpret the integral weakly on $L^2$ and then use
\eqref{prelimx:directional} to extend the identity to $L^p$.
Minkowski's inequality yields
\[
 \|R_jf\|_p
 \le \eta_d^{-1}C_p\|f\|_p
       \int_{\mathbb S^{d-1}}|\omega_j|\,\mathrm d\sigma(\omega)
 =C_p\|f\|_p.
\]
For the reverse bound when $d\ge2$, take real-valued
$f\in C_0^\infty(\R)$ and a nonzero
$g\in C_0^\infty(\R^{d-1})$, and apply $R_1$ to
$f(x_1)g(\epsilon x')$. After rescaling $x'$, the multiplier is
\[
 -i\frac{\xi_1}{(\xi_1^2+\epsilon^2|\eta|^2)^{1/2}},
\]
which converges almost everywhere to $-i\operatorname{sgn}\xi_1$.
Plancherel's theorem and dominated convergence give convergence
in $L^2$ to $(Hf)(x_1)g(x')$, and hence almost everywhere
along a subsequence. Fatou's lemma yields
\[
 \|Hf\|_p\|g\|_p
 \le \|R_1\|_{L^p\to L^p}\|f\|_p\|g\|_p.
\]
Canceling $\|g\|_p$ and using density proves
$\|R_1\|_p\ge\|H\|_p$. Rotations give the same conclusion
for every coordinate. For $d=1$ we recover the Hilbert transform itself.
Thus
\begin{equation}\label{prelimx:coordinate-norm}
 \|R_j\|_{L^p(\R^d)\to L^p(\R^d)}=C_p.
\end{equation}
We return to this method of rotations~\cite{CZ,IM} in
Section~\ref{classic:rotations}, where we estimate the Euclidean
length of the full vector.

\subsection{The vector adjoint and conjugate exponents}\label{prelimx:adjoint}

Since $R_j^*=-R_j$, the adjoint of the scalar-to-vector operator
\[
 \RR:L^p(\R^d)\longrightarrow L^p(\R^d;\R^d)
\]
is the vector-to-scalar operator
\[
 \RR^*(g_1,\ldots,g_d)=-\sum_{j=1}^dR_jg_j.
\]
Consequently,
\[
 S_d(p)=\|\RR^*\|_{L^{p'}(\R^d;\R^d)\to L^{p'}(\R^d)},
\]
whereas $S_d(p')$ is the norm of $\RR$ acting on scalar functions in
$L^{p'}$. At $p=2$, the identity $\sum_jR_j^*R_j=I$ gives $S_d(2)=1$.
For $1<p<2$, Theorem~\ref{thm:strict} gives the strict inequality
$S_d(p)>S_d(p')$ when $d\ge2$. Section~\ref{ch:comparisons} brings
together the estimates needed for this comparison.

\subsection{Dimension reduction and transference}\label{strict:reduction}

Two consequences of restriction and transference~\cite{deLeeuw,GMS}
let us test the lower bounds on martingales built from periodic
functions of two variables. First, the rescaling used for a single
coordinate also gives monotonicity in the dimension,
\begin{equation}\label{pot:monotone}
 S_k(p)\le S_d(p),\qquad 1\le k<d.
\end{equation}
Indeed, apply~\eqref{intro:stein} to $f(x)g(\epsilon y)$ on
$\R^k\times\R^{d-k}$, where $f\in C_0^\infty(\R^k)$ and
$0\ne g\in C_0^\infty(\R^{d-k})$ are real-valued.
After rescaling $y$, the multiplier $m(\xi,\epsilon\eta)$,
$m(\xi)=-i\xi/|\xi|$, converges almost everywhere to $m(\xi,0)$.
Plancherel's theorem and dominated convergence give convergence
in $L^2$ to $(\RR^{(k)}f,0)g$, where $\RR^{(k)}$ is the Riesz
vector on $\R^k$. Passing to an almost-everywhere convergent
subsequence and applying Fatou's lemma gives
\[
 \|\RR^{(k)}f\|_p\|g\|_p
 \le S_d(p)\|f\|_p\|g\|_p.
\]
Cancel $\|g\|_p$ and use density.

It now suffices to prove both lower bounds in the plane.
On $\T^2=(\R/2\pi\mathbb Z)^2$ we use normalized Haar measure and
write $\RT$ for the periodic vector with symbol $m(k)$, $m(0)=0$.
The following form of transference preserves the constant $S_2(p)$
for adapted sums of periodic increments. We follow Geiss,
Montgomery-Smith, and Saksman~\cite{GMS}. See also
Ba\~nuelos and Os\k{e}kowski~\cite[Section~2]{BOF}.

\begin{lemma}\label{low:transfer}
Let $u_1,\ldots,u_N$ be independent uniform points of $\T^2$.
For each $j$, let
\[
 h_j(u_1,\ldots,u_j)
 =\sum_{\ell=1}^{m_j}
 a_{j,\ell}(u_1,\ldots,u_{j-1})\varphi_{j,\ell}(u_j),
\]
where the coefficients $a_{j,\ell}$ are bounded real measurable
functions and the $\varphi_{j,\ell}$ are real trigonometric
polynomials of mean zero. This includes measurable selection
from a finite list of such polynomials. Define the partial sums
\[
 X_k=\sum_{j=1}^k h_j,\qquad
 Y_k=\sum_{j=1}^k\RR_{\T,u_j}h_j,\qquad 0\le k\le N,
 \qquad X_0=Y_0=0,
\]
where $\RR_{\T,u_j}$ denotes $\RT$ acting in the variable $u_j$. The processes $X$ and
$Y$ are martingales for the filtration $\mathcal F_k=\sigma(u_1,\ldots,u_k)$
and satisfy $\|Y_N\|_p\le S_2(p)\|X_N\|_p$.
The constant is best possible already for $N=1$.
\end{lemma}

\begin{proof}
Each increment has conditional mean zero, since both
$\varphi_{j,\ell}$ and $\RT\varphi_{j,\ell}$ have mean zero in $u_j$.
This proves the martingale assertion.

For a single trigonometric polynomial $h$ of mean zero, apply the planar estimate to
$\chi(x/M)h(x)$, where $0\ne\chi\in C_0^\infty(\R^2)$ is real-valued.
For each nonzero Fourier mode $k$ of $h$, the rescaled multiplier
$m(k+\xi/M)$ converges almost everywhere to $m(k)$.
Plancherel's theorem gives $L^2$ convergence on $\chi$.
The corresponding operators have uniform $L^q$ bounds for every
$1<q<\infty$, since modulation and dilation preserve these bounds.
For the complex-valued modes, splitting into real and imaginary parts
gives the sufficient bound $2S_2(q)$ for the complexified Riesz vector.
Interpolation therefore gives $L^p$ convergence. Summing over the
finitely many modes yields
\[
 M^{-2/p}\big\|
 \RR\big(\chi(\cdot/M)h\big)-\chi(\cdot/M)\RT h
 \big\|_p\longrightarrow0.
\]
Periodic averaging gives a common factor $\|\chi\|_p$ on the two
sides of the estimate. Canceling it yields
$\|\RT h\|_p\le S_2(p)\|h\|_p$.

Approximate each $a_{j,\ell}$ in $L^p$ by real trigonometric
polynomials of the earlier variables. Since there are finitely many
$\varphi_{j,\ell}$, both $X_N$ and $Y_N$ converge in $L^p$.
For fixed approximations, substitute $u_j=M^{j-1}u$ with $M$ a
positive integer and $u$ uniform on $\T^2$. As $M\to\infty$,
the joint laws converge to product Haar measure, as is seen by
testing on characters. Each mode at step $j$ has frequency
$M^{j-1}k_j+O(M^{j-2})$ with $k_j\ne0$, hence is eventually nonzero
and its multiplier tends to $m(k_j)$. Applying the single-polynomial
estimate to the substituted sum and passing to the limit first in $M$
and then in the approximations proves the asserted inequality.

We shall also use this approximation in Section~\ref{sec:dht-formula}
with fixed shifts $x\in\R$ and $v\in\R^2$. The same limits hold
for $\E|x+X_N|^p$ and $\E|v+Y_N|^p$. Indeed, for fixed polynomial
approximations the substituted sums are uniformly bounded, and
the initial approximations converge in $L^p$.

Conversely, suppose the single-polynomial estimate holds with
constant $C$. By Fourier approximation it also holds for smooth
mean-zero periodic functions. Take real-valued
$f\in C_0^\infty(\R^2)$ and periodize it on $Q_L=(-L/2,L/2)^2$,
subtracting its mean $L^{-2}\int_{\R^2}f$.
Homogeneity gives the same periodic estimate on $Q_L$.
The Fourier series of its periodic Riesz vector is a Riemann sum
for the inverse Fourier transform of $m\widehat f$, and hence
converges locally uniformly to $\RR f$ as $L\to\infty$.
To justify this convergence, first restrict to
$\delta\le|\xi|\le A$. The omitted low-frequency sums are bounded
by $C_f(\delta^2+L^{-2})$, while the high-frequency tails tend
uniformly to zero as $A\to\infty$ because $\widehat f$ decays
faster than every inverse power.

For large $L$, the periodization equals $f$ on $Q_L$, and the
subtracted mean has $L^p(Q_L)$ norm
$
 \left|\int_{\R^2}f\right|L^{2/p-2}\longrightarrow0.
$
Apply Fatou's lemma on a fixed square, use the periodic estimate,
and then increase that square to $\R^2$.
This gives $\|\RR f\|_p\le C\|f\|_p$.
Density proves that $C\ge S_2(p)$ and establishes the last assertion.
\end{proof}

\subsection{Poisson extensions and harmonic-gradient identities}\label{prelim:poisson}

The analytic upper bounds in Theorems~\ref{thm:upper}
and~\ref{thm:dyadic} use a different feature of the Riesz transforms.
The Poisson extensions of $f$ and of its transforms are the components
of a single harmonic gradient.

Here $t>0$ denotes height in the upper half-space. In the stochastic
arguments we use $y$ for height and reserve $t$ for Brownian time.
For $1<p<\infty$, density allows us to begin with a real-valued
$f\in C_0^\infty(\R^d)$, with $d\ge2$. Write
$\mathcal L=\sqrt{-\Delta_x}$, $P_t=e^{-t\mathcal L}$ and put
\[
 u=P_tf,\qquad w=\mathcal L^{-1}u,\qquad v=P_t\RR f=-\nabla_xw,
 \qquad r=|v|.
\]
The integral $w(x,t)=\int_t^\infty P_s f(x)\,\mathrm ds$ converges for
$d\ge2$. We need only the derivatives of $w$. In fact,
$(u,v)=-\nabla_{t,x}w$ and $w$ is harmonic. Thus, with
$H=D_x^2w$ and $\mathbf a=\nabla_xu$, we have
\begin{equation}\label{pot:CR}
 v_t=\mathbf a,\qquad D_xv=-H,\qquad u_t=\tr H.
\end{equation}
The matrix $D=(\tr H)I-H$ has divergence zero in each column,
since $\partial_j\Delta_xw=\sum_i\partial_i H_{ij}$.
In the plane $D$ is the cofactor matrix of $H$.

\subsection{The majorant principle}\label{prelimx:majorants}

The Bellman constructions below share a simple principle. To bound
the integral of an obstacle $V$ from above, choose a majorant
$U\ge V$ whose integral can be estimated by a differential inequality
and the boundary or initial conditions. The choice of $U$ depends on
the relations among the variables. This dependence also appears in
the comparison for isotropic martingales in~\cite{IsotropicNote}.

For example, if $F=(F_1,\ldots,F_m)$ has harmonic components and
$U\in C^2(\R^m)$, the chain rule gives
\[
 \Delta[U(F)]
 =\sum_{i,j=1}^m U_{ij}(F)\,\nabla F_i\cdot\nabla F_j.
\]
The sign of this expression depends on the differential relations among
the components of $F$. An arbitrary harmonic map, a conjugate harmonic
pair, and a harmonic gradient impose different conditions on the same
Hessian. This distinction explains why a majorant useful for one model
need not give the sharp estimate for another.

For a harmonic gradient we have an additional freedom. We can add a
horizontal divergence to the pointwise differential inequality while
leaving its integral unchanged. Section~\ref{belowcrit:section}
derives the differential criterion from~\eqref{pot:CR} and justifies
the integration by approximation and decay estimates.
Sections~\ref{ch:analytic} and~\ref{ch:cotlar} apply the same
principle above two.

\section{Classical estimates and the method of rotations}
\label{ch:classical}

\subsection{Stein's inequality and the classical estimates}
\label{classic:lp}

Stein's proof of~\eqref{intro:dimension-free} uses a simple relation
between two Littlewood--Paley functions. Indeed, by~\eqref{pot:CR},
\begin{equation}\label{classic:vertical-horizontal}
 \int_0^\infty t\,|\partial_t P_t\RR f(x)|^2\dd t
 =\int_0^\infty t\,|\nabla_xP_tf(x)|^2\dd t .
\end{equation}
A lower bound for the vertical square function on the left and
an upper bound for the horizontal square function on the right
give Stein's inequality~\cite{Stein}. For the classical theory see
\cite[Chapter~IV]{SteinSI}. The dimension-free upper estimate for
the full square function~\cite[(2.2)--(2.3)]{DGM} gives the scalar
upper estimates for both square functions.

To obtain the lower estimate, observe that for smooth, compactly
supported vector fields $F$ and $G$, Plancherel's theorem gives
\[
 \langle F,G\rangle
 =4\int_0^\infty t\,\langle\partial_tP_tF,\partial_tP_tG\rangle\dd t.
\]
To see that the vertical upper estimate at $p'$ holds for vector
fields with a dimension-free constant, apply the scalar estimate to
$\sum_j g_jG_j$, where the $g_j$ are independent standard Gaussians.
Take $p'$th moments and use the Gaussian Khintchine inequality
in $L^2((0,\infty),t\,\mathrm dt)$ on the left. The right side
uses $\E|\sum_j g_jG_j(x)|^{p'}=\gamma_{p'}^{p'}|G(x)|^{p'}$.
Cauchy--Schwarz in $t$ and H\"older's inequality in $x$ now give
the lower estimate at $p$ by duality.

How close can one come to the lower bound $C_p$ by the method of
rotations? Duoandikoetxea and Rubio de Francia~\cite{DR} used this
method to deduce Stein's inequality from the boundedness of the
Hilbert transform. Pisier~\cite[Theorem~1.1]{Pis} used a projection
onto the first Wiener chaos. For $p\ge2$ his argument gives
\[
 \vsup(p)\le\sqrt{\pi/2}\,C_p .
\]
For a detailed proof, see~\cite[Theorem~B, (5.14)]{Cot}.
We shall see how much is gained, first by averaging over the sphere
and then by applying the method of rotations to the adjoint.

\subsection{Pisier's method and an improved estimate by rotations}
\label{classic:rotations}

Fix $1<p<\infty$ and put $q=p'$. We work first with test functions
and then use density. Let $\Theta=(\Theta_1,\ldots,\Theta_d)$ be a
random vector uniformly distributed on $\mathbb S^{d-1}$, with law
$\sigma$. Thus $\Theta_j$ is the $j$th coordinate of $\Theta$.
With $\eta_d=\E|\Theta_1|$ as in Section~\ref{prelimx:coordinates}, put
\begin{equation}\label{classic:spherical-moments}
 M_d=\frac{1}{\sqrt d\,\eta_d},\qquad
 m_d(r)=\|\sqrt d\,\Theta_1\|_r,\qquad r>0 .
\end{equation}
Thus $m_d(1)=1/M_d$ and $m_d(2)=1$. The beta integral for $d\ge2$
and direct evaluation for $d=1$ give
\begin{equation}\label{classic:spherical-moment-formula}
 \E|\Theta_1|^r
 =\frac{\Gamma(d/2)\Gamma((r+1)/2)}
        {\sqrt\pi\,\Gamma((d+r)/2)},\qquad
 M_d=\sqrt{\frac{\pi}{d}}\,
       \frac{\Gamma((d+1)/2)}{\Gamma(d/2)} .
\end{equation}

\smallskip
\noindent\emph{The spherical projection.}
Let $Q$ be the orthogonal projection in $L^2(\sigma)$ onto the span
of the orthonormal functions $U_j=\sqrt d\,\Theta_j$, $1\le j\le d$.
Put $h_x(\Theta)=H_\Theta f(x)$. By~\eqref{prelimx:rotations-coordinate}
and rotational invariance,
\begin{equation}\label{classic:spherical-projection-norm}
 Qh_x=\frac{1}{M_d}\sum_{j=1}^d R_jf(x)U_j,\qquad
 \|Qh_x\|_{L^r(\sigma)}=\frac{m_d(r)}{M_d}|\RR f(x)|.
\end{equation}
For $p\ge2$ we have $\|Qh\|_2\le\|h\|_2\le\|h\|_p$.
For $p<2$ we use $\|Qk\|_q=m_d(q)\|Qk\|_2\le m_d(q)\|k\|_q$
and duality to obtain $\|Qh\|_p\le m_d(q)\|h\|_p$.
Applying these estimates to $h_x$, integrating in $x$ and
using~\eqref{prelimx:directional} gives
\begin{equation}\label{classic:spherical-projection-constant}
 S_d(p)\le P_d(p)C_p,\qquad
 P_d(p)=
 \begin{cases}
 M_d\,m_d(q)/m_d(p),&1<p<2,\\
 M_d,&2\le p<\infty .
 \end{cases}
\end{equation}
In particular, $M_2=\pi/(2\sqrt2)$, $M_3=2/\sqrt3$ and
$M_d\to\sqrt{\pi/2}$ as $d\to\infty$.

\smallskip
\noindent\emph{Rotations and duality.}
For a real vector field $F=(f_1,\ldots,f_d)$ write
\[
 \RR\cdot F=\sum_{j=1}^dR_jf_j=-\RR^*F.
\]
By Section~\ref{prelimx:adjoint}, the norm of $\RR\cdot$ on vector
fields in $L^q$ is $S_d(p)$. The advantage of working with this
operator is that we can take the scalar product with the direction
$\Theta$ before applying the Hilbert transform.

\begin{theorem}\label{classic:spherical-holder-bound}
Let $1<p<\infty$, $q=p'$ and $d\ge1$. Put
\begin{equation}\label{classic:spherical-holder-constant}
 B_d(p)=\frac{\|\Theta_1\|_q}{\E|\Theta_1|}=M_dm_d(q).
\end{equation}
For $F\in L^q(\R^d;\R^d)$ and real-valued $f\in L^p(\R^d)$,
\begin{align}
 \|\RR\cdot F\|_q&\le B_d(p)C_p\|F\|_q,\label{classic:dot-bound}\\
 \|\RR f\|_p&\le B_d(p)C_p\|f\|_p.\label{classic:vector-bound}
\end{align}
Moreover, $B_d(p)\le P_d(p)$, with strict inequality for
$d\ge2$ and $p\ne2$.
\end{theorem}

\begin{proof}
By~\eqref{prelimx:rotations-coordinate} and linearity,
\[
 \RR\cdot F=\frac1{\eta_d}\E_\Theta H_\Theta(F\cdot\Theta).
\]
Jensen's inequality, the directional estimate~\eqref{prelimx:directional}
and rotational invariance give
\begin{align*}
 \|\RR\cdot F\|_q^q
 &\le \eta_d^{-q}\E_\Theta\|H_\Theta(F\cdot\Theta)\|_q^q\\
 &\le \eta_d^{-q}C_q^q\E_\Theta\|F\cdot\Theta\|_q^q\\
 &=\eta_d^{-q}C_q^q\,\E|\Theta_1|^q\,\|F\|_q^q .
\end{align*}
Since $C_q=C_p$, this proves~\eqref{classic:dot-bound}.
Duality gives~\eqref{classic:vector-bound}. Finally,
\[
 \frac{B_d(p)}{P_d(p)}=m_d(\min\{p,q\})\le m_d(2)=1.
\]
For $d\ge2$, $|\Theta_1|$ is nonconstant, so the inequality is
strict unless $p=2$.
\end{proof}

Where does the loss in the projection argument occur? We estimated the
norm of $Q$ by passing through $L^2(\sigma)$. Using its exact
$L^p$ norm gives the same bound as~\eqref{classic:vector-bound}.
Indeed, write $U=\sqrt d\,\Theta$.
Since $\|Qh\|_p=m_d(p)|\E[hU]|$, we have
\[
 \|Q\|_{p\to p}=m_d(p)\sup_{|e|=1}\|e\cdot U\|_q=m_d(p)m_d(q).
\]
Substitution in~\eqref{classic:spherical-projection-norm} gives
$B_d(p)$.

\smallskip
\noindent\emph{Why average over the sphere?}
Let $Y=\rho\Theta$, where $\rho>0$ is independent of $\Theta$
and $\E\rho^q<\infty$. A change of variable in the directional
Hilbert transform gives $H_{\rho\Theta}=H_\Theta$. It follows that
\[
 \RR\cdot F=\frac{\E_Y H_Y(F\cdot Y)}{\E|Y_1|},\qquad
 \frac{\|Y_1\|_q}{\E|Y_1|}
 =\frac{\|\rho\|_q}{\E\rho}\,B_d(p)\ge B_d(p).
\]
Equality holds precisely when the radius is almost surely constant.
Thus the best bound from these averages is obtained with uniform
measure on a sphere of any positive radius.

The same conclusion holds for the elementary projection estimate
\eqref{classic:spherical-projection-constant}. Indeed, suppose also
that $\rho\in L^2$. Replacing $U_j$ by $\rho U_j/\|\rho\|_2$
multiplies the projection coefficients $\E[h_xU_j]$ by
$\E\rho/\|\rho\|_2$ and each required $L^r$ norm by
$\|\rho\|_r/\|\rho\|_2$. Thus $P_d(p)$ is multiplied by
\[
 \frac{\|\rho\|_2}{\E\rho}
 \begin{cases}
  \|\rho\|_q/\|\rho\|_p,&1<p<2,\\
  1,&2\le p<\infty .
 \end{cases}
\]
Both factors are at least one, and the first exceeds one unless
$\rho$ is almost surely constant.

For a standard Gaussian vector $Y$, the radius $|Y|$ is independent
of the direction and is nonconstant. Since $\gamma_r=\|Y_1\|_r$
and $\gamma_1=\sqrt{2/\pi}$, the rotations estimate gives
\begin{equation}\label{classic:gaussian-constant}
 S_d(p)\le B_d(p)C_p<\sqrt{\frac\pi2}\,\gamma_q C_p.
\end{equation}
For fixed $q$, the gamma ratio in~\eqref{classic:spherical-moment-formula}
gives $m_d(q)\to\gamma_q$ as $d\to\infty$. Hence
\[
 \lim_{d\to\infty}B_d(p)=\sqrt{\frac\pi2}\,\gamma_q .
\]
Taking the supremum over $d$ recovers the Gaussian rotations
bound in~\cite[(2.23) and Remark~2.3]{DGM}. For $p>2$ we have
$\gamma_q<\gamma_2=1$, so this improves Pisier's dimension-free
estimate. At $p=2$, both spherical estimates give $M_d$, whereas
$S_d(2)=1$.

\subsection{Martingale estimates and comparison of constants}
\label{classic:martingales}

As $p\downarrow1$, the Gaussian rotations bound has order
$(p-1)^{-3/2}$, since $\gamma_q$ has order $\sqrt q$.
The correct order $(p-1)^{-1}$ was obtained in~\cite{Ban88}.
The martingale argument of Ba\~nuelos and Wang~\cite[Corollary~4.5]{BW}
gives
\begin{equation}\label{classic:twoburkholder}
 \vsup(p)\le2(p^*-1),\qquad 1<p<\infty .
\end{equation}
See also Dragi\v{c}evi\'c and Volberg~\cite[Corollary~0.2]{DV}
for a Bellman function proof.

Where does the factor $2$ in~\eqref{classic:twoburkholder} enter?
In the Gundy--Varopoulos representation~\cite{GV,Ban86}, let
$(B_t)_{t\ge0}$ and $(B_t^0)_{t\ge0}$ be independent standard
Brownian motions in $\R^d$ and $\R$, respectively, starting at zero.
From $(x,h)$ follow
\[
 Z_t=(x+B_t,h+B_t^0),\qquad \tau=\inf\{t\ge0:h+B_t^0=0\}.
\]
For $u(x,y)=P_y f(x)$ put $X_t=u(Z_{t\wedge\tau})$ and
$a_t=u_y(Z_t)$, $b_t=\nabla_xu(Z_t)$ for $t<\tau$.
The two martingales in Section~\ref{upper:projection} have
differentials, up to time $\tau$,
\[
 \mathrm dX_t=a_t\dd B_t^0+b_t\cdot\mathrm dB_t,\qquad
 \mathrm dY_t=b_t\dd B_t^0-\theta a_t\dd B_t,\qquad Y_0=0 .
\]
For $\theta=0$, $(Y_t)_{t\ge0}$ is differentially subordinate to
$(X_t)_{t\ge0}$. Burkholder's
inequality~\cite{Bur,BW} gives the factor $p^*-1$. Averaging
over the horizontal starting points and projecting $Y_\tau$ onto the
boundary gives $\RR f/2$ as the starting height tends to infinity.
This accounts for the factor $2$.

For general $\theta$ the same projection gives
$(1+\theta)\RR f/2$. In Section~\ref{ch:below} we shall see why
$\theta=2/(d+1)$ is useful for $1<p<2$. Here we take $\theta=1$.
Then each $(Y_t^j)_{t\ge0}$ is orthogonal to $(X_t)_{t\ge0}$ and
$\mathrm d[Y]_t\le d\,\mathrm d[X]_t$, where $[Y]_t=\sum_j[Y^j]_t$.
Applying the orthogonal martingale inequality of Ba\~nuelos and
Wang~\cite{BW} to $(X_t)_{t\ge0}$ and $(Y_t/\sqrt d)_{t\ge0}$ gives
\begin{equation}\label{classic:sqrtd}
 S_d(p)\le\sqrt d\,C_p,\qquad 2\le p<\infty .
\end{equation}
See~\cite[Theorem~1.2(ii)]{Ose} for the Hilbert-space-valued
inequality. Of course, the same bound follows by applying the
triangle inequality in $L^{p/2}$ to $\sum_j|R_jf|^2$.

\smallskip
\noindent\emph{What is lost by taking the trace?}
It was precisely the estimate~\eqref{classic:sqrtd} and its
martingale proof that motivated the results in~\cite{IsotropicNote}.
For $\theta=1$ and $t<\tau$ we have, as in~\cite[Section~5.3]{IsotropicNote},
\begin{equation}\label{classic:covariations}
 \big(\mathrm d[Y^i,Y^j]_t\big)_{i,j=1}^d
 =(a_t^2 I_d+b_tb_t^{\mathsf T})\dd t
 \preceq (a_t^2+|b_t|^2)I_d\dd t=I_d\,\mathrm d[X]_t .
\end{equation}
Here $M\preceq N$ means that $N-M$ is positive semidefinite.
Taking the trace gives $\mathrm d[Y]_t\le d\,\mathrm d[X]_t$.
This last inequality allows all the coordinates of $Y_t$ to be
copies of a single martingale $N_t$ orthogonal to $X_t$ with $[N]_t=[X]_t$.
Then $|Y_t|=\sqrt d\,|N_t|$, and the sharp scalar inequality shows that
the factor $\sqrt d$ cannot be improved under the trace condition
alone. What do we gain by retaining the matrix inequality?

By~\cite[Theorems~1.1 and~1.2]{IsotropicNote}, if $X$ and $Y$
are continuous martingales starting at zero, $X$ is orthogonal to
each $Y^j$ and the matrix inequality in~\eqref{classic:covariations}
holds, then
\[
 \|Y_T\|_p\le c_{p,d}\|X_T\|_p,\qquad
 1<p<\infty,\quad 0<T<\infty,\quad X_T\in L^p.
\]
The constant is sharp even in the isotropic case, when
$\mathrm d[Y^i,Y^j]_t=\delta_{ij}\,\mathrm d[X]_t$.
Moreover, $c_{p,d}<\sqrt d\,C_p$ for $d\ge2$ and $p>2$
(see~\cite[Section~5.1]{IsotropicNote}).

In the Riesz transform representation, $X_0=P_hf(x)$ at the starting point
$(x,h)$. We therefore apply the inequality to $(X-X_0,Y)$.
For $f\in C_0^\infty(\R^d)$, letting $T\to\infty$ gives the estimate
at the exit time $\tau$ by Fatou's lemma and bounded convergence
for $X$. Averaging over $x$ and applying Minkowski's inequality
and the projection formula of Section~\ref{upper:projection}
with $\theta=1$, we obtain
\[
 \|\RR(I-P_{2h})f\|_p
 \le \big(\E_h|Y_\tau|^p\big)^{1/p}
 \le c_{p,d}\big(\|f\|_p+\|P_hf\|_p\big),
\]
where $\E_h$ denotes expectation integrated over the horizontal
starting points. Since $P_hf\to0$ in $L^p$ as $h\to\infty$, it follows that
\begin{equation}\label{classic:isotropic}
 S_d(p)\le c_{p,d},\qquad 1<p<\infty .
\end{equation}
At $p=2$ we have $c_{2,d}=\sqrt d$, whereas $S_d(2)=1$.
This discrepancy led us to ask how the harmonic majorants
in~\cite{IsotropicNote} could be adapted to exploit the relations
among the components of a harmonic gradient. We return to this
question in Remark~\ref{rem:isotropic-motivation}.

\smallskip
\noindent\emph{The Gaussian estimate as $p\to\infty$.}
The dimension-free bound in~\eqref{classic:gaussian-constant}
and the lower bound $C_p$ give $\vsup(p)/C_p\to1$.
By how much does the Gaussian upper bound exceed $C_p$? We have
\begin{equation}\label{classic:gaussian-excess}
 \lim_{p\to\infty}\left(\sqrt{\frac\pi2}\,\gamma_{p'}-1\right)C_p
 =\frac{\log\pi-\gamma_{\mathrm E}}{\pi},
\end{equation}
where $\gamma_{\mathrm E}$ is Euler's constant. Indeed,
$\gamma_r^r=2^{r/2}\Gamma((r+1)/2)/\sqrt\pi$ gives
\[
 \left.\frac{\mathrm d}{\mathrm dr}\log\gamma_r\right|_{r=1}
 =\frac{\log\pi-\gamma_{\mathrm E}}2 .
\]
Since $(p'-1)C_p\to2/\pi$, this proves~\eqref{classic:gaussian-excess}.
The estimate of Section~\ref{ch:analytic} gives the stronger conclusion
$\vsup(p)-C_p=O(1/p)$.

Finally, the distinction between the two operators in
\eqref{classic:dot-bound} and~\eqref{classic:vector-bound} becomes
particularly clear when we compare them at the \emph{same} exponent.
Write $\|\RR\cdot\|_p$ for the norm from $L^p(\R^d;\R^d)$ to
$L^p(\R^d)$. For $1<p<2$ and $d\ge2$, Theorem~\ref{thm:strict}
gives
\[
 C_p<\|\RR\cdot\|_p=S_d(p')<\frac1{z_p}<S_d(p).
\]
We turn next to the strict lower bounds in this comparison.

\section{Strict lower bounds beyond the Pichorides constant}
\label{ch:lower}\label{sec:strict}

In every dimension $d\ge2$, the full Riesz vector and a single
coordinate have the same $L^p$ norm only at $p=2$. We prove that
\[
 C_p<S_2(p)\le S_d(p),\qquad 1<p<\infty,\quad p\ne2.
\]
For $1<p<2$ we prove the stronger bound $1/z_p<S_2(p)$.
Indeed, scalar orthogonal martingale pairs form a subclass of
Hilbert-space-valued orthogonal pairs, so comparison of the sharp
constants gives $C_p\le1/z_p$ in this range
\cite[Theorems~1.2(i) and~1.4]{Ose}.
The proofs are independent of the upper estimates in
Sections~\ref{ch:below}--\ref{ch:cotlar}.

\medskip
\noindent\begin{minipage}{\linewidth}
\setlength{\parindent}{1.5em}
\linespread{1}\fontsize{10.5}{12.65}\selectfont
\setlength{\abovedisplayskip}{6pt plus 2pt minus 3pt}
\setlength{\belowdisplayskip}{6pt plus 2pt minus 3pt}
\setlength{\belowdisplayshortskip}{4pt plus 1pt minus 2pt}
\noindent\textit{The common starting point.}
By Section~\ref{strict:reduction} we may work on $\T^2$, with
periodic Riesz vector $\RT$ and normalized average $\E$.
If $S_2(p)\le C$, there is a Bellman function
$B(s,v)\ge |v|^p-C^p|s|^p$ satisfying
\[
 B(s,v)\ge \E B(s+f,v+\RT f)
\]
for every smooth real-valued $f$ of mean zero. The two arguments
start with different directions of $\RT f$ relative to $v=e_1=(1,0)$.

\proofoutline{Outline of the proof of the lower bound for \texorpdfstring{$p>2$}{p > 2}}

Suppose $S_2(p)=C_p$. Oscillations parallel to $e_1$ reduce the
problem to the Hilbert transform. For $Z=|e_1+\RT f|+if$,
superharmonicity and homogeneity give
\[
 \E\Re Z^p\le1\qquad\text{if}\qquad
 |\arg Z|\le\pi/(2p)\quad\text{wherever }Z\ne0.
\]
To obtain equality, take $f=\Im A(e^{-ix})$ with
$A(z)=(1-\lambda z)^{-a}$, $0<a<1/p$ and $0<\lambda<1$.
Then $Z=A(e^{-ix})$ and $\E\Re Z^p=1$ by the mean value property.

To increase this mean we add $\delta W(z)\cos y$ to $A$, where
$W(z)=ib\lambda z(1-\lambda z)^{-b-1}$, and replace
$(k,\ell)$ by $(k,\varepsilon\ell)$ in the Riesz multiplier.
Write $Z_\varepsilon$ for the resulting complex function.
Since $W(0)=0$, we still have $\E\Re Z_0^p=1$ for small $\delta$.
The first variation in $\varepsilon$ vanishes. The coefficient
of $\varepsilon^2\delta^2$ is the sum of two terms of opposite
signs. Choosing $(p-2)a+2b=1$ makes both grow logarithmically
in magnitude as $\lambda\uparrow1$. The positive term dominates
for $a$ just below $1/p$. Taking $\lambda$ close to one, then
$\delta>0$ small and finally $\varepsilon>0$ rational and
sufficiently small, we obtain $\E\Re Z_\varepsilon^p>1$, a contradiction.

\proofoutline{Outline of the proof of the lower bound for \texorpdfstring{$1<p<2$}{1 < p < 2}}

Now take $f=\eta\cos u_2$, so that $\RT f$ is perpendicular to $e_1$.
For $b(s)=B(s,e_1)$ the second-order terms in $\eta$ give
\[
 b''-sb'+pb\le0\quad\text{in distributions on }(0,\infty).
\]
Let $\phi_p$ solve the corresponding equation with $\phi_p(s)\sim s^p$
at infinity, and let $z_p$ be its positive zero. A weighted Wronskian
comparison gives $b(z_p)\le0$. Since $b(z_p)\ge1-C^pz_p^p$, we have
$C\ge1/z_p$.

Equality would force $b$ to be a negative multiple of $\phi_p$
on $[z_p,\infty)$. We test the original mean
inequality at $(L,e_1)$ for large $L$ with $f=-g$, where
$g=(1+\cos u_1)(1+\cos u_2)-1$. The linear and quadratic terms cancel,
but the cubic moment
\[
 3\E\big(g|e_1-\RT g|^2\big)-\E g^3=\tfrac32(\sqrt2-1)
\]
forces the mean to exceed $B(L,e_1)$, a contradiction. Estimating
the comparison error gives, for an absolute constant $c\in(0,1)$,
\[
 S_2(p)\ge\frac{1}{z_p(1-c(2-p))}>\frac1{z_p}\ge C_p.
\]

\end{minipage}\par
\Needspace{5\baselineskip}
\subsection{A Bellman function on the torus}\label{strict:bellman}

Throughout this section $e_1=(1,0)$. For $C>0$ set
$P_C(x,v)=|v|^p-C^p|x|^p$ on $\R\times\R^2$.
Recall from Section~\ref{strict:reduction} that the symbol of $\RT$ is
\[
 m(k)=-i\frac{k}{|k|}\quad(k\in\mathbb Z^2\setminus\{0\}),
 \qquad m(0)=0.
\]
We write $\E$ for integration against normalized Haar measure on
$\T^2$ in~\eqref{gap:step} and against the corresponding product
measure for the independent torus variables in Lemma~\ref{low:transfer}.

\Needspace{5\baselineskip}
\begin{proposition}\label{low:bellman-characterization}
Let $1<p<\infty$. The norm $S_2(p)$ is the smallest $C>0$ for which
$P_C$ has a continuous $p$-homogeneous majorant satisfying
\begin{equation}\label{gap:step}
 B(x,v)\ge\E B(x+f,v+\RT f)
\end{equation}
for every smooth real-valued function $f$ of mean zero on $\T^2$.
For each $C\ge S_2(p)$ there is a least such majorant $B_C$.
It is even in $x$ and depends on $v$ only through $|v|$. Moreover,
$U(y+ix)=B_C(x,ye_1)$ is superharmonic in the plane.
\end{proposition}

The point that requires some care is the case $C=S_2(p)$.
At this value we have no room to increase the constant to
obtain a finite majorant. We first construct $B_C$ allowing
the value $+\infty$. We shall see that the mean inequality
for a single Fourier mode suffices to prove both finiteness
and continuity.

Fix $C\ge S_2(p)$ and write $P=P_C$.
Let $(X,Y)$ range over the terminal pairs $(X_N,Y_N)$ in
Lemma~\ref{low:transfer}, allowing $N$ to vary. Each pair satisfies
\[
 \E P(X,Y)=\|Y\|_p^p-C^p\|X\|_p^p\le0 .
\]
For $(x,v)\in\R\times\R^2$ put
\[
 G_{X,Y}(x,v)=\E P(x+X,v+Y),\qquad
 B(x,v)=B_C(x,v)=\sup_{X,Y}G_{X,Y}(x,v),
\]
where the supremum includes the empty sum. For related constructions
see Hollenbeck, Kalton, and Verbitsky~\cite{HKV}.
Thus $B\ge P$ and $B(0,0)=0$.
Each $G_{X,Y}$ is continuous, so $B$ is lower
semicontinuous, possibly taking the value $+\infty$.
Replacing each $h_j$ by $t h_j$ gives
$B(tx,tv)=|t|^pB(x,v)$ for $t\ne0$.

The definition uses the torus, where only certain rotations
preserve the frequency lattice. The homogeneity of the Riesz
multiplier allows us to use every rotation with rational entries.

\begin{lemma}[Rotation invariance]\label{bell:rotation}
For every rotation $O$ of $\R^2$ we have $B(x,Ov)=B(x,v)$.
In particular, $B$ depends on $v$ only through $|v|$ and is
even in $x$.
\end{lemma}

\begin{proof}
Let $O$ be a rotation with rational entries and choose a positive
integer $q$ so that $A=qO^{\mathsf T}$ has integer entries.
The map $u\mapsto Au$ preserves normalized Haar measure on $\T^2$.
Since the frequency $k$ becomes $A^{\mathsf T}k$, we have
\[
 m(A^{\mathsf T}k)=m(qOk)=Om(k),\qquad
 \RT(h\circ A)=O(\RT h)\circ A .
\]
Replacing every $u_j$ by $Au_j$ in Lemma~\ref{low:transfer}
therefore gives a pair with the same law as $(X,OY)$.
For an arbitrary rotation $O$ take rational rotations $O_j\to O$.
For each fixed pair $(X,Y)$ we have
\[
 B(x,Ov)\ge\E P(x+X,Ov+O_jY)
 \longrightarrow \E P(x+X,v+Y),
\]
since $X,Y$ are bounded and $P(x,Ow)=P(x,w)$.
Taking the supremum and then using $O^{-1}$ gives
$B(x,Ov)=B(x,v)$. In particular $B(-x,v)=B(x,-v)=B(x,v)$.
\end{proof}

We next show that the supremum defining $B$ satisfies the same
mean inequality that we seek for the majorant. The idea is
to choose the first increment and then, depending on its value,
choose the remaining increments. A finite maximum makes this
choice measurable.

\begin{lemma}[The mean inequality]\label{bell:mean}
For every real trigonometric polynomial $f$ of mean zero on
$\T^2$, the function $B$ satisfies~\eqref{gap:step}.
\end{lemma}

\begin{proof}
To prove~\eqref{gap:step}, we first reduce the supremum to a countable one.
For each rational $t$ the open cover
$\{B>t\}=\bigcup_{X,Y}\{G_{X,Y}>t\}$ has a countable subcover.
Combining these subcovers and including the empty sum gives
\[
 G_0=P,\qquad G_j=G_{X^{(j)},Y^{(j)}},\qquad
  B_N=\max_{0\le j\le N}G_j\uparrow B .
\]

Take a real trigonometric polynomial $f$ of mean zero as the first
increment and put $W(u)=(x+f(u),v+\RT f(u))$. For fixed $N$ choose the least
index $J=J(u)$ such that $G_J(W(u))=B_N(W(u))$.
This choice is measurable since the $G_j$ are continuous.
Use variables independent of $u$ for the remaining sums and add
zero terms to make their lengths equal. Thus
\[
 (\widehat X,\widehat Y)=(f(u),\RT f(u))+(X^{(J)},Y^{(J)})
\]
is an admissible pair in Lemma~\ref{low:transfer}. Conditioning on $u$ gives
\[
 B(x,v)\ge\E P(x+\widehat X,v+\widehat Y)
 =\E_u G_J(W(u))=\E_u B_N(W(u)).
\]
Since $0\le B_N-P\uparrow B-P$ and $P(W(u))$ is bounded,
monotone convergence gives~\eqref{gap:step} for polynomials.
\end{proof}

The preceding lemma gives more than the inequality for
polynomials. It also gives a mean inequality on every circle
in a fixed two-dimensional plane. Indeed, for
$u=(u_1,u_2)\in\T^2$ take $f(u)=a\cos u_1$. Then
$\RT f(u)=a\sin u_1\,e_1$, and Lemma~\ref{bell:mean} gives
\begin{equation}\label{gap:circle}
 B(x,ye_1)\ge\frac1{2\pi}\int_0^{2\pi}
 B(x+a\cos t,(y+a\sin t)e_1)\dd t .
\end{equation}
In view of Lemma~\ref{bell:rotation}, the values of $B$ on
this plane determine $B$ everywhere.

\begin{lemma}[Finiteness and continuity]\label{bell:regularity}
The function $U(y+ix)=B(x,ye_1)$ is finite, continuous and
superharmonic in the plane.
\end{lemma}

\begin{proof}
Put $h(\theta)=U(e^{i\theta})$. At the origin,
\eqref{gap:circle} and the inequality $B\ge P$ give
\[
 \frac1{2\pi}\int_0^{2\pi}h(\theta)\dd\theta\le U(0)=0,
 \qquad h(\theta)\ge|\cos\theta|^p-C^p|\sin\theta|^p\ge-C^p .
\]
Thus $h\in L^1(\T)$ and, by homogeneity, $U(re^{i\theta})=r^ph(\theta)$
is locally integrable.

We regularize in the angular variable so as to preserve
homogeneity. Let $\rho_\varepsilon$ be a smooth nonnegative approximate
identity on the circle. With $h_\varepsilon=h*\rho_\varepsilon$,
\[
 U_\varepsilon(re^{i\theta})=r^ph_\varepsilon(\theta)
 =\frac1{2\pi}\int_0^{2\pi}U(re^{i(\theta-t)})
               \rho_\varepsilon(t)\dd t .
\]
This average of rotations of $U$ satisfies the same mean value
inequality. Since $U_\varepsilon$ is smooth for $r>0$,
\[
 0\ge\Delta U_\varepsilon(re^{i\theta})
   =r^{p-2}\big(h_\varepsilon''(\theta)+p^2h_\varepsilon(\theta)\big).
\]
Since $h_\varepsilon\ge-C^p$, we have $h_\varepsilon''\le p^2C^p$.
Choose $t_0$ with $h_\varepsilon'(t_0)=h_\varepsilon'(t_0+2\pi)=0$.
Integrating from the two endpoints gives, for $t_0\le t\le t_0+2\pi$,
\[
 -p^2C^p(t_0+2\pi-t)\le h_\varepsilon'(t)
       \le p^2C^p(t-t_0).
\]
Thus $\|h_\varepsilon'\|_\infty\le 2\pi p^2C^p$. Together with
$h_\varepsilon\to h$ in $L^1(\T)$, this gives uniform boundedness
and equicontinuity. By the Arzel\`a--Ascoli theorem, $h$ has a
continuous representative $\widetilde h$.

It remains to check that the representative agrees with the
original function at every point. Put $\widetilde U(re^{i\theta})=r^p\widetilde h(\theta)$.
Lower semicontinuity gives $U\le\widetilde U$ since the two
functions agree almost everywhere. Conversely, integrating the
circle inequality in the radius gives
\[
 U(z)\ge\frac1{\pi a^2}\int_{|w-z|<a}U(w)\dd w
 =\frac1{\pi a^2}\int_{|w-z|<a}\widetilde U(w)\dd w
 \longrightarrow\widetilde U(z)\qquad(a\downarrow0).
\]
Thus $U=\widetilde U$ everywhere. Continuity and
\eqref{gap:circle} now give superharmonicity.
\end{proof}

We can now pass from polynomials to smooth functions.
Minimality follows by applying the mean inequality
successively to the increments of Lemma~\ref{low:transfer}.

\begin{proof}[Proof of Proposition~\ref{low:bellman-characterization}]
By Lemmas~\ref{bell:rotation} and~\ref{bell:regularity},
$B(x,v)=U(|v|+ix)$ is finite and continuous. For a smooth
real-valued function $f$ of mean zero, the Fourier sums of
$f$ and their transforms converge uniformly to $f$ and
$\RT f$, respectively. Lemma~\ref{bell:mean} therefore gives
\eqref{gap:step} for $f$.

Conversely, suppose that for some $D>0$ a continuous
$p$-homogeneous function $F\ge P_D$ satisfies~\eqref{gap:step}
in place of $B$. At the origin this gives
\[
 0=F(0,0)\ge\E F(f,\RT f)
 \ge\|\RT f\|_p^p-D^p\|f\|_p^p .
\]
Thus $D\ge S_2(p)$ by Lemma~\ref{low:transfer}. For the partial
sums $(X_j,Y_j)$ in that lemma, applying~\eqref{gap:step}
conditionally gives
\[
 \E\big[F(x+X_j,v+Y_j)\mid u_1,\ldots,u_{j-1}\big]
 \le F(x+X_{j-1},v+Y_{j-1}).
\]
Iteration gives $F(x,v)\ge\E P_D(x+X_N,v+Y_N)$ and hence $F\ge B_D$.
\end{proof}

For the rest of this section we take $C=S_2(p)$ and write
$B=B_C$ and $P=P_C$.

\subsection{The strict inequality above two}\label{strict:above}

We shall prove $S_2(p)>C_p$ by finding a smooth real-valued
function $f$ of mean zero on $\T^2$ for which
\[
 Z=|e_1+\RT f|+if,\qquad
 |\arg Z|\le\theta_p,\qquad \E\Re Z^p>1,
\]
where $\theta_p=\pi/(2p)$. We use principal powers, put $0^p=0$
and impose the condition on the argument only where $Z\ne0$.
The following consequence of the mean inequality~\eqref{gap:step}
explains the choice of this sector.

\begin{lemma}[The sector inequality]\label{above:sector}
Let $p>2$, $C=S_2(p)$ and $f$ be a smooth real-valued function
of mean zero on $\T^2$. If $Z=|e_1+\RT f|+if$ satisfies
$|\arg Z|\le\theta_p$ wherever $Z\ne0$, then
\begin{equation}\label{test}
 \E\Re Z^p-1\le (C^p-C_p^p)\sin^p\theta_p\,\E|\Im Z^p|.
\end{equation}
\end{lemma}

\begin{proof}
Recall that $U(y+ix)=B(x,ye_1)$ is superharmonic in the plane.
The map $w\mapsto w^{1/p}$ takes the right half-plane onto the
open sector $|\arg z|<\theta_p$. Thus $V(w)=U(w^{1/p})$ is
superharmonic in the right half-plane and homogeneous of degree one.
Hence $V$ is concave. Indeed, writing $V(a+ib)=a\,k(b/a)$ for
$a>0$, we have, in distributions,
\[
 \Delta V(a+ib)=\frac{1+(b/a)^2}{a}\,k''(b/a)\le0.
\]
Thus $k$ is concave. Applying its concavity with weights
proportional to the real parts proves the concavity of $V$.
By continuity this extends to the closed half-plane.
Put $d=(C^p-C_p^p)\sin^p\theta_p$. Since $V(i)=V(-i)\ge
P(\sin\theta_p,\cos\theta_p\,e_1)=-d$, concavity gives
\[
 V(a+ib)\ge aV(1)+|b|V(i)\ge aV(1)-d|b|.
\]
By radiality and~\eqref{gap:step},
$V(1)=B(0,e_1)\ge\E V(Z^p)$. Thus
$V(1)(\E\Re Z^p-1)\le d\,\E|\Im Z^p|$.
Now $V(1)\ge1$ by majorization and $d\ge0$ by~\eqref{pot:monotone},
which proves~\eqref{test}.
\end{proof}

If $S_2(p)=C_p$, Lemma~\ref{above:sector} gives $\E\Re Z^p\le1$.
We start with equality in one variable and ask whether a small
oscillation in the second variable can increase this mean.

For real $\varepsilon\ne0$, let $\RR^\varepsilon$ be the multiplier
with symbol
\[
 -i\frac{(k,\varepsilon\ell)}{\sqrt{k^2+\varepsilon^2\ell^2}},
 \qquad(k,\ell)\ne(0,0),
\]
and value zero at the origin. For positive rational $\varepsilon$
we may replace $\RT$ by $\RR^\varepsilon$ in~\eqref{test}.
Indeed, for $\varepsilon=m/q$ apply
\eqref{test} to $f(qx,my)$ and use invariance of normalized Haar
measure under this map. The test functions $f$ below have no
modes with $k=0$. For these functions the limit as $\varepsilon\downarrow0$ is
$\RR^0f=(H_xf,0)$, where $H_x$ is the periodic Hilbert transform
in the first variable.

We include $p=2$ in the construction for use in
Section~\ref{gap:two}. Fix $p\ge2$, $0<a<1/p$ and $0<\lambda<1$.
Write $z=e^{-ix}$ and
let $D$ be the multiplier $|k|$ in the variable $x$. Put
\[
 \begin{gathered}
 \beta=(p-2)a,\qquad b=\frac{1-\beta}{2},\qquad A=(1-\lambda z)^{-a},\\
 Y=i\big((1-\lambda z)^{-b}-1\big),\qquad W=DY,\qquad X=D^{-1}Y.
 \end{gathered}
\]
Here $A,Y,W,X$ are analytic functions of $z$ evaluated on the unit
circle, and $D^{-1}$ acts on functions of mean zero. For real
$\delta$ close to zero set
\[
 A_\delta=A+\delta W\cos y,\qquad f=\Im A_\delta,\qquad
 Z_\varepsilon=|e_1+\RR^\varepsilon f|+if .
\]
The parameter $\delta$ controls the amplitude of the perturbation
and $\varepsilon$ controls the relative size of the second frequency.
For $\varepsilon=0$ the mean stays equal to one even when $\delta$
is nonzero. We now compute its first change as $\varepsilon$ increases.

\begin{lemma}[The transverse perturbation]\label{above:variation}
For $p\ge2$, $0<a<1/p$ and $0<\lambda<1$, the functions
$Z_\varepsilon$ above satisfy $|\arg Z_\varepsilon|<\theta_p$
for all sufficiently small $|\delta|$ and $|\varepsilon|$. Moreover,
\begin{align}
 \E\Re Z_\varepsilon^p
 &=1+\varepsilon^2\left(\frac{\delta^2}{4}Q_\lambda(p)
          +O(\delta^3)\right)+O(\varepsilon^4), \label{expansion}\\
 Q_\lambda(p)
 &=p\,\E_x\left[
 \frac{\Re A^{p-1}}{\Re A}(\Im Y)^2
 -(p-1)\Re(A^{p-2}W)\Re X\right].\label{coefficient}
\end{align}
The expansion remains valid after one differentiation in $p$
with $a,\lambda$ fixed and $b=b(p)$.
\end{lemma}

\begin{proof}
This $f$ is real-valued, smooth and of mean zero. On negative
frequencies the Hilbert transform has multiplier $i$, so
$1+H_x f=\Re A_\delta$. Since $|\arg A|\le a\pi/2<\theta_p$,
$Z_0=A_\delta$ for small $|\delta|$, and $Z_\varepsilon$ stays
strictly inside the sector for small $|\varepsilon|$.
By the minimum principle $\Re A_\delta>0$ also inside the disk
for each $y$. The mean value property at $z=0$ gives
$\E\Re Z_0^p=1$ for all such $\delta$, since $A_\delta(0)=1$.

For fixed $\lambda<1$ the Fourier coefficients decay exponentially,
justifying termwise differentiation.
Only the modes $\ell=\pm1$ contribute to the change with
$\varepsilon$. Expanding their multipliers gives
\begin{align*}
 1+R_1^\varepsilon f&=\Re A_\delta
       -\tfrac12\varepsilon^2\delta\Re X\cos y+O(\varepsilon^4),\\
 R_2^\varepsilon f&=\varepsilon\delta\Im Y\sin y+O(\varepsilon^3).
\end{align*}
Figure~\ref{fig:transverse-perturbation} illustrates the frequency
scaling and the two contributions to the change in length.

\begin{figure}[htbp]
\centering
\resizebox{\linewidth}{!}{%
\begin{tikzpicture}[x=1pt,y=1pt,font=\small,inner sep=1pt,
  >={Stealth[length=3.8pt,width=3.4pt]}]
  \path[use as bounding box] (0,0) rectangle (356,194);
  \node[font=\normalsize] at (93,186) {Frequency flattening};
  \node at (93,174) {$(k,\ell)\longmapsto(k,\varepsilon\ell)$};
  \begin{scope}[shift={(93,108)}]
    \draw (0,-50) -- (0,50);
    \draw (-70,0) -- (70,0) node[right=2pt] {$k$};
    \foreach \k in {-3,-2,-1,1,2,3}{
      \node[font=\footnotesize] at ({20*\k},-56) {$\k$};
      \foreach \sign in {-1,1}{
        \draw[SteinGray,thin,->] ({20*\k},{35*\sign}) -- ({20*\k},{12.2*\sign});
        \fill[SteinBlue] ({20*\k},{38*\sign}) circle[radius=2.2pt];
        \fill[SteinRed] ({20*\k},{9*\sign}) circle[radius=2.2pt];
      }
    }
    \foreach \y/\lab in {38/1,9/\varepsilon,-9/-\varepsilon,-38/-1}
      \node[anchor=east,font=\footnotesize] at (-72,\y) {$\lab$};
  \end{scope}
  \node at (93,30) {$k\ne 0,\qquad\varepsilon\downarrow0$};
  \node[font=\normalsize] at (272,186) {Vector length};
  \node[SteinGray] at (272,174) {schematic};
  \begin{scope}[shift={(207,82)}]
    \draw[->] (0,0) -- (0,69);
    \draw[->] (0,0) -- (131,0);
    \node[below left=0.4pt] at (0,0) {$0$};
    \node at (45,65) {$u>0,\qquad c,v\in\mathbb R$};
    \draw[SteinGray,thin] (98,0) -- (98,6) -- (104,6);
    \draw[SteinRed,line width=1.35pt] (104,0) -- (104,39)
      node[midway,right=4pt] {$\varepsilon v$};
    \draw[SteinBlue,line width=1.55pt,-{Stealth[length=6pt,width=5pt]}]
      (0,0) -- (104,39);
    \node at (52,-13) {$u+\varepsilon^2 c$};
  \end{scope}
  \node at (272,36) {$\sqrt{(u+\varepsilon^2 c)^2+\varepsilon^2v^2}$};
  \node at (272,15)
    {$\displaystyle =u+\varepsilon^2\!\left(c+\frac{v^2}{2u}\right)+O(\varepsilon^4)$};
\end{tikzpicture}%
}
\caption{The transverse perturbation. Anisotropic scaling replaces the
frequency rows $(k,\pm1)$ by $(k,\pm\varepsilon)$, with $k\ne0$.
A transverse component of order $\varepsilon$ changes the vector length
at order $\varepsilon^2$. This contribution and the longitudinal
second-order correction both enter $Q_\lambda(p)$. The vector drawing
is schematic and illustrates the expansion for a positive longitudinal
component.}
\label{fig:transverse-perturbation}
\end{figure}
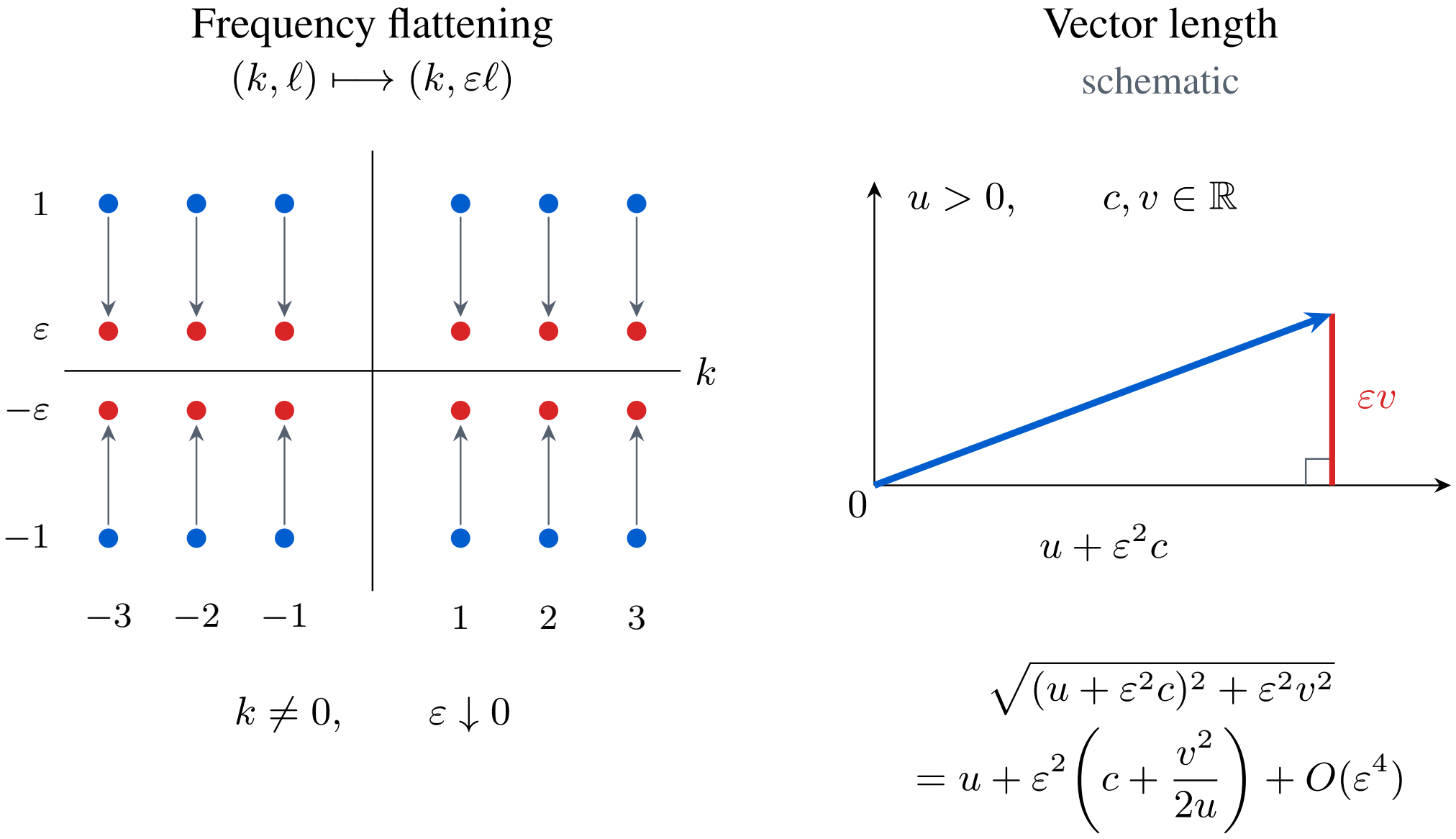

The coefficient of $\varepsilon^2$ in the expansion of
$|e_1+\RR^\varepsilon f|$ is
\[
 -\frac{\delta}2\Re X\cos y
 +\frac{\delta^2(\Im Y)^2\sin^2 y}{2\Re A_\delta}.
\]
Multiply by $p\Re A_\delta^{p-1}$, expand in $\delta$ and use
$\E_y\cos y=0$ and $\E_y\cos^2y=\E_y\sin^2y=1/2$.
This gives~\eqref{expansion} and~\eqref{coefficient}. The same
calculation applies after differentiation in $p$ since the Fourier
coefficients and their $p$ derivatives decay exponentially for
fixed $\lambda<1$ and $\Re A_\delta$ is bounded away from zero.
\end{proof}

It remains to make $Q_\lambda(p)$ positive. The reason for the
choice $2b+\beta=1$ now becomes clear. As $\lambda\uparrow1$,
the two terms in~\eqref{coefficient} have the same logarithmic
order, so we can compare their leading coefficients.

\begin{lemma}[The logarithmic term]\label{above:logarithm}
For $p\ge2$ and $0<a<1/p$, as $\lambda\uparrow1$ we have
\begin{equation}\label{logterm}
 Q_\lambda(p)=\frac{G_p(\pi/2)}{\pi}\log\frac1{1-\lambda}+O(1),
\end{equation}
where
\[
 G_p(t)=p\frac{\cos((p-1)at)}{\cos(at)}\cos^2(bt)
 -\frac{p(p-1)b}{1-b}\sin((2-b)t)\sin((1-b)t).
\]
The error stays bounded after one differentiation in $p$ as well.
\end{lemma}

\begin{proof}
Put $w=1-\lambda e^{-ix}=\rho e^{it}$. Then
$W=ib(1-w)w^{-b-1}$ and $\dd X/\dd w=-i(w^{-b}-1)/(1-w)$.
The limit of $X$ at $w=0$ is purely imaginary by integration along
the real axis, starting at $w=1$. Consequently
\[
 \Re X=\frac{\rho^{1-b}}{1-b}\sin((1-b)t)+O(\rho),\qquad
 \Im Y=\rho^{-b}\cos(bt)-1.
\]
The error for $\Re X$ is $O(\rho)$ also after differentiation in
$b$ on compact subintervals of $(0,1)$. In~\eqref{coefficient}
the leading term of the integrand, including $p$, is
$\rho^{-1}G_p(t)$. The remainder and its $p$ derivative are bounded
near $w=0$ by $K\rho^{b_0-1}(1+|\log\rho|)$, with $K$ and
$0<b_0<b$ chosen locally uniformly in $p$. The leading exponent
is independent of $p$.
For $h=1-\lambda$ and $h\le|x|\le1$,
\[
 \rho^{-1}=|x|^{-1}+O(1+h/x^2),\qquad
 t=\operatorname{sgn}(x)\pi/2+O(|x|+h/|x|).
\]
The integrals over $|x|<h$ and $1<|x|\le\pi$ are bounded. Since
$G_p$ is even, this proves~\eqref{logterm}, also after differentiation.
\end{proof}

By Lemma~\ref{above:logarithm} it suffices to choose $a$ so that
$G_p(\pi/2)>0$. At $a=1/p$ the two terms cancel. We show that
decreasing $a$ slightly gives the desired sign.

\begin{lemma}[The sign of the coefficient]\label{above:sign}
For each $p>2$ we have $G_p(\pi/2)>0$ whenever $a<1/p$ is
sufficiently close to $1/p$.
\end{lemma}

\begin{proof}
At $t=\pi/2$ the ratio of the first term of $G_p$ to the positive
quantity subtracted from it is
\begin{equation}\label{ratio}
 D(p,a)=\frac{1+\beta}{(p-1)(1-\beta)}
 \frac{\cos((p-1)\pi a/2)}{\cos(\pi a/2)}
 \cot\frac{\pi b}{2}.
\end{equation}
For $p>2$, $D(p,1/p)=1$ and differentiation gives
\[
 \left.\partial_a\log D(p,a)\right|_{a=1/p}
   =\frac p2\left(\frac{p(p-2)}{p-1}-\pi\cot\frac{\pi}{p}\right)<0.
\]
For the sign, we use the elementary trigonometric argument in
Huang~\cite[Lemma~5.2]{Separation} and Domelevo and
Petermichl~\cite[Section~15.4]{DPVector}. Set
\[
 L(x)=x(\pi-x)\cos x-(\pi-2x)\sin x,
 \qquad 0\le x\le\frac\pi2.
\]
Then
\[
 L(0)=L(\pi/2)=0,\qquad
 L'(x)=\bigl(2-x(\pi-x)\bigr)\sin x.
\]
On $(0,\pi/2)$, the function $x(\pi-x)$ increases strictly from
$0$ to $\pi^2/4>2$. Thus $L'$ changes sign exactly once, from
positive to negative. It follows that $L(x)>0$ throughout this
interval. Dividing by $x(\pi-x)\sin x>0$ gives
\[
 \cot x>\frac1x-\frac1{\pi-x},\qquad 0<x<\frac\pi2.
\]
Taking $x=\pi/p$ yields
\[
 \pi\cot\frac\pi p>\frac{p(p-2)}{p-1},
\]
which proves the required strict negativity.
Consequently $D(p,a)>1$ for $a$ just below $1/p$, as required.
\end{proof}

\begin{proof}[Proof of $S_2(p)>C_p$ for $p>2$]
Choose $a$ as in Lemma~\ref{above:sign}. By~\eqref{logterm}
we can fix $\lambda<1$ so close to one that $Q_\lambda(p)>0$.
By Lemma~\ref{above:variation}, taking $\delta>0$ sufficiently
small makes the coefficient of $\varepsilon^2$ in~\eqref{expansion}
positive. Finally, for a sufficiently small positive rational
$\varepsilon$, the function $Z_\varepsilon$ lies in the sector
and $\E\Re Z_\varepsilon^p>1$. Applying~\eqref{test} to the
rescaled function gives $S_2(p)>C_p$.
\end{proof}

\subsection{The behavior near two}\label{gap:two}

The perturbation also shows that $S_d(p)$ grows faster than $C_p$
to first order as $p\downarrow2$, for every $d\ge2$.

We first verify that $\log S_d(p)$ is convex in $1/p$. Write $S_d(p)$ as the supremum of the norms of the scalar
operators $f\mapsto e\cdot\RR f$ over measurable real unit vector
fields $e$. Indeed, for each $f$ take $e=\RR f/|\RR f|$ where
$\RR f\ne0$. Each scalar operator has the same norm on real-valued
and complex-valued functions, as one sees by applying the real
estimate to $\Re(e^{i\theta}f)$ and integrating
the $p$th powers in $\theta$. Apply the Riesz--Thorin theorem and
take suprema. In particular $S_d'(2+)$ exists. The same conclusion
holds for $S_*$, since $\log S_* =\sup_d\log S_d$ is finite-valued
by Stein's theorem and convex in $1/p$.

At $p=2$, $D(2,a)=1$ for all $0<a<1/2$. This time we differentiate
in $p$ with $a$ fixed. We obtain
\[
 \left.\partial_p\log D(p,a)\right|_{p=2}
 =2a-1+\frac{\pi a}{2}\left(1-\tan\frac{\pi a}{2}\right).
\]
The expression on the right vanishes at $a=1/2$ and its derivative
there is $2-\pi^2/4<0$. Thus, for $a$ slightly less than $1/2$,
$\partial_p G_p(\pi/2)|_{p=2}>0$. By~\eqref{logterm} we may therefore choose
$\lambda$ with $Q_\lambda'(2)>0$.

For every smooth real-valued $f$ of mean zero and $\varepsilon>0$,
Plancherel's theorem gives
$\E\Re Z_\varepsilon^2=1$. Hence when we differentiate the left side
of~\eqref{expansion} at $p=2$, the variation in $f$ coming from
$b(p)$ contributes zero. Taking $\delta>0$ small and then a small
positive rational $\varepsilon$ gives a \emph{fixed} function, evaluated
at $b=1/2$, for which
\[
 \E\Re(Z_\varepsilon^2\log Z_\varepsilon)>0 .
\]
Write $Z=Z_\varepsilon$ for this choice. Its range is a compact
subset of $|\arg Z|<\pi/4$, disjoint from zero. Thus~\eqref{test}
applies to the same $Z$ for $p>2$ sufficiently close to two. Since
$S_2(2)=1$, dividing~\eqref{test} by $p-2$ and letting
$p\downarrow2$ gives
\begin{equation}\label{slope}
  S_2'(2+)-\pi/4
 \ge\frac{\E\Re(Z^2\log Z)}{\E|\Im Z^2|}>0.
\end{equation}
Here $\sin^2(\pi/4)=1/2$, and
$(S_2(p)^p-C_p^p)/(S_2(p)-C_p)\to2$. The denominator on the
right of~\eqref{slope} is positive since $\Re Z>0$ and $f$ is
nonzero. By~\eqref{pot:monotone} and Plancherel's theorem the
same strict lower estimate holds in every dimension $d\ge2$.

\subsection{The constant of Davis and Os\k{e}kowski}\label{strict:davis}

For the remainder of this section let $1<p<2$. We use two
representations of the Davis function, one for the differential
comparison and the other for the cubic moment calculation in
Proposition~\ref{low:quantitative-prop}. The same function enters
the martingale estimate in Section~\ref{upper:martingale}.

Let $G$ be a standard real Gaussian variable and $\E_G$ denote
expectation with respect to its law. We use the principal branch
of the complex power. For $x,r,s\ge0$ put
\begin{equation}\label{low:gaussian}
 \Phi_p(x,r)=\E_G\operatorname{Re}(x+irG)^p,\qquad
 \phi_p(s)=\Phi_p(s,1).
\end{equation}
With $\beta=2-p$, the Laplace integral and the Gaussian
characteristic function give
\begin{equation}\label{low:J}
 I(s)=\E_G(s+iG)^{-\beta}=\frac1{\Gamma(\beta)}
 \int_0^\infty t^{\beta-1}e^{-st-t^2/2}\dd t .
\end{equation}
Gaussian integration by parts yields
\begin{equation}\label{low:phi}
 \phi_p=(s^2-p+1)I-sI',\quad
 \phi_p'=p(sI-I'),\quad \phi_p''=p(p-1)I .
\end{equation}
These identities hold first for $s>0$ and then by continuity at zero.
Thus $\mathcal L_p\phi_p=\phi_p''-s\phi_p'+p\phi_p=0$.
Since $\phi_p(s)\sim s^p$ at infinity by~\eqref{low:gaussian},
we have $\phi_p(s)=e^{s^2/4}D_p(s)$. By~\eqref{low:phi},
$\phi_p$ increases strictly from a negative value and has a unique
positive zero $z=z_p$. The first two moments of the
normalized density in~\eqref{low:J} satisfy
\begin{equation}\label{low:moments}
 m=-I'/I,\qquad k=I''/I=\beta-sm,\qquad z^2+zm(z)=p-1,
\end{equation}
by integration by parts and~\eqref{low:phi}. Hence $z^2<p-1$ and
$m(z)\to\sqrt{2/\pi}$ as $p\downarrow1$ by dominated convergence
in~\eqref{low:J}. This gives
\begin{equation}\label{low:zero}
 z_p\sim\sqrt{\pi/2}\,(p-1)\qquad (p\downarrow1).
\end{equation}

\subsection{The strict inequality below two}\label{strict:below}

For $1<p<2$ we shall prove more than the strict inequality
$S_2(p)>1/z_p$. The size of the gap will be useful both near
one and near two in Section~\ref{sec:endpoint-ratio}.

\begin{proposition}\label{low:quantitative-prop}
There is an absolute constant $c\in(0,1)$ such that
\begin{equation}\label{low:quantitative}
 S_2(p)\ge\frac1{z_p(1-c(2-p))},\qquad 1<p<2.
\end{equation}
\end{proposition}

As in Section~\ref{strict:bellman}, let $C=S_2(p)$ and $B=B_C$.
Put $b(s)=B(s,e_1)$, $\phi=\phi_p$ and $z=z_p$. We shall use
the mean inequality~\eqref{gap:step} twice. First we take an
increment perpendicular to $e_1$ and compare $b$ with $\phi$.
This gives $C\ge1/z$. When $C$ is close to $1/z$, it also
gives a lower bound for $b$ in terms of a multiple of $\phi$
with a small error. We then test
\eqref{gap:step} with a function of both variables. The first
two moments cancel, and the third gives the desired gap.

\begin{lemma}[Perpendicular increments]\label{belowgap:differential}
In the sense of distributions on $\R$,
\begin{equation}\label{low:ineq}
 \mathcal L_p b=b''-sb'+pb\le0.
\end{equation}
Moreover, $b'$ has a representative of locally bounded variation
whose jumps can only be downwards.
\end{lemma}

\begin{proof}
Take $f=\eta\cos u_2$ in~\eqref{gap:step}. Since
$\RT f=\eta\sin u_2\,e_2$ is perpendicular to $e_1$,
homogeneity and radiality give
\[
 b(s)\ge\E\left[R^p b\left(\frac{s+\eta\cos t}{R}\right)\right],
 \qquad R=(1+\eta^2\sin^2t)^{1/2},
\]
where $t$ is uniform on $[0,2\pi]$. Figure~\ref{fig:davis-increments}
compares these increments with the circular increments
used in~\eqref{gap:circle}.

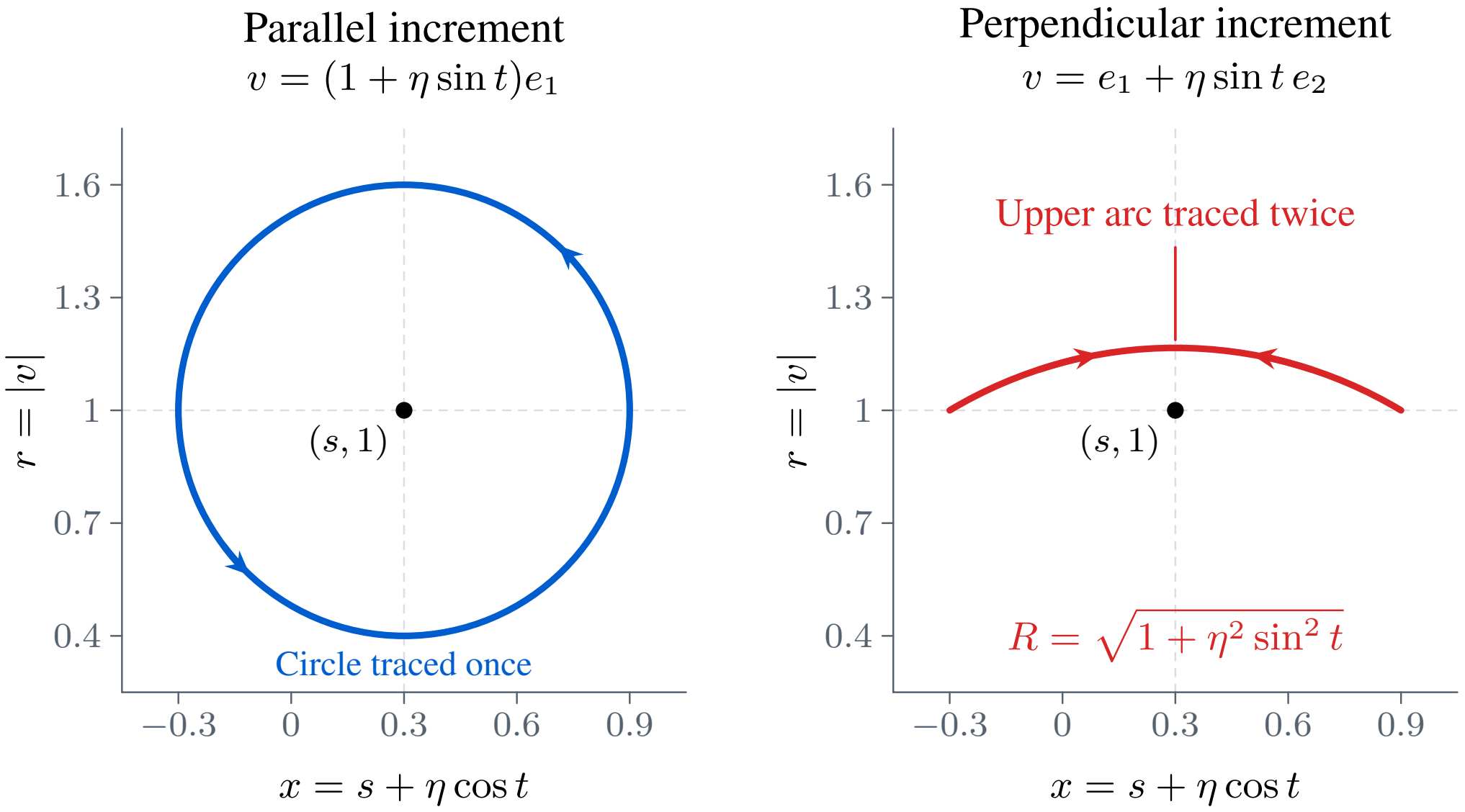
\begin{figure}[htbp]
\centering
\resizebox{\linewidth}{!}{%
\begin{tikzpicture}[x=1pt,y=1pt,font=\small,inner sep=1pt,
  >={Stealth[length=5.6pt,width=4.8pt]},line cap=round]
  \path[use as bounding box] (0,0) rectangle (356,193);
  \foreach \cx in {94,269}{
    \begin{scope}[shift={(\cx,98)}]
      \draw[SteinGrid,dash pattern=on 1.8pt off 1.8pt]
        (-64,0) -- (64,0) (0,-64) -- (0,64);
      \draw[SteinGray] (-64,64) -- (-64,-64) -- (64,-64);
      \foreach \t/\lab in {-2/-0.3,-1/0,0/0.3,1/0.6,2/0.9}
        \draw[SteinGray] ({25.6*\t},-64) -- ++(0,-2.5)
          node[below=1pt,font=\footnotesize] {$\lab$};
      \foreach \t/\lab in {-2/0.4,-1/0.7,0/1,1/1.3,2/1.6}
        \draw[SteinGray] (-64,{25.6*\t}) -- ++(-2.5,0)
          node[left=1pt,font=\footnotesize] {$\lab$};
      \node[rotate=90] at (-86,0) {$r=|v|$};
      \node at (0,-86) {$x=s+\eta\cos t$};
      \fill (0,0) circle[radius=1.9pt];
      \node[below left=3pt,font=\footnotesize] at (0,0) {$(s,1)$};
    \end{scope}
  }
  \begin{scope}[shift={(94,98)}]
    \node[font=\normalsize] at (0,87) {Parallel increment};
    \node at (0,75) {$v=(1+\eta\sin t)e_1$};
    \draw[SteinBlue,line width=1.5pt] (0,0) circle[radius=51.2pt];
    \foreach \a in {37,217}
      \draw[SteinBlue,line width=1.5pt,->] (\a:51.2pt)
        arc[start angle=\a,delta angle=10,radius=51.2pt];
    \node[SteinBlue,font=\footnotesize] at (0,-57.5) {Circle traced once};
  \end{scope}
  \begin{scope}[shift={(269,98)}]
    \node[font=\normalsize] at (0,87) {Perpendicular increment};
    \node at (0,75) {$v=e_1+\eta\sin t\,e_2$};
    \begin{scope}[shift={(0,-85.33333)}]
      \draw[SteinRed,line width=1.5pt] (59.03624:99.51491pt)
        arc[start angle=59.03624,end angle=120.96376,radius=99.51491pt];
      \foreach \a/\da in {72/8,108/-8}
        \draw[SteinRed,line width=1.5pt,->] (\a:99.51491pt)
          arc[start angle=\a,delta angle=\da,radius=99.51491pt];
    \end{scope}
    \draw[SteinRed,semithick] (0,16) -- (0,37);
    \node[SteinRed] at (0,44) {Upper arc traced twice};
    \node[SteinRed] at (0,-51) {$R=\sqrt{1+\eta^2\sin^2t}$};
  \end{scope}
\end{tikzpicture}%
}
\caption{Parallel and perpendicular increments in the scalar--radial
plane. Parallel increments trace a circle centered at $(s,1)$.
Perpendicular increments trace the upper arc
$(x-s)^2+r^2=1+\eta^2$, $r\ge1$, twice. The drawing uses $s=0.3$
and $\eta=0.6$. As $\eta\to0$, the radial displacement is quadratic.
After homogeneity is applied, it supplies the terms $-sb'+pb$ in the
Davis differential operator $\mathcal L_pb=b''-sb'+pb$.}
\label{fig:davis-increments}
\end{figure}

To compute the second variation without differentiating $b$,
multiply the mean inequality by a nonnegative
$\psi\in C_c^\infty(\R)$ and integrate in $s$. After a change
of variables, the factor multiplying $b(s)$ on the right is
\[
 \E[R^{p+1}\psi(Rs-\eta\cos t)]
 =\psi(s)+\frac{\eta^2}4\big(\psi''(s)+s\psi'(s)+(p+1)\psi(s)\big)
 +o(\eta^2),
\]
uniformly on a fixed compact set containing the supports.
The expression in parentheses is $\mathcal L_p^*\psi$, which
proves~\eqref{low:ineq}. Thus $\mu=-\mathcal L_p b$ is a
positive Radon measure and
\[
 \big(e^{-s^2/2}b'\big)'
 =-p e^{-s^2/2}b\dd s-e^{-s^2/2}\mu.
\]
The right-hand side is locally finite and its atoms are
nonpositive. This proves the assertion about $b'$.
\end{proof}

We compare $b$ with the solution $\phi$ of $\mathcal L_p\phi=0$.
The sign of $\phi$ determines the direction of the comparison.
Introduce the weighted Wronskian
\[
 W(s)=e^{-s^2/2}(\phi b'-\phi'b)(s),\qquad s\ge0.
\]
We first examine what happens at the zero of $\phi$.

\begin{lemma}[Comparison at the Davis zero]\label{belowgap:contact}
We have
\begin{equation}\label{low:contact}
 -D\le b(z)\le0,\qquad D=(Cz)^p-1 .
\end{equation}
Moreover, $b/\phi$ is nondecreasing on $(z,\infty)$. If $C=1/z$,
then $b(s)=-p\phi(s)/(z\phi'(z))$ for all $s\ge z$.
\end{lemma}

\begin{proof}
Differentiating in the sense of distributions gives
\[
 W'=e^{-s^2/2}\phi\,\mathcal L_p b=-e^{-s^2/2}\phi\mu .
\]
By Lemma~\ref{belowgap:differential}, $\mu\ge0$. Thus $W$ is
nondecreasing on $[0,z]$ and nonincreasing on $[z,\infty)$.
Since $\phi(z)=0$, the measure $W'$ has no atom at $z$, so $W$
is continuous there. We claim that $W\ge0$ on $[z,\infty)$.
Otherwise, from some point on,
\[
 (b/\phi)'=e^{s^2/2}W/\phi^2\le-\varepsilon e^{s^2/2}/\phi^2
\]
for some $\varepsilon>0$. Since $\phi(s)\sim s^p$, integration
would give $b/\phi\to-\infty$, contrary to $b(s)\ge1-C^ps^p$.
This proves the claim and the monotonicity of $b/\phi$.
At $z$ we obtain
\[
 0\le W(z)=-e^{-z^2/2}\phi'(z)b(z).
\]
Now $\phi'(z)>0$ and $b(z)\ge1-C^pz^p$, proving~\eqref{low:contact}.

If $C=1/z$, then $b(z)=W(z)=0$. Consequently $W$ vanishes on
$[z,\infty)$ and $b$ is a multiple of $\phi$ there. Since $b$
touches $1-C^ps^p$ from above at $z$, we have
$b'(z-)\le-p/z\le b'(z+)$. By Lemma~\ref{belowgap:differential}
the two derivatives agree. Thus the multiple is $-p/(z\phi'(z))$,
precisely the coefficient in Os\k{e}kowski's
function~\eqref{mart:majorant}.
\end{proof}

In particular $C\ge1/z$. To measure the gap, fix a large $L$
and choose the multiple $\gamma\phi$ that agrees with $b$ at $L$.
We need a lower bound for $b$ on both sides of $L$ and a bound
for $-\gamma$ that retains its dependence on $p$.

\begin{lemma}[Comparison when the gap is small]\label{belowgap:comparison}
For each $L\ge12$ there are constants $K_L,d_L>0$, independent
of $p$, such that if $D\le d_L$, then
\begin{equation}\label{low:compare}
 \gamma=\frac{b(L)}{\phi(L)}\le-\frac{c_0}{p-1},\qquad
 b(s)\ge\gamma\phi(s)-K_LD\quad(s\ge2),
\end{equation}
where $c_0>0$ is absolute.
\end{lemma}

\begin{proof}
To compare across the zero of $\phi$, subtract from $b$ a
solution of the Davis equation which agrees with $b$ at $z$
and vanishes at $L$. For this purpose let $\chi$ solve
\[
 \mathcal L_p\chi=0,\qquad \chi(z)=1,\qquad \chi(L)=0.
\]
Both $\chi$ and $\phi$ are bounded on $[0,L]$ uniformly in $p$.
Indeed, $\phi$ extends continuously to $p=1,2$ by~\eqref{low:gaussian},
with $\phi_1(s)=s$ and $\phi_2(s)=s^2-1$. Thus $\phi(L)$ is bounded
away from zero. If $\chi_0$ is the solution with
$\chi_0(z)=1$, $\chi_0'(z)=0$, then
$\chi=\chi_0-\chi_0(L)\phi/\phi(L)$. The bound follows by
continuous dependence on the initial data and on $p$, since
$0<z<1$.

For $s\ne z$ the quotient $H=(b-b(z)\chi)/\phi$ is locally
absolutely continuous. The weighted Wronskian of $\phi$ and
$b(z)\chi$ is constant and equals $W(z)$. Since $W$ has its
maximum at $z$,
\[
 H'(s)=\frac{e^{s^2/2}}{\phi(s)^2}\big(W(s)-W(z)\big)\le0
 \quad\text{a.e.}
\]
The numerator of $H$ vanishes at $z$. Since $b'$ has one-sided
limits and $\phi'(z)>0$,
\[
 H(z\pm)=\frac{b'(z\pm)-b(z)\chi'(z)}{\phi'(z)}.
\]
It follows from Lemma~\ref{belowgap:differential} that
\[
 H(z+)-H(z-)=\frac{b'(z+)-b'(z-)}{\phi'(z)}\le0 .
\]
Thus $H$ is nonincreasing across $z$ as well.

Choose $K_L$ so that $|\chi|\le K_L$ on $[0,L]$ and take
$d_L=1/(2K_L)$. Since $b(0)\ge1$, Lemma~\ref{belowgap:contact}
gives $b(0)-b(z)\chi(0)\ge1/2$ when $D\le d_L$. Also
$-\phi(0)=-\cos(\pi p/2)\E_G|G|^p\asymp p-1$. Hence
\[
 \gamma=H(L)\le H(0)=\frac{b(0)-b(z)\chi(0)}{\phi(0)}
 \le-\frac{c_0}{p-1}.
\]
For $2\le s\le L$, use $H(s)\ge H(L)$ and $\phi(s)>0$ to get
$b(s)\ge\gamma\phi(s)+b(z)\chi(s)\ge\gamma\phi(s)-K_LD$.
For $s\ge L$ we have $b(s)\ge\gamma\phi(s)$ by the monotonicity
of $b/\phi$ in Lemma~\ref{belowgap:contact}.
\end{proof}

We now return to the mean inequality. When $D\le d_L$,
Lemma~\ref{belowgap:comparison} gives $\gamma<0$. We therefore
seek an increment for which the mean of the Davis function
is strictly smaller than its value at $(L,e_1)$. The first
moments cancel by the mean zero condition and the second by
Plancherel's theorem. The choice of frequencies in
Figure~\ref{fig:cubic-frequencies} makes the third moment
nonzero.

\begin{lemma}[The cubic moment]\label{belowgap:cubic}
On $\T^2$ put
\[
 g=(1+\cos u_1)(1+\cos u_2)-1,\qquad v=\RT g,\qquad
 x=L-g,\qquad r=|e_1-v|.
\]
Let $\E_u$ denote normalized torus average and put $M=p(p-1)(2-p)$.
As $L\to\infty$, uniformly for $1<p<2$,
\begin{equation}\label{low:cubic}
 \phi_p(L)-\E_u\Phi_p(x,r)
 =ML^{p-3}\left(\frac{\sqrt2-1}{4}+O(L^{-1})\right).
\end{equation}
\end{lemma}

\begin{proof}
The first component of $v$ is
$\sin u_1(1+\cos u_2/\sqrt2)$, and the other is given by
symmetry. Thus $\E_u g=\E_u v=\E_u(gv)=0$ and
\[
 \E_u g^2=\E_u|v|^2=5/4,\qquad
 \E_u g^3=3/2,\qquad \E_u(g|v|^2)=1/\sqrt2.
\]
Indeed, in the expansion of $g^3$ only
$6\cos^2u_1\cos^2u_2$ has nonzero mean, and
$\E_u(gv_1^2)=\E_u(gv_2^2)=1/(2\sqrt2)$.

\begin{figure}[htbp]
\centering
\resizebox{0.84\linewidth}{!}{%
\begin{tikzpicture}[x=1pt,y=1pt,font=\small,inner sep=1pt,
  >={Stealth[length=4pt,width=3.6pt]}]
  \path[use as bounding box] (0,0) rectangle (300,157);
  \node[font=\normalsize] at (83,147) {Fourier support of $g$};
  \begin{scope}[shift={(83,72)}]
    \foreach \t in {-45,45}
      \draw[SteinGrid,densely dotted] (-61,\t) -- (61,\t)
        (\t,-60) -- (\t,60);
    \draw[->] (-58,0) -- (62,0) node[below right] {$k_1$};
    \draw[->] (0,-58) -- (0,62) node[right=1pt] {$k_2$};
    \node[below left=2pt,font=\footnotesize] at (0,0) {$0$};
    \foreach \t in {-1,1}{
      \node[below=3pt,font=\footnotesize] at ({45*\t},0) {$\t$};
      \node[left=3pt,font=\footnotesize] at (0,{45*\t}) {$\t$};
    }
    \begin{scope}[SteinGray,line width=0.95pt]
      \draw[->] (0,0) -- (41,0) node[midway,above=3pt] {$a$};
      \draw[->] (45,0) -- (45,41) node[midway,right=3pt] {$b$};
      \draw[->] (45,45) -- (0,0) node[midway,above left=2pt] {$-c$};
    \end{scope}
    \foreach \i in {-45,45}{
      \filldraw[fill=SteinBlue,draw=white] (\i,0) circle[radius=3pt];
      \filldraw[fill=SteinBlue,draw=white] (0,\i) circle[radius=3pt];
      \foreach \j in {-45,45}
        \filldraw[fill=SteinRed,draw=white] (\i,\j) circle[radius=2.55pt];
    }
  \end{scope}
  \begin{scope}[shift={(166,0)},every node/.style={anchor=west}]
    \node[font=\normalsize] at (0,132) {Fourier coefficients};
    \fill[SteinBlue] (4,116) circle[radius=3pt];
    \node at (12,116) {$\widehat g(\pm1,0)=\widehat g(0,\pm1)=\tfrac12$};
    \fill[SteinRed] (4,97) circle[radius=2.55pt];
    \node at (12,97) {$\widehat g(\pm1,\pm1)=\tfrac14$};
    \node[font=\normalsize] at (0,70) {One cubic resonance};
    \node at (0,55) {$a=(1,0),\quad b=(0,1)$};
    \node at (0,40) {$c=(1,1),\quad a+b-c=0$};
    \node[SteinGray,font=\footnotesize] at (0,20) {The origin is not a Fourier mode.};
  \end{scope}
\end{tikzpicture}%
}
\caption{The Fourier support of
$g=(1+\cos u_1)(1+\cos u_2)-1$.
The four axis frequencies have Fourier coefficient $1/2$, and the four
diagonal frequencies have coefficient $1/4$. The highlighted zero-sum
triple illustrates a contribution to the cubic averages. The second moments agree,
whereas the cubic combination is
$-\E_u g^3+3\E_u(g|v|^2)=3(\sqrt2-1)/2>0$.}
\label{fig:cubic-frequencies}
\end{figure}
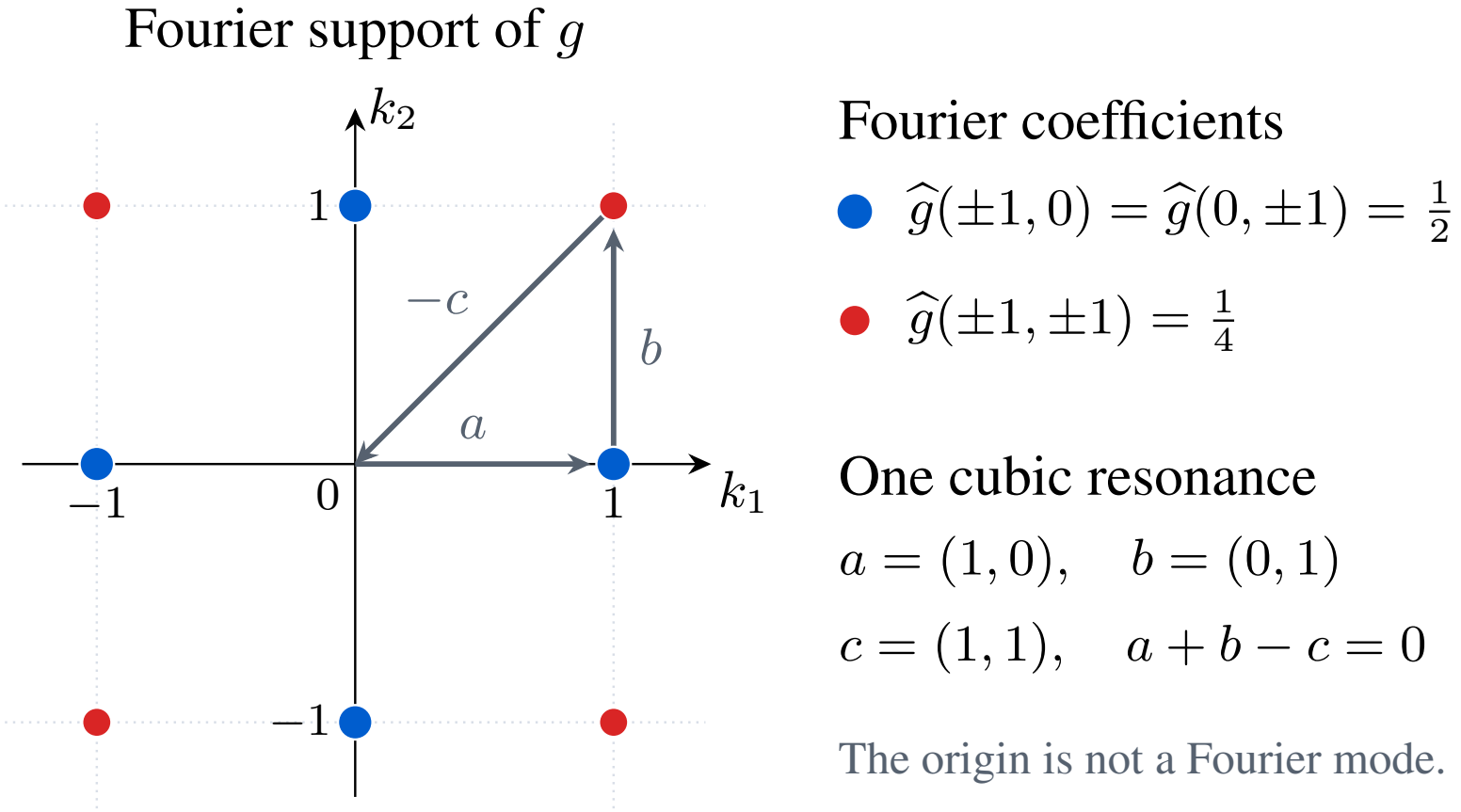

By~\eqref{low:gaussian} we need to expand $(L+Z)^p$ at $L$ for
$Z=-g+irG$ and for $Z=iG$, with $G$ independent of $u$. Write
$\E_{u,G}$ for expectation under the product of torus measure
and the Gaussian law. In both cases
$\Re\E_{u,G}Z=0$ and $\Re\E_{u,G}Z^2=-1$. The third moment of
$iG$ vanishes, whereas
\[
 \operatorname{Re}\E_{u,G}(-g+irG)^3
 =-\E_u g^3+3\E_u(g|e_1-v|^2)=3(\sqrt2-1)/2.
\]
Since $\binom p3=-M/6$, this gives the leading term in
\eqref{low:cubic}. For $L\ge12$ the segments from $L$ to $L+Z$
lie in $\operatorname{Re}w\ge L-3$, and $|g|\le3$, $r\le4$.
The fourth derivative of $w^p$ is $M(3-p)w^{p-4}$. Thus both
Taylor remainders are bounded in expectation by
$KML^{p-4}\E_G(3+4|G|)^4$ with $K$ absolute.
\end{proof}

The factor $p-1$ in the cubic moment cancels the factor
$1/(p-1)$ in the lower bound for $-\gamma$. This is why the
estimate for $D$ remains uniform as $p\downarrow1$.

\begin{proof}[Proof of Proposition~\ref{low:quantitative-prop}]
By Lemma~\ref{belowgap:cubic}, we can fix $L\ge12$, independently
of $p$, so that the expression in parentheses in~\eqref{low:cubic}
is at least $(\sqrt2-1)/8$. Suppose first that $D\le d_L$.
Apply~\eqref{gap:step} at $(L,e_1)$ with $f=-g$. Since
$x\ge L-3\ge2r$ and $r\le4$, homogeneity and
Lemma~\ref{belowgap:comparison} give
\[
 \gamma\phi(L)=b(L)\ge\E_u B(x,e_1-v)
 \ge\gamma\E_u\Phi_p(x,r)-4^p K_LD .
\]
Indeed, for $r>0$ we have $B(x,e_1-v)=r^p b(x/r)$ and
$\Phi_p(x,r)=r^p\phi(x/r)$. At $r=0$ use continuity. Consequently,
\[
 4^p K_LD\ge(-\gamma)\big(\phi(L)-\E_u\Phi_p(x,r)\big)
 \ge\frac{c_0(\sqrt2-1)}{8L^2}(2-p),
\]
since $pL^{p-3}\ge L^{-2}$. For $D>d_L$ we have
$D\ge d_L(2-p)$. Thus $D\ge c_2(2-p)$ in both cases, with
$c_2>0$ absolute.

Finally, $Cz=(1+D)^{1/p}\ge(1+c_2(2-p))^{1/2}$. Set
$c=1-(1+c_2)^{-1/2}\in(0,1)$. By convexity,
$(1+c_2t)^{-1/2}\le1-ct$ for $0\le t\le1$.
Taking $t=2-p$ proves~\eqref{low:quantitative}.
\end{proof}

\section{Upper bounds below \texorpdfstring{$L^2$}{L2}}\label{ch:below}\label{sec:below-upper}

We prove Theorem~\ref{thm:upper} and Corollary~\ref{cor:strict-bw}
below two. We first use stochastic integrals to obtain a bound that
retains the dependence on the dimension. We then use the relations
among the components of a harmonic gradient. The Davis function gives
our best estimate in the plane, while Burkholder's function gives
the dimension-free estimate.

\Needspace{5\baselineskip}
\begin{theorem}\label{below:main}
Let $1<p<2$, and let $z_p$ be the positive zero of the parabolic
cylinder function $D_p$. For every $d\ge2$ we have
\[
 S_d(p)\le\frac{2(d+1)}{(d+3)z_p}.
\]
\end{theorem}

\noindent\begin{minipage}{\linewidth}
\setlength{\parindent}{1.5em}
\linespread{1}\fontsize{10.5}{12.65}\selectfont
\setlength{\abovedisplayskip}{6pt plus 2pt minus 3pt}
\setlength{\belowdisplayskip}{6pt plus 2pt minus 3pt}
\setlength{\belowdisplayshortskip}{4pt plus 1pt minus 2pt}
\proofoutline{Outline of the upper bounds for \texorpdfstring{$1<p<2$}{1 < p < 2}}

\noindent\textit{Where does the factor two enter?}
As in Section~\ref{classic:martingales}, follow $u=P_y f$ along
$Z_t=(x+B_t,h+B_t^0)$ until the first exit time $\tau$ from the
upper half-space. With $a_t=u_y(Z_t)$ and $b_t=\nabla_xu(Z_t)$,
consider, for $t<\tau$,
\[
 \mathrm dX_t=a_t\dd B_t^0+b_t\cdot\mathrm dB_t,\qquad
 \mathrm dY_t=b_t\dd B_t^0-\theta a_t\dd B_t,\qquad Y_0=0.
\]
For $\theta=0$ the sign of the drift of Os\k{e}kowski's majorant
$\mathcal U(X_t,Y_t)$ follows from the nonnegativity of a variance.
The identity $(1-\theta)^2+d\theta^2=1$ gives the same sign for
$\theta=2/(d+1)$. In both cases $\|Y_\tau\|_p\le z_p^{-1}\|X_\tau\|_p$.
Averaging over the horizontal starting points and projecting onto the
boundary gives $(1+\theta)\RR(I-P_{2h})f/2$. Thus
$\theta=0$ gives $2/z_p$, and the second choice gives
Theorem~\ref{below:main}.

\smallskip
\noindent\textit{The harmonic gradient.}
Now let $t$ denote height and consider $u=P_tf$ and $v=P_t\RR f$ together.
Put $r=|v|$. To prove $S_d(p)\le L$ we seek a majorant
$F(u,r)\ge r^p-L^p|u|^p$ and a function $W$ such that
\[
 \Delta_{x,t}F+\Div_x(WDv)\le0,\qquad D=(\tr H)I-H ,
\]
where $H$ is the horizontal Hessian of the harmonic potential.
The divergence integrates to zero in $x$. The horizontal integral of
$F$ is therefore concave in $t$ and tends to zero at infinity.
Its boundary value is nonpositive.

\smallskip
\noindent\textit{Two choices of the majorant.}
In the plane $D$ is the cofactor matrix of $H$. This allows us to
take $F(u,r)=\mathcal U(u/c,v)$ with $c^{-2}=1+16(2-p)/65$
and a constant multiple of $F_r/r$ for $W$.
In arbitrary dimension we use a multiple of Burkholder's function
\[
 \left(r-\frac{|u|}{p-1}\right)(r+|u|)^{p-1}
\]
on one cone and $r^p-L^p|u|^p$ on the other. The multiplier of
$F_r/r$ now varies with the angle. For $4/3\le p<2$ the two
functions meet at their common zero. For $1<p<4/3$ we move
the point of contact to $r=2|u|$. In dimension three we can
keep the common zero throughout the interval.
\par\end{minipage}\par

\subsection{The Davis function and the associated moments}
\label{below:davis}

Throughout this section, put $\beta=2-p\in(0,1)$ and $z=z_p$.
Recall from Section~\ref{strict:davis} that $z$ is the unique positive
zero of the Davis function
$\phi_p(s)=\E_G\operatorname{Re}(s+iG)^p=e^{s^2/4}D_p(s)$,
where $G$ is a standard real Gaussian variable. This function
satisfies $\phi_p''-s\phi_p'+p\phi_p=0$. We shall use the
derivative formulas in~\eqref{low:phi} and the moment identities
in~\eqref{low:moments}.

For $s\ge0$, let $\nu_s$ be the probability measure obtained by
normalizing the integrand in~\eqref{low:J},
\[
 \nu_s(\mathrm dt)=\frac{t^{\beta-1}e^{-st-t^2/2}}
 {\Gamma(\beta)I(s)}\dd t,\qquad t>0.
\]
Its first two moments are $m=-I'/I$ and $k=I''/I=\beta-sm$.
Since $\nu_s$ is nondegenerate, $k-m^2>0$. This variance enters both
the martingale estimate and the planar refinement.

At $s=z$ we have a useful comparison with Burkholder's constant.
Write $m=m(z)$ and $k=k(z)$. By~\eqref{low:moments},
\[
 \left(\frac{p-1}{z}\right)^2=(z+m)^2=1-(k-m^2)<1 .
\]
This proves the strict inequality in Remark~\ref{rem:continuous-square}.
For the reverse comparison observe that $k/m$ is the mean for
the density proportional to $t^\beta e^{-zt-t^2/2}$. It is obtained
from the probability density $t e^{-t^2/2}$ by weighting with
the decreasing function $t^{\beta-1}e^{-zt}$ and normalizing.
Consequently
\begin{equation}\label{below:mean-ratio}
 \frac{k(z)}{m(z)}\le\sqrt{\frac{\pi}{2}}.
\end{equation}
Completing the square gives $k-m^2\le(k/m)^2/4$ and hence
\begin{equation}\label{below:davis-bracket}
 \frac34<\sqrt{1-\pi/8}\le\frac{p-1}{z_p}<1.
\end{equation}

\subsection{A Bellman estimate for stochastic integrals}
\label{upper:martingale}

We begin with a single stochastic integral. An identity for the
It\^o drift will allow us to add a second integral without increasing
the constant.

For $(x,y)\in\R\times\R^d$, set $r=|y|$ and $s=|x|/r$ for $r>0$.
We use the majorant constructed by Os\k{e}kowski~\cite[Section~4.1]{Ose}
for orthogonal martingales, in the normalization
\begin{equation}\label{mart:majorant}
 \mathcal U(x,y)=
 \begin{cases}
 r^p-z^{-p}|x|^p,& |x|\le zr,\\
 A r^p\phi_p(s),& |x|>zr,
 \end{cases}
 \qquad A=-\frac{p}{z\phi_p'(z)}.
\end{equation}
By continuity $\mathcal U(x,0)=A|x|^p\le0$. The values and first
derivatives agree at $|x|=zr$. The Davis equation and~\eqref{low:phi}
give $(s^{1-p}\phi_p')'=s^{-p}\phi_p'''<0$. Integrating the resulting
bound for $\phi_p'$ from $z$ to $s>z$ gives $A\phi_p(s)\ge1-(s/z)^p$.
Thus $\mathcal U(x,y)\ge r^p-z^{-p}|x|^p$ everywhere.

On a filtered probability space
$(\Omega,\mathcal F,(\mathcal F_t)_{t\ge0},\Prob)$ satisfying the usual
conditions, let $(B_t^0,B_t)_{t\ge0}$ be standard Brownian motion relative to
this filtration in
$\R\times\R^d$ starting at zero, with
$B_t=(B_t^1,\ldots,B_t^d)$. Here $\E$ denotes expectation under $\Prob$.
Let $X_0$ be an integrable $\mathcal F_0$-measurable random variable.
For predictable, locally square integrable processes $a_t\in\R$ and
$b_t\in\R^d$, define the continuous local martingales
\begin{equation}\label{mart:dynamics}
 \begin{aligned}
 X_t&=X_0+\int_0^t a_s\,\mathrm dB_s^0
              +\int_0^t b_s\cdot\mathrm dB_s,\\
 Y_t&=\int_0^t b_s\,\mathrm dB_s^0
              -\theta\int_0^t a_s\,\mathrm dB_s.
 \end{aligned}
\end{equation}
Then $Y_0=0$. With $[Y]_t=\sum_{j=1}^d[Y^j]_t$, we have
\[
 \begin{aligned}
 \mathrm d[X]_t&=(a_t^2+|b_t|^2)\dd t,\\
 \mathrm d[Y]_t&=(|b_t|^2+d\theta^2a_t^2)\dd t,\\
 \mathrm d[X,Y^j]_t&=(1-\theta)a_tb_t^j\dd t,
       \qquad 1\le j\le d.
 \end{aligned}
\]
The last covariations need not vanish, so the orthogonal martingale
inequality does not apply directly. For the two choices of $\theta$
below, the majorant nevertheless gives the same factor $1/z_p$.

\begin{lemma}\label{mart:lemma}
Let $\theta=0$ or $\theta=2/(d+1)$. If $\tau$ is an almost surely finite stopping
time and there is a deterministic constant $K$ such that
$|X_{t\wedge\tau}|\le K$ almost surely for every $t\ge0$, then
$\E|Y_\tau|^p\le z^{-p}\E|X_\tau|^p$.
\end{lemma}

\begin{proof}
At $(x,y)\in\R\times\R^d$, and for $a\in\R$, $b\in\R^d$, set
\begin{align*}
 Q_\theta(a,b)&=(a^2+|b|^2)\mathcal U_{xx}
  +2(1-\theta)a\langle\nabla_y\mathcal U_x,b\rangle\\
 &\quad+\langle D_y^2\mathcal U\, b,b\rangle
  +\theta^2a^2\Delta_y\mathcal U .
\end{align*}
All derivatives are evaluated at $(x,y)$. Half this form, evaluated
at $(X_t,Y_t)$ and $(a_t,b_t)$, is the It\^o drift for
\eqref{mart:dynamics}. We first prove $Q_0\le0$, which treats the
single-integral case $Y_t=\int_0^t b_s\,\mathrm dB_s^0$.
For $0<|x|<zr$ the mixed derivative
vanishes and $D_y^2\mathcal U\le pr^{p-2}\mathrm{Id}\le-\mathcal U_{xx}\mathrm{Id}$
since $z^2<p-1$. For $s>z$ the moments $m,k$ in~\eqref{low:moments}
give, by~\eqref{low:phi},
\[
 \mathcal U_{xx}=Ar^{p-2}\phi_p''(s)=-\mathcal U_r/r<0,\qquad
 \frac{\mathcal U_{xr}}{\mathcal U_{xx}}=\operatorname{sgn}(x)m,\qquad
 \frac{\mathcal U_{rr}}{\mathcal U_{xx}}=k-1 .
\]
Thus for $b_*=\operatorname{sgn}(x)\langle b,y/r\rangle$,
\[
 Q_0(a,b)/\mathcal U_{xx}=a^2+2mab_*+kb_*^2\ge0
\]
since $k\ge m^2$. Equivalently, the expression on the right is
$(a+mb_*)^2+(k-m^2)b_*^2$. Thus the sign of the drift follows from
the nonnegativity of a variance.

For the second choice $\theta=2/(d+1)$, the identity
$(1-\theta)^2+d\theta^2=1$ gives
\begin{equation}\label{below:drift-decomposition}
 Q_\theta(a,b)=Q_0((1-\theta)a,b)
       +\theta^2a^2\sum_{j=1}^d Q_0(0,e_j)\le0.
\end{equation}
Consequently the same majorant works for both choices of $\theta$.

These inequalities also hold for weak derivatives. Indeed,
$\mathcal U$ is $C^1$,
and its second derivatives are bounded by $C|x|^{p-2}$ on the first
region and $C(|x|+r)^{p-2}$ on the second, using
$I(s)\sim s^{-\beta}$ at infinity in~\eqref{low:phi}.
Convolution with a nonnegative smooth approximate identity preserves
$Q_\theta\le0$. Denote the smoothed function by $\mathcal U_\varepsilon$
and set
\[
 \tau_N=\tau\wedge N\wedge
 \inf\{t\ge0:|Y_t|\ge N\text{ or }[X]_t\ge N\}.
\]
It\^o's formula gives
\[
 \begin{aligned}
 \mathcal U_\varepsilon(X_{\tau_N},Y_{\tau_N})
 ={}&\mathcal U_\varepsilon(X_0,0)+M^\varepsilon_{\tau_N}\\
 &+\frac12\int_0^{\tau_N}
 Q_{\theta,\varepsilon}(a_s,b_s)\big|_{(X_s,Y_s)}\,\mathrm ds,
 \end{aligned}
\]
where $Q_{\theta,\varepsilon}$ is the same quadratic form with
$\mathcal U$ replaced by $\mathcal U_\varepsilon$, and
\[
 \begin{aligned}
 M^\varepsilon_{t\wedge\tau_N}
 ={}&\int_0^{t\wedge\tau_N}
 \big(a_s(\mathcal U_\varepsilon)_x
       +b_s\cdot\nabla_y\mathcal U_\varepsilon\big)(X_s,Y_s)
       \,\mathrm dB_s^0\\
 &+\int_0^{t\wedge\tau_N}
 \big((\mathcal U_\varepsilon)_x b_s
       -\theta a_s\nabla_y\mathcal U_\varepsilon\big)(X_s,Y_s)
       \cdot\mathrm dB_s .
 \end{aligned}
\]
The stopped stochastic integral has mean zero. Indeed, the derivatives
of the smoothed majorant are bounded on the stopped range, and
$[X]_{\tau_N}\le N$ bounds its quadratic variation by a deterministic
multiple of $N$.
Taking expectations and letting $\varepsilon\downarrow0$, we obtain
$\E\mathcal U(X_{\tau_N},Y_{\tau_N})\le\E\mathcal U(X_0,0)\le0$
from $Q_{\theta,\varepsilon}\le0$. By majorization and the bound on $X$,
$\mathcal U(X_{\tau_N},Y_{\tau_N})\ge -z^{-p}K^p$. Thus Fatou's
lemma gives
\[
 \E\big(|Y_\tau|^p-z^{-p}|X_\tau|^p\big)
 \le \E\mathcal U(X_\tau,Y_\tau)
 \le \E\mathcal U(X_0,0)\le0.
\]
\end{proof}

\subsection{Projection to the Riesz transform}\label{upper:projection}

The two stochastic integrals in~\eqref{mart:dynamics} contribute to
the same boundary operator. We compute their contributions separately
to see how the choice of $\theta$ affects the norm estimate.

For real-valued $f\in C_0^\infty(\R^d)$ and
$g=(g_1,\ldots,g_d)\in C_0^\infty(\R^d)^d$, write their Poisson extensions as
\[
 u(x,y)=P_yf(x),\qquad v(x,y)=P_yg(x),\qquad y>0.
\]
The variable $y$ denotes height, and $t,s$ denote Brownian time.
Starting at $(x,h)$, $h>0$, define
\[
 Z_t=(x+B_t,h+B_t^0),\qquad
 \tau=\inf\{t\ge0:h+B_t^0=0\},\qquad \xi=x+B_\tau.
\]
Here $Z_{t\wedge\tau}$ is stopped at the boundary and $\xi$ is its
horizontal exit point. Let $\E_{x,h}$ denote expectation for this
starting point and put $\E_h=\int_{\R^d}\E_{x,h}\dd x$.
Thus $\E_h$ integrates against a sigma-finite measure, obtained by
Lebesgue averaging of probability expectations. Translation invariance
gives $\E_h F(\xi)=\int_{\R^d}F\dd x$ for integrable $F$.

The processes associated with $u$ and $v$ are
\[
 X_t=u(Z_{t\wedge\tau}),\qquad V_t=v(Z_{t\wedge\tau}).
\]
They are bounded martingales, with $|X_t|\le\|f\|_\infty$,
$X_\tau=f(\xi)$ and
$V_\tau=g(\xi)$. Harmonicity of $u$ and It\^o's formula give
\[
 X_t=u(x,h)+\int_0^{t\wedge\tau}u_y(Z_s)\,\mathrm dB_s^0
                 +\int_0^{t\wedge\tau}\nabla_xu(Z_s)\cdot\mathrm dB_s.
\]
Thus we take $a_s=u_y(Z_s)$ and $b_s=\nabla_xu(Z_s)$ for $s<\tau$,
and set both coefficients equal to zero after $\tau$.
For any $\theta\in\R$, the vector transform in~\eqref{mart:dynamics} is
\[
 Y_t=\int_0^{t\wedge\tau}\nabla_xu(Z_s)\,\mathrm dB_s^0
          -\theta\int_0^{t\wedge\tau}u_y(Z_s)\,\mathrm dB_s.
\]
Since $\mathrm d[Y]_t\le\max\{1,d\theta^2\}\,\mathrm d[X]_t$,
$Y_t$ is bounded in $L^2$ for each starting point. Moreover,
It\^o's isometry and translation invariance give
\[
 \E_h|Y_\tau|^2
 \le\max\{1,d\theta^2\}\big(\|f\|_2^2-\|P_hf\|_2^2\big).
\]
For each component of the bounded martingale $V$ we have
\[
 V_t^j=v_j(x,h)+\int_0^{t\wedge\tau}(v_j)_y(Z_s)\,\mathrm dB_s^0
                +\int_0^{t\wedge\tau}\nabla_xv_j(Z_s)\cdot\mathrm dB_s.
\]
It follows that
\[
 \sum_{j=1}^d[Y^j,V^j]_\tau
 =\int_0^\tau
 \big(\nabla_xu\cdot v_y-\theta u_y\Div_xv\big)(Z_s)\,\mathrm ds.
\]
The martingale product formula and $Y_0=0$ therefore give
\[
 \E_{x,h}[Y_\tau\cdot g(\xi)]
 =\E_{x,h}\sum_{j=1}^d[Y^j,V^j]_\tau.
\]
The vertical Brownian motion killed at zero has Green density
$2(h\wedge y)$, giving
\begin{align*}
 \E_h[Y_\tau\cdot g(\xi)]
 &=2\int_0^\infty(h\wedge y)\int_{\R^d}
   (\nabla_xu\cdot v_y-\theta u_y\Div_x v)\dd x\dd y\\
 &=\frac{1+\theta}{2}\int_{\R^d}\RR(I-P_{2h})f\cdot g\dd x .
\end{align*}
Integration in $x$ removes the horizontal translation. Absolute
convergence follows from Cauchy--Schwarz and the Plancherel identity
$2\int_0^\infty y\|\nabla_{x,y}u(\cdot,y)\|_2^2\dd y=\|f\|_2^2$,
and similarly for $v$. For the second equality, integration by
parts and self-adjointness of $\sqrt{-\Delta}$ give, at each height $y$,
\[
 -\int_{\R^d}u_y\Div_xv\dd x
 =\int_{\R^d}\nabla_xu_y\cdot v\dd x
 =\int_{\R^d}\nabla_xu\cdot v_y\dd x.
\]
Taking Fourier transforms in $x$ and writing $\rho=|\eta|>0$
for the length of the frequency vector, we use
\[
 2\int_0^\infty(h\wedge y)e^{-2y\rho}\dd y
 =\frac{1-e^{-2h\rho}}{2\rho^2}.
\]

We now take $\theta=0$ or $\theta=2/(d+1)$. Integrating
Lemma~\ref{mart:lemma} over the starting point gives
\[
 \E_h|Y_\tau|^p\le z^{-p}\E_h|f(\xi)|^p
 =z^{-p}\|f\|_p^p,\qquad
 \E_h|g(\xi)|^{p'}=\|g\|_{p'}^{p'}.
\]
H\"older's inequality therefore bounds the pairing in absolute value
by $z^{-1}\|f\|_p\|g\|_{p'}$. Letting
$h\to\infty$ gives, by $P_{2h}f\to0$ in $L^2$ and duality,
\begin{equation}\label{below:projection-bound}
 S_d(p)\le\frac2{(1+\theta)z_p}.
\end{equation}
Taking $\theta=0$ gives the universal bound
\begin{equation}\label{below:universal}
 \vsup(p)\le\frac2{z_p}.
\end{equation}
Taking $\theta=2/(d+1)$ gives the finite-dimensional refinement
\begin{equation}\label{mart:dimension}
 S_d(p)\le\frac{2(d+1)}{(d+3)z_p}.
\end{equation}
The second stochastic integral thus multiplies the projected operator
by $1+\theta$ without increasing the martingale bound. The coefficient in
\eqref{mart:dimension} is less than $2$ for every fixed $d$, but this
observation alone gives only~\eqref{below:universal} after taking
the supremum over dimensions. This proves Theorem~\ref{below:main}.

\subsection{A differential criterion for harmonic gradients}
\label{belowcrit:section}

In the plane, \eqref{mart:dimension} gives $S_2(p)\le6/(5z_p)$.
To improve the factor $6/5$, we use the relations among the derivatives
of the Poisson extension of $f$ and those of its Riesz transforms.
We give the argument for all $d\ge2$ and $1<p<\infty$, since we
shall use it again above two.

We return to the notation of Section~\ref{prelim:poisson}, with $t$
denoting height. For $u=P_tf$, $v=P_t\RR f$ and $r=|v|$ we use
the identities~\eqref{pot:CR} with $H=D_x^2w$ and
$\mathbf a=\nabla_xu$. Recall that the columns of $D=(\tr H)I-H$
have zero divergence.

To prove $S_d(p)\le\Lambda$, we seek a majorant
$F(u,r)\ge r^p-\Lambda^p|u|^p$ for which the integral of
$F(f,|\RR f|)$ is nonpositive. Superharmonicity of $F(u,r)$
would suffice. Since we integrate in $x$, we may allow a horizontal
divergence and ask instead for a function $W$ satisfying
\begin{equation}\label{belowcrit:ineq}
 \Delta_{x,t} F(u,r)+\Div_x\big(W(u,r)Dv\big)\le0 .
\end{equation}
The choice of $D$ cancels all third derivatives of $w$.

At a point where $r>0$ take $e_1=v/r$ as the first coordinate vector
and write
\[
 H=\begin{pmatrix}h&\ell^{\mathsf T}\\ \ell&K\end{pmatrix},
 \qquad m=\tr K,\qquad \mathbf a=(a_1,\mathbf a_\perp).
\]
We shall use the notation
\[
 V=F_{uu},\quad R=F_{rr},\quad T=F_r/r,\quad M=F_{ur},
 \qquad Q=2W+rW_r,\quad J=2M+rW_u .
\]
By harmonicity and the chain rule, the left hand side
of~\eqref{belowcrit:ineq} is
\begin{equation}\label{belowcrit:chain}
 \begin{aligned}
 &(V+R)(h^2+a_1^2)+(V+T)|\mathbf a_\perp|^2\\
 &\quad +(V-W)m^2+(T+W)|K|^2+(R+T+Q)|\ell|^2\\
 &\quad +(2V-Q)hm+J(ma_1-\ell\cdot \mathbf a_\perp),
 \end{aligned}
\end{equation}
where $|K|^2=\tr(K^2)$. Indeed, $r_t=a_1$, $\nabla_xr=-He_1$,
$Dv=r(m,-\ell)$ and
$\Div_x(Dv)=\tr(H^2)-(\tr H)^2$. For the Laplacian one uses
$r\Delta_{x,t}r=|\nabla_{x,t}v|^2-|\nabla_{x,t}r|^2$.

In the plane $|K|^2=m^2$. In arbitrary dimension, when $T+W\le0$
we can either discard $(T+W)|K|^2$ or use
$|K|^2\ge m^2/(d-1)$ to retain part of this term. Put
\begin{equation}\label{belowcrit:det}
 D_\sigma=(V+R)\big(V-W+\sigma(T+W)\big)
             -(V-Q/2)^2-J^2/4,\qquad 0\le\sigma\le1 .
\end{equation}
Completing squares in $h$ and $a_1$ gives the sufficient conditions
\begin{equation}\label{belowcrit:test}
 V+R<0,\quad V+T<0,\quad
 \begin{cases}
 D_1\ge0&\text{in the plane},\\
 T+W\le0,\quad D_0\ge0&\text{in every dimension}.
 \end{cases}
\end{equation}
For fixed $d$, the second test also works with $D_\sigma$ in place
of $D_0$ whenever $0\le\sigma\le1/(d-1)$. Indeed the trace estimate
above gives the coefficient $V-W+\sigma(T+W)$ as an upper bound
for the coefficient of $m^2$, and $D_1\ge D_\sigma$.
We shall use $\sigma=1/2$ in dimension three. The terms in
$\ell,\mathbf a_\perp$ are nonpositive in either case since
\[
 4(V+T)(R+T+Q)-J^2=4D_1+(2T+Q)^2 .
\]

Some second derivatives in the application below are unbounded.
The following lemma justifies the integration in this case as well.

\begin{lemma}\label{belowcrit:integration}
Let $d\ge2$ and $1<p<\infty$. Regard $F(u,|v|)$ and
$Z(u,v)=W(u,|v|)v$ as functions of
$\zeta=(u,v)\in\R^{d+1}$. Suppose they are even in $u$ and
homogeneous of degrees $p$ and $p-1$, respectively. Suppose also
that $F$ is continuously differentiable, $Z$ is continuous and
their weak derivatives $D^2F,DZ$ are locally integrable.
If~\eqref{belowcrit:chain} is nonpositive for almost every $\zeta$ and
all symmetric $H$ and vectors $\mathbf a$, then
\[
 \int_{\R^d}F(f,|\RR f|)\dd x\le0
 \qquad\text{for every real-valued }f\in L^p(\R^d).
\]
Consequently, if $F(u,r)\ge r^p-\Lambda^p|u|^p$, then
$S_d(p)\le\Lambda$.
\end{lemma}

\begin{proof}
Fix the derivatives $\mathbf a,H$ in Cartesian coordinates before
choosing the moving frame $e_1=v/|v|$. The left hand side
of~\eqref{belowcrit:ineq} is a linear expression in $D^2F$ and $DZ$
with constant coefficients. This follows from~\eqref{pot:CR},
harmonicity and $\Div_xD=0$. Convolve $F$ and $Z$ in the
$\zeta$ variables with the same nonnegative smooth radial
approximate identity supported in a ball of radius $\varepsilon$.
The inequality is preserved because this convolution does not act on a
moving coordinate frame. By symmetry $\nabla F_\varepsilon(0)=0$
and $Z_\varepsilon(0)=0$.

For $f\in C_0^\infty(\R^d)$, set
\[
 g(t)=\int_{\R^d}\big(F_\varepsilon(u,v)-F_\varepsilon(0)\big)\dd x.
\]
The Poisson and conjugate-Poisson kernel formulas show that, locally
uniformly in $t\ge0$, $\zeta=(u,v)=O((1+|x|)^{-d})$, while its
first and second derivatives are $O((1+|x|)^{-d-1})$.
Since $\nabla F_\varepsilon(0)=Z_\varepsilon(0)=0$, both horizontal
fluxes $\nabla_x[F_\varepsilon(\zeta)]$ and
$D\,Z_\varepsilon(\zeta)$ are $O((1+|x|)^{-2d-1})$.
These bounds justify differentiation under the integral and show
that the horizontal boundary terms vanish. Integrating the
regularized inequality therefore gives $g''(t)\le0$.

For $|\zeta|\ge\varepsilon$ homogeneity gives
$|F_\varepsilon(\zeta)-F_\varepsilon(0)|\le C|\zeta|^p$.
For $|\zeta|<\varepsilon$ Taylor's formula bounds the difference
by $C\varepsilon^{p-2}|\zeta|^2$. On this smaller ball,
\[
 \varepsilon^{p-2}|\zeta|^2\le
 \begin{cases}
 |\zeta|^p,&1<p<2,\\
 |\zeta|^2,&p\ge2,\quad\varepsilon\le1.
 \end{cases}
\]
Thus $C(|\zeta|^p+|\zeta|^2)$ is an integrable bound independent of
the regularization parameter.

The scaling of the same kernels and Young's inequality give, for
every $q>1$,
\[
 \|\zeta(\cdot,t)\|_q
 \le C_{d,q}t^{-d(1-1/q)}\|f\|_1\longrightarrow0
 \qquad(t\to\infty).
\]
Using this with $q=p,2$ and the preceding bound gives $g(t)\to0$.
A concave function with a finite limit at infinity is nondecreasing,
so $g(0)\le0$. Dominated convergence as $\varepsilon\downarrow0$
now gives the asserted inequality for $f\in C_0^\infty(\R^d)$.
Since $|DF(\zeta)|\le C|\zeta|^{p-1}$, the general case
follows by density and H\"older's inequality, using the classical
$L^p$ boundedness of the Riesz transforms in each fixed dimension.
\end{proof}

When $DF$ and $Z$ agree across a cone, no boundary measure occurs
there. At the origin both are $O(|\zeta|^{p-1})$, so there is no
contribution there either.

\subsection{The planar estimate}\label{plan:sec}

We now replace the factor $6/5$ in the planar case of
Theorem~\ref{below:main} by a factor tending to one as $p\uparrow2$.

\begin{proposition}\label{plan:result}
For every $1<p<2$ we have
\[
 S_2(p)\le \sqrt{1+\frac{16}{65}(2-p)}\,\frac1{z_p}<\frac1{p-1}.
\]
\end{proposition}

We use the same majorant as in the martingale argument of
Section~\ref{upper:martingale}, with a change of scale in its
first variable. To see how much rescaling is needed, we shall
estimate the determinant $D_1$ in~\eqref{belowcrit:det} in terms
of the first two moments of $\nu_s$. We begin with the estimates
for these moments. Recall that $\beta=2-p$ and $z=z_p$.

\begin{lemma}[Two moment estimates]\label{plan:moments}
Let $\xi$ have distribution $\nu_s$ from Section~\ref{below:davis}
and denote expectation under this law by $\E_s$.
Put $m=\E_s\xi$ and $k=\E_s\xi^2$. For $s\ge z$ we have
\begin{equation}\label{mart:quotient}
 \frac k\beta\le K:=\frac{2+3\beta}{5},\qquad
 \frac{m^2}{\beta k}\le N:=\frac{21-11\beta}{15}.
\end{equation}
At $s=z$ the variance satisfies $k-m^2>\beta/3$.
\end{lemma}

\begin{proof}
Put $\psi(t)=t^2+st-\beta$. Integration by parts gives
$\E_s[\psi(\xi)f(\xi)]=\E_s[\xi f'(\xi)]$ for polynomials $f$. Taking
$f(t)=t$ gives $\E_s \xi^3=(1+\beta)m-sk$. Since
$k^2\le m\E_s \xi^3$, we have $\ell^2+s\ell\le1+\beta$ for $\ell=k/m$.
Now $s\ge z>1-\beta$ by~\eqref{below:davis-bracket}, and
\[
 (\beta+2/3)\big(\beta+2/3+1-\beta\big)>1+\beta .
\]
Thus $\ell<\beta+2/3$. Using $k+sm=\beta$ gives
\[
 \frac{k}{\beta}=\frac{\ell}{s+\ell}
 <\frac{\beta+2/3}{1-\beta+\beta+2/3}=K.
\]

The same integration by parts yields
\[
 \E_s\psi(\xi)=0,\qquad \E_s[\xi\psi(\xi)]=m,\qquad
 \E_s[\psi(\xi)^2]=2k+sm=\beta+k.
\]
Since $\xi$ and $\psi(\xi)$ are not affinely related, strict
Cauchy--Schwarz gives
\begin{equation}\label{plan:variance}
 m^2<(k-m^2)(\beta+k).
\end{equation}
Solving for $m^2$ and using the first estimate gives
\[
 \frac{m^2}{\beta k}
 <\frac{1+k/\beta}{1+\beta+k}
 \le\frac{1+K}{1+\beta+\beta K}
 =\frac{7+3\beta}{5+7\beta+3\beta^2}\le N .
\]
The last inequality follows on clearing denominators, since
\[
 (21-11\beta)(5+7\beta+3\beta^2)-15(7+3\beta)
 =\beta(1-\beta)(47+33\beta)\ge0 .
\]

At $s=z$ put $v_0=k-m^2$ and $h=(p-1)/z=z+m$. We saw in
Section~\ref{below:davis} that $h^2=1-v_0$, and $hm=\beta-v_0$
by~\eqref{low:moments}. Subtracting $v_0m^2$ from both sides of
\eqref{plan:variance} gives
\[
 (\beta-v_0)^2=m^2(1-v_0)<v_0(\beta+v_0).
\]
Cancelling $\beta>0$ after expansion gives $v_0>\beta/3$.
\end{proof}

We now choose the scale $c$ and the coefficient of the
horizontal divergence. Put
\begin{equation}\label{plan:simple-parameters}
 a=\frac{65}{16},\qquad \varepsilon=\frac{\beta}{a+\beta},\qquad
 y=1-\varepsilon,\qquad c=\sqrt y,\qquad
 \vartheta=1+\varepsilon.
\end{equation}
Here $0<\varepsilon<1/5$ and $c^{-2}=1+16\beta/65$.
With $r=|v|$ and $s=|u|/(cr)$ for $r>0$, take
\begin{equation}\label{plan:simple-correction}
 F(u,r)=\mathcal U(u/c,v),\qquad
 T=F_r/r,\qquad W=-\frac{\vartheta}{y}T.
\end{equation}
By~\eqref{mart:majorant}, the two expressions for $F$ agree to
first order on $s=z$ and
\[
 F(u,r)\ge r^p-(cz)^{-p}|u|^p.
\]
We use the notation of Section~\ref{belowcrit:section}, in
particular $V=F_{uu}$. Since $rT_r=R-T$ and $rT_u=M$, the
constant multiplier in~\eqref{plan:simple-correction} gives
\[
 Q=-\frac{\vartheta}{y}(R+T),\qquad
 J=\left(2-\frac{\vartheta}{y}\right)M
\]
on both sides of the cone. In the plane the determinant takes
the particularly simple form
\[
 4D_1=4(V+R)(V+T)-(2V-Q)^2-J^2 .
\]
We verify the conditions in~\eqref{belowcrit:test} separately
on the two regions.

\begin{lemma}[The outer region]\label{plan:outer}
For $s>z$ we have $V+R<0$, $V+T<0$ and $D_1>0$.
\end{lemma}

\begin{proof}
With $m$ and $k$ as in Lemma~\ref{plan:moments}, the derivative
identities for $\mathcal U$ in the proof of Lemma~\ref{mart:lemma} give
\[
 V<0,\qquad T=-yV,\qquad R=(1-k)T,\qquad
 M=-\operatorname{sgn}(u)mT/c.
\]
Thus
\[
 V+T=\varepsilon V<0,\qquad
 V+R=(\varepsilon+yk)V<0.
\]
The formulas for $Q$ and $J$ now give
\[
 \frac{2V-Q}{-V}=2\varepsilon-k(1+\varepsilon),\qquad
 \frac{J}{-V}=-\frac{\operatorname{sgn}(u)m}{c}(1-3\varepsilon).
\]
Putting $\mu=m^2/k$ and substituting in $4D_1$, we obtain
\begin{equation}\label{plan:outer-determinant}
 \frac{4D_1}{kV^2}
 =8\varepsilon-k(1+\varepsilon)^2
       -\frac{\mu}{1-\varepsilon}(1-3\varepsilon)^2.
\end{equation}
By~\eqref{mart:quotient} and~\eqref{plan:simple-parameters},
\[
 \frac{4D_1}{kV^2}\ge\varepsilon(8-g(\beta)),\qquad
 g(\beta)=K\frac{(a+2\beta)^2}{a+\beta}
           +N\frac{(a-2\beta)^2}{a}.
\]
The first product in $g$ is convex because both factors are
positive, increasing and convex. Indeed,
$(a+2\beta)^2/(a+\beta)=4\beta+a^2/(a+\beta)$.
In the second product both factors are positive, decreasing
and convex, so this product is also convex. It suffices to check
the endpoints, where
\[
 g(0)=\frac95a<8,\qquad
 g(1)=\frac{(a+2)^2}{a+1}+\frac{2(a-2)^2}{3a}<8.
\]
Thus $g(\beta)<8$, which proves $D_1>0$.
\end{proof}

On the other side of the cone, $F$ coincides with the function
it majorizes. Here the mixed derivative vanishes and the
determinant can be estimated directly.

\begin{lemma}[The inner region]\label{plan:inner}
For $0<s<z$ we have $V+R<0$, $V+T<0$ and $D_1>0$.
\end{lemma}

\begin{proof}
Put $b=-V/T$. Here $T>0$ and
\[
 R=(p-1)T,\qquad J=0,\qquad Q=-p\vartheta T/y,
 \qquad yb=\frac{p-1}{z^2}(s/z)^{-\beta}>1 ,
\]
since $z^2<p-1$. Thus $V+T<0$ and $V+R<0$. Since
$\vartheta-y=2\varepsilon$, we have
\begin{align*}
 \frac{4D_1y^2}{T^2}
 &=4p(\vartheta-y)yb+4y^2(p-1)-p^2\vartheta^2\\
 &\ge8p\varepsilon+4y^2(p-1)-p^2\vartheta^2\\
 &=\beta\big(8\varepsilon-\beta(1+\varepsilon)^2\big)>0.
\end{align*}
The last sign follows from
\[
 \frac{\beta(1+\varepsilon)^2}{\varepsilon}
 =\frac{(a+2\beta)^2}{a+\beta}\le\frac{(a+2)^2}{a+1}<8.
\]
\end{proof}

\begin{proof}[Proof of Proposition~\ref{plan:result}]
Lemmas~\ref{plan:outer} and~\ref{plan:inner} give
\eqref{belowcrit:test} almost everywhere. To apply
Lemma~\ref{belowcrit:integration}, it remains to check regularity.
The functions $F$ and $Wv$ are even in $u$ and homogeneous of
degrees $p$ and $p-1$, respectively. By the proof of
Lemma~\ref{mart:lemma}, $F$ is $C^1$ with locally integrable
second derivatives after rescaling. In particular $F_r$ agrees
across $s=z$, and hence so does $Wv=-(\vartheta/y)Tv$.
In the inner region,
$Wv$ is a constant multiple of $r^{p-2}v$. Its derivatives are bounded
by $Cr^{p-2}$, and $|u|\le czr$ there. In the outer region,
\[
 T=-Ar^{p-2}\phi_p''(s),\qquad
 \phi_p''(s)=p(p-1)I(s),
\]
where $A$ is the constant in~\eqref{mart:majorant}.
The integral formula gives $I^{(j)}(s)=O(s^{-\beta-j})$ for
$j=0,1$. It follows that the derivatives of $Wv$ are bounded by
$C(|u|+r)^{p-2}$, also near $r=0$ with $u\ne0$, where $Wv$
extends continuously by zero.
These derivatives are locally integrable since $p>1$.
Matching removes any interface measure, and the homogeneity of degree
$p-1>0$ removes a contribution at the origin.
Lemma~\ref{belowcrit:integration} therefore yields
\begin{equation}\label{plan:simple-bound}
 S_2(p)\le\frac1{cz_p}
 =\sqrt{1+\frac{16\beta}{65}}\,\frac1{z_p}.
\end{equation}

Finally, we sharpen the comparison with Burkholder's constant
in Remark~\ref{rem:continuous-square}. At $s=z$, the identity in
Section~\ref{below:davis} and Lemma~\ref{plan:moments} give
\[
 \left(\frac{p-1}{z_p}\right)^2
 =1-(k-m^2)<1-\frac{\beta}{3}=\frac{p+1}{3}.
\]
Thus $1/z_p<\sqrt{(p+1)/3}/(p-1)$. Combining this with
\eqref{plan:simple-bound} proves the assertion since
$(1-\beta/3)(1+16\beta/65)<1$.
\end{proof}

The multiplier of $T$ in~\eqref{plan:simple-correction} is constant
in $(u,r)$. We next allow this multiplier to vary with the angle.
The additional terms in $Q$ and $J$ will give us the freedom
to treat all dimensions at once.

\subsection{Burkholder's function and the dimension-free bound}
\label{bur:section}

The martingale transform inequality gives the factor $p^*-1$
before projection in Section~\ref{classic:martingales}. Can we use
Burkholder's function directly on the harmonic gradient and avoid
the loss in the projection? We shall do this by choosing the cone
on which we use his function and the coefficient of the horizontal
divergence together.

\begin{proposition}\label{bur:result}
Let $1<p<2$ and put $q=p-1$. Then
\begin{equation}\label{bur:sharp-range}
 \vsup(p)<\frac1q
 \begin{cases}
  \big[(\tfrac32-q)(2q)^q\big]^{1/p},&1<p<4/3,\\
  1,&4/3\le p<2.
 \end{cases}
\end{equation}
In dimension three, $S_3(p)<1/q$ throughout $1<p<2$.
\end{proposition}

The proof hinges on two choices. Where should we join
Burkholder's function to the function we wish to majorize?
Which coefficient of the divergence in~\eqref{belowcrit:ineq}
will then give the desired estimate?
Lemmas~\ref{bur:majorant}--\ref{bur:strict} reduce these questions
to two inequalities in one variable. We verify them in
Lemmas~\ref{bur:large}--\ref{bur:three} for the three cases
in the proposition.

\Needspace{14\baselineskip}
\medskip
\noindent\emph{Burkholder's function.}
We first recall the function used by Burkholder in his proof of
the sharp martingale transform inequality~\cite[(1.6) and (1.10)]{Bur88}.
Writing $x$ and $r$ for the lengths of its two arguments, we have,
for $1<p<\infty$,
\[
 U(x,r)=\alpha_p\big(r-(p^*-1)x\big)(x+r)^{p-1},
 \qquad \alpha_p=p\left(1-\frac1{p^*}\right)^{p-1}.
\]
Burkholder proved that
\[
 r^p-(p^*-1)^p x^p\le U(x,r).
\]
For $1<p<2$ we have $p^*-1=1/q$ and $\alpha_p=p^\beta$,
where $q=p-1$ and $\beta=2-p$. Thus
\[
 U(x,r)=p^\beta(r-x/q)(x+r)^q.
\]
Put $x=|u|$ and $r=|v|$. On the cone $x=qr$ both $U(x,r)$
and $r^p-q^{-p}x^p$ vanish and their first derivatives agree.
Our first choice is to keep $U$ for $x\ge qr$ and use
$r^p-q^{-p}x^p$ for $x\le qr$. This gives the piecewise
majorant in Burkholder's Remark~1.2 in~\cite{Bur88}.
For $p$ near one we shall need the freedom to move the cone.

\begin{lemma}[The choice of the cone]\label{bur:majorant}
Let $a>0$ and put
\begin{equation}\label{bur:join}
 F(u,r)=
 \begin{cases}
 \displaystyle\left(\frac{1+a}{p}\right)^\beta U(x,r),&x\ge ar,\\[4pt]
 r^p-L^p x^p,&x\le ar,
 \end{cases}
 \qquad L^p=\frac{\beta+a}{q a^q}.
\end{equation}
Then the two branches of $F$ agree to first order on $x=ar$ and
\[
 F(u,r)\ge r^p-L^px^p,
\]
with strict inequality for $x>ar$.
\end{lemma}

\begin{proof}
Since $\partial_r U=p^{1+\beta}r(x+r)^{-\beta}$, matching
the $r$ derivatives at $x=ar$ determines the multiple of $U$.
The value of the first branch there is $(1+a)(1-a/q)r^p$.
Equating this to $(1-L^pa^p)r^p$ gives the formula for $L$.
Homogeneity gives agreement of the $u$ derivatives as well.
On the first branch,
\[
 F_r=pr^{p-1}\left(\frac{(1+a)r}{r+x}\right)^\beta\le pr^{p-1}.
\]
Integrating this inequality from $r$ to $x/a$ at fixed $x$
proves the assertion.
\end{proof}

For $a=q$ the multiplier is one and $L=1/q$. To see when
this choice works, we turn to the differential criterion of
Section~\ref{belowcrit:section}. Recall that $V=F_{uu}$,
$R=F_{rr}$, $T=F_r/r$ and $M=F_{ur}$. We take $W=-\lambda T$.
Since $T>0$ for $r>0$, the condition $T+W\le0$ simply requires
$\lambda\ge1$.

It is convenient to use a different variable on each cone. Put
\[
 w=\frac{r}{x+r},\qquad w_0=\frac1{1+a},\qquad
 t=\frac xr,\qquad k=\beta w,\qquad \alpha=1+\beta .
\]
On the Burkholder branch $w\le w_0$, and on the obstacle branch
$t\le a$. Throughout this subsection we take
\[
 \lambda=
 \begin{cases}
  1+k f(w),&x\ge ar,\\
  g(t),&x\le ar,
 \end{cases}
 \qquad g(a)=1+\beta w_0 f(w_0),
\]
where $f\in C^1[0,w_0]$ is positive and $g\in C^1[0,a]$ is
strictly greater than one. The matching condition makes $Wv$
continuous across the cone. Derivatives at the cone are taken
from the indicated side.

\begin{lemma}[The determinant on the two cones]\label{bur:determinants}
For $x,r>0$ we have $V+R<0$ and $V+T<0$ on both branches.
On the Burkholder branch,
\begin{equation}\label{bur:angular}
 \begin{aligned}
 \frac{4D_\sigma}{k^2T^2}&=8\big(1-(1-\sigma)f\big)-A^2-B^2,\\
 A&=3-3f+\alpha wf-w(1-w)f',\\
 B&=1-\alpha wf-w^2f'.
 \end{aligned}
\end{equation}
On the obstacle branch, put $b=qL^p t^{-\beta}$. Then
\begin{equation}\label{bur:obst}
 \frac{4D_\sigma}{T^2}
 =4(b-q)\big(b-g+\sigma(g-1)\big)
   -(2b-pg+tg')^2-(g')^2 .
\end{equation}
The right-hand side is affine in $b$ with coefficient
$4[(q+\sigma)(g-1)-tg']$.
\end{lemma}

\begin{proof}
By symmetry we may take $u=x>0$. On the Burkholder branch,
\[
 T=p(1+a)^\beta(r+x)^{-\beta},\qquad
 (V,R,M)/T=(-1-k,1-k,-k).
\]
In particular $V+R=-2kT$ and $V+T=-kT$. Since
$rw_r=w(1-w)$ and $rw_u=-w^2$, differentiation of
$W=-(1+kf)T$ gives
\[
 2V-Q=-kTA,\qquad J=-kTB,\qquad
 V-W+\sigma(T+W)=-kT\big(1-(1-\sigma)f\big).
\]
Substitution in~\eqref{belowcrit:det} gives~\eqref{bur:angular}.

On the obstacle branch $T=pr^{p-2}$ and
\[
 (V,R,M)/T=(-b,q,0),\qquad b\ge\frac{\beta+a}{a}>1 .
\]
This proves both diagonal inequalities. Now $rt_r=-t$ and
$rt_u=1$, so $Q/T=-pg+tg'$ and $J/T=-g'$.
Substituting in~\eqref{belowcrit:det} gives~\eqref{bur:obst}.
The two terms in $b^2$ cancel.
\end{proof}

By Lemmas~\ref{bur:determinants} and~\ref{belowcrit:integration},
nonnegativity of $D_\sigma$ on both cones would give
$S_d(p)\le L$ whenever $0\le\sigma\le1/(d-1)$. To obtain
a strict inequality we shall perturb $F$, keeping $W$ fixed.
For the dimension-free estimate it is important that the size
of this perturbation be independent of $d$.

\begin{lemma}[Strict inequality]\label{bur:strict}
Suppose that $D_\sigma>0$ in~\eqref{bur:angular} for $0<w\le w_0$
and in~\eqref{bur:obst} for $0<t\le a$, including both one-sided
values at the joining cone. Then $\vsup(p)<L$ if $\sigma=0$,
and $S_3(p)<L$ if $\sigma=1/2$.
\end{lemma}

\begin{proof}
On the obstacle branch we must increase $F$ by $\varepsilon x^p$.
On the Burkholder branch the majorization is already strict
away from the joining cone. This allows us to leave $F$ unchanged
near $w=0$, where the determinant may degenerate.

Choose a smooth function $0\le\chi\le1$, zero on $[0,w_0/3]$
and one on $[2w_0/3,1]$, and set
\[
 F_\varepsilon(u,r)=F(u,r)+\varepsilon x^p\chi(w).
\]
By Lemma~\ref{bur:majorant}, the ratio
$(F-r^p+L^px^p)/x^p$ has a positive minimum on
$0\le w\le 2w_0/3$. Hence, for all sufficiently small
$\varepsilon>0$,
\[
 F_\varepsilon(u,r)\ge r^p-(L^p-\varepsilon)|u|^p .
\]

We verify that the differential inequalities persist.
On the Burkholder branch normalize $x+r=1$ by homogeneity.
There is no change for $w\le w_0/3$. On the compact interval
$w_0/3\le w\le w_0$ all four inequalities in the test with
$D_\sigma$ are strict, so they persist for small $\varepsilon$.

On the obstacle branch only $V$ changes. Thus $b$ is replaced by
$b_\varepsilon=(1-\varepsilon/L^p)b$. Since
$b\ge(\beta+a)/a>1$, we still have $b_\varepsilon>1$ for small
$\varepsilon$, which preserves the diagonal inequalities.
The coefficient of $b$ in~\eqref{bur:obst} tends to
$4(q+\sigma)(g(0)-1)>0$ as $t\downarrow0$, and the constant
term stays bounded. Since $b_\varepsilon\ge b/2\to\infty$
for $\varepsilon\le L^p/2$, positivity holds uniformly near zero.
On the remaining compact interval we use strict positivity
at $\varepsilon=0$.

The first derivatives of $F_\varepsilon$ match across the
cone by the choice of $\chi$ and the matching in~\eqref{bur:join}.
The field $Wv$ also matches since $T$ and $\lambda$ are continuous there.
Away from the axes $D^2F_\varepsilon$ and $D(Wv)$ are bounded by a
constant times $(x+r)^{-\beta}+x^{-\beta}$. These bounds are locally
integrable because $\beta<1$. The first derivatives of $F_\varepsilon$
and the field $Wv$ extend continuously across the axes and vanish at
the origin, so no boundary measures occur.
Lemma~\ref{belowcrit:integration} now gives
\[
 S_d(p)\le (L^p-\varepsilon)^{1/p}<L .
\]
For $\sigma=0$ the choice of $\varepsilon$ is independent of
$d\ge2$. For $d=3$ we may use $\sigma=1/2$ by the trace estimate
following~\eqref{belowcrit:test}.
\end{proof}

We now choose $f$ and $g$. We begin with the dimension-free
estimate, so $\sigma=0$. On the Burkholder branch it is useful
to add $A$ and $B$, since the terms containing $\alpha$ cancel.
Thus by~\eqref{bur:angular} we need only prove
\[
 (A-B)^2<16(1-f)-(A+B)^2,\qquad A+B=4-3f-wf'.
\]
For the natural choice $a=q$, we have $w_0=1/p$. The next
argument works up to $w=3/4$, which explains the restriction
$p\ge4/3$.

\begin{lemma}[The range $4/3\le p<2$]\label{bur:large}
Let $4/3\le p<2$, $a=q$ and $\sigma=0$. The functions
\[
 f(w)=\frac13+\frac{w^3}2,\qquad
 g(t)=1+\frac{\beta}{p}\left(1-H\frac{t^2}{q^2}\right),
 \qquad H=1-f(1/p),
\]
satisfy the hypotheses of Lemma~\ref{bur:strict}.
\end{lemma}

\begin{proof}
Here $0<H<2/3$ and $g(q)=1+\beta f(1/p)/p$, as required.

\smallskip\noindent\emph{The Burkholder branch.}
The sum is $A+B=3(1-w^3)$. Since $\alpha\le5/3$, subtraction gives
\[
 0<A-B=1+\frac{2\alpha w}3-3w^3+(\alpha+3)w^4
 \le P(w):=1+\frac{10w}9-3w^3+\frac{14w^4}3 .
\]
For positivity, $3w^3-4w^4$ has maximum less than one on this interval.
Putting $y=w^3$, it remains to prove
\[
 P(w)<\sqrt{5/3+10y-9y^2}.
\]
For $0\le w\le1/2$, use $14w^4/3\le7w^3/3$ and
\[
 \max_{w\ge0}\left(\frac{10w}9-\frac{11w^3}3\right)
 =\frac{20}{27}\sqrt{\frac{10}{99}}<\frac14.
\]
Thus $P(w)\le5/4+3y$, which is strictly below the concave right side
at both $y=0$ and $y=1/8$. On $1/2\le w\le3/4$, $P(y^{1/3})$
is convex, since its second derivative has the sign of $84y-10$.
At $w=3/4$ the two sides are respectively less than and greater than
$41/20$. This proves the assertion by concavity.

\smallskip\noindent\emph{The obstacle branch.}
Here $b\ge1/q$. The coefficient of $b$ in~\eqref{bur:obst}
is $4[q(g-1)-tg']>0$, so it suffices to substitute $b=1/q$.
Writing $h=H(t/q)^2$ and using $th'=2h$, we obtain
\[
 \frac{4D_0}{\beta^2T^2}\ge
 h\left[\frac8{pq}-\frac{4H}{p^2q^2}-\left(1-\frac2p\right)^2h\right]>0 .
\]
Indeed $H<2/3$, $4/9\le pq<2$, so the first two terms together are
at least $2/(pq)>1$. The last term has magnitude less than one.
\end{proof}

If we keep $a=q$ as $p\downarrow1$, the interval for $w$
increases to $[0,1)$. We avoid this difficulty by moving the
joining cone to $x=r/2$. Now $w\le2/3$ throughout the Burkholder
branch. This changes $L$ from $1/q$ to the first bound
in~\eqref{bur:sharp-range}.

\begin{lemma}[The range $1<p<4/3$]\label{bur:small}
Let $1<p<4/3$, $a=1/2$ and $\sigma=0$. The functions
\[
 f(w)=\frac13+\frac{w}{8(1-w)},\qquad
 g(t)=1+\beta\left(\frac7{18}+\frac{a-t}{2}\right)
\]
satisfy the hypotheses of Lemma~\ref{bur:strict}.
\end{lemma}

\begin{proof}
At contact $w_0=2/3$ and $w_0 f(w_0)=7/18$, so the two
expressions for $\lambda$ agree.

\smallskip\noindent\emph{The Burkholder branch.}
Set $\rho=r/x=w/(1-w)$. Then $0<\rho\le2$ and
$f=1/3+\rho/8$. Since $w(1-w)f'=\rho/8$ and $w^2f'=\rho^2/8$,
\eqref{bur:angular} gives
\[
 A+B=3-\frac{\rho}{2}-\frac{\rho^2}{8},\qquad
 A-B=1-\frac{\rho}{2}+\frac{\rho^2}{8}+2\alpha wf.
\]
The difference is positive and increases with $\alpha$. Taking
$\alpha=2$ gives the upper bound
\[
 A-B\le 1+\frac{\rho^2}{8}+\frac{5\rho}{6(1+\rho)}
 \le\frac{13}{12}+\frac{\rho}{2}.
\]
Indeed, multiplying the difference in the last inequality by
$24(1+\rho)$ gives $2-3\rho(1-\rho)(2-\rho)>0$, since
$\rho(1-\rho)\le1/4$. On the other hand,
\begin{align*}
 16(1-f)-(A+B)^2
 &=\frac53+\rho+\rho^2\left(\frac12-\frac{\rho}{8}
                                      -\frac{\rho^2}{64}\right)\\
 &\ge\frac53+\rho+\frac{3\rho^2}{16}>
 \left(\frac{13}{12}+\frac{\rho}{2}\right)^2.
\end{align*}
The last difference is
$71/144-\rho/12-\rho^2/16\ge11/144$. This proves $D_0>0$.

\smallskip\noindent\emph{The obstacle branch.}
Here $b=(\beta+a)a^{-q}t^{-\beta}$. Expanding~\eqref{bur:obst} gives
\[
 \frac{4D_0}{T^2}
 =4b\big(q(g-1)+\beta t/2\big)+4qg
       -(pg+\beta t/2)^2-\beta^2/4 .
\]
Since $g-1\ge 7\beta/18> a/2$ and $q+\beta=1$,
the weighted arithmetic-geometric mean inequality yields
\[
 4b\big(q(g-1)+\beta t/2\big)\ge
 2b a^q t^\beta=2(\beta+a).
\]
Also $pg+\beta t/2\le p(1+23\beta/36)\le59/36+q$.
Consequently
\[
 \frac{4D_0}{T^2}\ge 2(\beta+a)+4q(1+7\beta/18)
 -(59/36+q)^2-\beta^2/4
 =\frac{83}{1296}+\frac79q-\frac{101}{36}q^2>0 .
\]
The last quadratic is concave. Its values at $0$ and $1/3$ are
$83/1296$ and $5/432$, respectively.
\end{proof}

Why can we keep $a=q$ in dimension three even when $p$ is
close to one? In~\eqref{belowcrit:chain} the matrix $K$ is now
of order two. Using $|K|^2\ge m^2/2$ allows us to take
$\sigma=1/2$. This increases the right-hand side
of~\eqref{bur:angular} by $4f$ and permits a single choice
of $f$ throughout $1<p<2$.

\begin{lemma}[Dimension three]\label{bur:three}
Let $1<p<2$, $a=q$ and $\sigma=1/2$. The functions
\[
 f(w)=1+w(1-w),\qquad g(t)=1+\frac{\beta}{p}f(1/p)
\]
satisfy the hypotheses of Lemma~\ref{bur:strict}.
\end{lemma}

\begin{proof}
Since $w_0=1/p$, the constant value of $g$ gives the required
matching at $t=q$.

\smallskip\noindent\emph{The Burkholder branch.}
We have to prove $A^2+B^2<8-4f$. For fixed $w$ the left-hand
side is convex in $\alpha$, so it suffices to check $\alpha=1,2$.
At $\alpha=1$,
\[
 A=w-w(1-w)(4-3w),\qquad B=1-w(1-w)(1+3w).
\]
Both have absolute value at most one, whereas $8-4f\ge3$. At $\alpha=2$,
\[
 A=2w\big(1-2(1-w)^2\big),\qquad
 B=(1-w)\big(1-w-4w^2\big).
\]
Thus $|A|\le2w$ and
\[
 B^2\le (1-w)^2\max\{(1-w)^2,16w^4\}<4(1-w),
\]
since $16w^4(1-w)\le4w^3<4$. Hence
$A^2+B^2<4w^2+4(1-w)=8-4f$.

\smallskip\noindent\emph{The obstacle branch.}
Write $f_0=f(1/p)$ and $s=\beta f_0/p$. Since $g=1+s$
is constant, \eqref{bur:obst} reduces to
\[
 D_{1/2}/T^2=(b-q)(b-1-s/2)-(b-p(1+s)/2)^2 .
\]
This is affine in $b$ with positive slope $(p-1/2)s$.
As $b\ge1/q$, its minimum occurs at $b=1/q$ and equals
\[
 \frac{\beta^2}{4}\left(\frac{2f_0}{q}-(f_0-1)^2\right)>0
\]
since $1\le f_0\le5/4$.
\end{proof}

\begin{proof}[Proof of Proposition~\ref{bur:result}]
By Lemma~\ref{bur:strict} it remains to compute $L$
in~\eqref{bur:join}. For $4/3\le p<2$, the choice $a=q$
in Lemma~\ref{bur:large} gives $\vsup(p)<1/q$.
For $1<p<4/3$, the choice $a=1/2$ in Lemma~\ref{bur:small} gives
\[
 \vsup(p)<L=\frac1q\big[(\tfrac32-q)(2q)^q\big]^{1/p}.
\]
Finally, taking $a=q$ in Lemma~\ref{bur:three} gives $S_3(p)<1/q$ for all $1<p<2$.
\end{proof}

Since $(\tfrac32-q)(2q)^q<3/2$ for $0<q<1/3$,
Proposition~\ref{bur:result} proves Theorem~\ref{thm:upper}
below two. To compare the two methods, observe that
\eqref{below:davis-bracket} gives
\[
 \frac{3}{2(p-1)}<\frac2{z_p},\qquad
 \frac1{p-1}<\frac4{3z_p}\le\frac{2(d+1)}{(d+3)z_p}
 \quad(d\ge3).
\]
Thus the analytic bound improves the dimension-free estimate
from projection throughout $1<p<2$. For $d\ge4$ and $1<p<4/3$
one can use the smaller of the bounds in Theorem~\ref{below:main}
and Proposition~\ref{bur:result}. In the plane,
Proposition~\ref{plan:result} gives a bound strictly below $1/(p-1)$.

\section{Analytic upper bounds above \texorpdfstring{$L^2$}{L2}}
\label{ch:analytic}\label{sec:upper}\label{sec:framework}

Applying the criterion of Section~\ref{belowcrit:section} to a stretched
version of Pichorides' harmonic function, we prove
\[
 \vsup(p)\le\Lambda_p<\sqrt{37/36}\,C_p,\qquad p>2.
\]

\begin{remark}\label{rem:isotropic-motivation}
The proof of the martingale inequality behind~\eqref{classic:isotropic}
suggested the form of our majorant. For $p>2$, the construction
in~\cite[Section~3]{IsotropicNote} gives a homogeneous majorant
of $r^p-c_{p,d}^p|u|^p$, where $r=|v|$
and $(u,v)\in\R\times\R^d$. Its harmonic branch satisfies
\[
 \Psi_{uu}+\Psi_{rr}+\frac{d-1}{r}\Psi_r=0,\qquad r>c_{p,d}|u|,
\]
and agrees with the obstacle to first order on the boundary
of the cone. For instance, when $d=3$, the equation reduces to
$(r\Psi)_{uu}+(r\Psi)_{rr}=0$. Up to a positive constant the branch is
\[
 \Psi(u,r)=\frac1r\Re(r+iu)^{p+1},\qquad
 c_{p,3}=\cot\frac{\pi}{2(p+1)} .
\]

For the Riesz vector we retain homogeneity and first-order contact
along a cone. The difference is already apparent at $p=2$.
The isotropic harmonic polynomial is $r^2-du^2$, whereas the
$L^2$ isometry calls for $r^2-u^2$. Along a harmonic gradient
the Laplacian of the latter is a horizontal divergence. This
suggests the correction we use below. In Section~\ref{ch:cotlar}
we allow its coefficient to depend on the angle.
\end{remark}

\medskip
\noindent\begin{minipage}{\linewidth}
\setlength{\parindent}{1.5em}
\linespread{1}\fontsize{10.5}{12.65}\selectfont
\setlength{\abovedisplayskip}{6pt plus 2pt minus 3pt}
\setlength{\belowdisplayskip}{6pt plus 2pt minus 3pt}
\setlength{\belowdisplayshortskip}{4pt plus 1pt minus 2pt}
\proofoutline{Outline of the proof of the upper bound for \texorpdfstring{$p>2$}{p > 2}}

Let $u=P_tf$, $v=P_t\RR f$ and $r=|v|$. The case $p=2$ suggests the
correction we need. Write $(u,v)=-\nabla_{t,x}w$, $H=D_x^2w$ and
$D=(\tr H)I-H$ as in Section~\ref{prelim:poisson}. Then
\[
 \Delta_{x,t}(r^2-u^2)
 =2\big(\tr(H^2)-(\tr H)^2\big)=2\Div_x(Dv).
\]
Thus the Laplacian can have either sign, yet its integral in $x$ is zero.

\smallskip
\noindent\textit{From an identity to an inequality.}
For $p>2$ we seek a majorant $F(u,r)\ge r^p-\Lambda^p|u|^p$ and a
function $W$ such that
\[
 \Delta_{x,t}F(u,r)+\Div_x\big(W(u,r)Dv\big)\le0 .
\]
The columns of $D$ have divergence zero, so no third derivatives of
$w$ occur. Integration in $x$ eliminates the divergence and makes
the horizontal integral of $F$ concave in $t$. Since this integral tends to
zero at infinity, its boundary value is nonpositive. Hence $S_d(p)\le\Lambda$.

\smallskip
\noindent\textit{Why stretch the Pichorides function?}
Put $\Lambda=\beta C_p$ and $\delta=\beta^2-1$. We take
\[
 F(u,r)=
 \begin{cases}
 A_p\Re(r+i\beta u)^p,&r\ge\Lambda|u|,\\
 r^p-\Lambda^p|u|^p,&r\le\Lambda|u|.
 \end{cases}
\]
Matching first derivatives at $r=\Lambda|u|$ determines $A_p$.
On the outer cone, $F_{uu}+F_{rr}=-\delta F_{rr}$. Taking $\beta$
slightly larger than one gives a negative term to control the mixed
terms. One of them can be eliminated altogether. Indeed, the choice
\[
 W=-2F_r/r+2ar^{p-2}\qquad\text{gives}\qquad 2F_{ur}+rW_u=0
\]
and leaves the coefficient $a$ at our disposal.

\smallskip
\noindent\textit{How small can we make the stretch?}
After completing squares, the decisive condition on the outer cone
is a determinant inequality. It suffices to check it at $u=0$ and at
$r=\Lambda|u|$. These two endpoints give lower bounds $d_0(a)$ and $d_1(a)$ for
$\delta$ in~\eqref{analytic:endpoint-thresholds}. On $1<a<\min(A_p,p/2)$,
$d_0$ decreases and $d_1$ increases. Thus the smallest stretch
for constant coefficients in this interval is determined by
\[
 \delta_p=\min_a\max\{d_0(a),d_1(a)\}=d_0(a_p)=d_1(a_p).
\]
We check the inner cone separately with the same coefficients.

For instance, at $p=3$ the balance reduces to $3/2-a=a-1$, giving
$a_3=5/4$ and $\delta_3=1/64$. For general $p>2$, explicit trial
coefficients give $\delta_p<1/36$, while $a=1$ gives
$\delta_p\le(p-1)^{-2}$. Consequently,
\[
 \vsup(p)\le C_p\sqrt{1+\delta_p}<\sqrt{37/36}\,C_p,\qquad
 \vsup(p)-C_p=O(p^{-1})\quad(p\to\infty).
\]
Combining the two estimates for $\delta_p$ gives $p^2\delta_p\le49/36$.
This bound and the elementary inequality $t\cot t\le1-t^2/3$ for
$t=\pi/(2p)$ yield $\vsup(p)<2p/\pi$. For $p\ge3$ this also gives $\vsup(p)<p-1$.
For $2<p\le3$ the latter estimate follows from the concavity of $C_p$
and the finer bound $\delta_p\le(p-2)/12$.
\par\end{minipage}\par

\Needspace{5\baselineskip}
\subsection{The quadratic case and the differential criterion}\label{upper:poisson}

For $u=P_tf$ and $v=P_t\RR f$, harmonicity gives
\[
 \Delta_{x,t}(|v|^2-\lambda^2u^2)
 =2|\nabla_{x,t}v|^2-2\lambda^2|\nabla_{x,t}u|^2.
\]
At $\lambda=1$ the terms involving $\nabla_xu=v_t$ cancel.
Since $D_xv=-H$ and $u_t=\tr H$, the difference is
$2\Div_x(Dv)$. Thus $F(u,r)=r^2-u^2$ and $W=-2$ give equality
in~\eqref{belowcrit:ineq}, in agreement with the $L^2$ isometry.

For $p>2$ we use the criterion in~\eqref{belowcrit:test} that holds
in every dimension. With the notation of Section~\ref{belowcrit:section},
we must verify
\[
 V+R<0,\qquad V+T<0,\qquad T+W\le0,\qquad D_0\ge0.
\]
The first two inequalities involve only $F$. The last two determine
how we choose $W$. Once we check the matching and regularity conditions,
Lemma~\ref{belowcrit:integration} gives the integral inequality.

\subsection{The analytic estimate for \texorpdfstring{$p>2$}{p > 2}}\label{sec:analytic}

\subsubsection{The majorant and divergence correction}\label{analytic:amplitude-contact}

We first state the bound for each $p>2$. The equation for the
coefficient $a_p$ comes from balancing the determinant conditions
at the two ends of an angular interval.

\begin{proposition}\label{analytic:main}
Let $p>2$ and set
\begin{equation}\label{riesz:analytic-parameters}
 q=p-1,\qquad \alpha=\frac{\pi}{2p},\qquad
 A_p=\frac{\cos^{p-1}\alpha}{\sin\alpha},\qquad
 \kappa_p=2\cos^2\alpha.
\end{equation}
Let $a_p$ be the unique number in $(1,\min(A_p,p/2))$ satisfying
\begin{equation}\label{riesz:analytic-balance}
 \frac{(A_p-a_p)^2}{A_p(A_p-2a_p/p)}
 =\frac{(a_p-1)^2}{\kappa_p(\kappa_p-2a_p/p)},
\end{equation}
and define
\begin{equation}\label{riesz:analytic-delta}
 \delta_p=\frac{(A_p-a_p)^2}
 {(p-1)^2A_p(A_p-2a_p/p)}.
\end{equation}
With
\begin{equation}\label{riesz:analytic-lambda}
 \beta_p=\sqrt{1+\delta_p},\qquad
 \Lambda_p=\beta_p C_p,
\end{equation}
we have, for every integer $d\ge2$,
\begin{equation}\label{riesz:uniform}
 S_d(p)\le\Lambda_p.
\end{equation}
\end{proposition}

By Lemma~\ref{analytic:optimal-coefficient}, $a_p$ uniquely minimizes
the larger of the two endpoint thresholds over constant coefficients
$1<a<\min(A_p,p/2)$. The norm bound also holds for $d=1$ by
Pichorides' theorem~\cite{Pich}.

Fix $p>2$ and abbreviate $A=A_p$, $\kappa=\kappa_p$, $a=a_p$,
$\delta=\delta_p$, $\beta=\beta_p$, and $\Lambda=\Lambda_p$.
The amplitude estimates used below are proved independently in
Lemma~\ref{analytic:amplitude-bounds}.

\noindent\emph{Construction of the majorant.}

The harmonic branch in Pichorides' proof vanishes at angle
$\alpha=\pi/(2p)$. Replacing $u$ by $\beta u$ moves the contact
cone from $r=C_p|u|$ to $r=\Lambda|u|$, where
$\Lambda=\beta C_p$. The amplitude $A$ is chosen so that the
radial derivative agrees with that of $r^p-\Lambda^p|u|^p$ on
this cone. Thus the value and first derivatives are matched before
we choose the divergence correction.

For $0\le\theta\le\alpha$, define
\begin{equation}\label{analytic:B}
 B_\theta=\frac{A\cos(q\theta)}{\cos^q\theta}.
\end{equation}
Since $q\alpha=\pi/2-\alpha$, the choice of $A$ gives
$B_\alpha=1$. Differentiation gives
\begin{equation}\label{analytic:B-monotone}
 B_\theta'=-\frac{qA\sin((p-2)\theta)}{\cos^{q+1}\theta}<0
 \qquad(0<\theta\le\alpha).
\end{equation}
In particular,
\begin{equation}\label{analytic:A-positive}
 A=B_0>1,\qquad 1\le B_\theta\le A.
\end{equation}

Define
\begin{equation}\label{analytic:F}
 F(u,r)=
 \begin{cases}
 A\,\operatorname{Re}(r+i\beta u)^p,&r\ge\Lambda|u|,\\[1mm]
 r^p-\Lambda^p|u|^p,&r\le\Lambda|u|.
 \end{cases}
\end{equation}
The outer branch uses the logarithm in the right half-plane and is
even in $u$. Set $F(0,0)=0$. On the outer cone, write
\[
 \theta=\arctan\frac{\beta|u|}{r},\qquad
 \rho=(r^2+\beta^2u^2)^{1/2},\qquad 0\le\theta\le\alpha.
\]
Then $F=A\rho^p\cos(p\theta)$ and
\begin{equation}\label{analytic:Fr}
 F_r=Ap\rho^q\cos(q\theta)=pr^{p-1}B_\theta.
\end{equation}
On $r=\Lambda|u|$, we have $\theta=\alpha$, so $F=0$ and
$F_r=pr^{p-1}$. For $u>0$ on this boundary,
\[
 F_u=-Ap\beta\rho^q\sin(q\alpha)
     =-p\beta r^q\cot\alpha=-p\Lambda r^q.
\]
These match the inner derivatives, also for $u<0$ by evenness.

Since $F_r\ge pr^{p-1}$, integration from the contact point
$r=\Lambda|u|$ gives
\begin{equation}\label{analytic:majorization}
 F(u,r)\ge r^p-\Lambda^p|u|^p.
\end{equation}
At $u=0$ use $F(0,r)=Ar^p\ge r^p$. On the inner cone equality holds.

\begin{figure}[htbp]
\centering
\resizebox{\linewidth}{!}{%
\begin{tikzpicture}[
  x=1pt,y=1pt,inner sep=1pt,font=\footnotesize,
  frame/.style={black!80,line width=.48pt},
  guide/.style={SteinGray,densely dotted,line width=.5pt},
  majorant/.style={SteinBlue,line width=1.45pt},
  obstacle/.style={SteinRed,line width=1pt,dash pattern=on 4pt off 2.3pt},
  tangent/.style={SteinGray,line width=.85pt,densely dotted},
  tick/.style={font=\scriptsize}]
\node at (94,171) {(a) Contact with the obstacle};
\node at (282,171) {(b) Radial derivative matching};
\begin{scope}[shift={(25,73)},x=115pt,y=38pt]
  \foreach \v in {-1,0,1,2}{
    \draw[SteinGrid,line width=.3pt] (0,\v) -- (1.2,\v);
    \draw[frame] (-.022,\v) -- (0,\v);
    \node[tick,left] at (-.03,\v) {$\v$};
  }
  \foreach \v in {0,0.4,0.8,1.2}{
    \draw[frame] (\v,-1.2) -- (\v,-1.265);
    \node[tick,below] at (\v,-1.28) {$\v$};
  }
  \draw[guide] (1,-1.2) -- (1,2.18);
  \draw[frame] (0,2.18) -- (0,-1.2) -- (1.2,-1.2);
  \draw[majorant] (0,2.06066)
    .. controls (0.16667,2.06066) and (0.33333,1.88262) .. (0.5,1.53412)
    .. controls (0.66667,1.18562) and (0.83333,0.66667) .. (1,0)
    .. controls (1.03333,-0.13333) and (1.06667,-0.28663) .. (1.1,-0.4641)
    .. controls (1.13333,-0.64157) and (1.16667,-0.8432) .. (1.2,-1.0736);
  \draw[obstacle] (0,1)
    .. controls (0.06667,1) and (0.13333,1.00053) .. (0.2,0.9984)
    .. controls (0.26667,0.99627) and (0.33333,0.99147) .. (0.4,0.9744)
    .. controls (0.46667,0.95733) and (0.53333,0.928) .. (0.6,0.8704)
    .. controls (0.66667,0.8128) and (0.73333,0.72693) .. (0.8,0.5904)
    .. controls (0.86667,0.45387) and (0.93333,0.26667) .. (1,0)
    .. controls (1.03333,-0.13333) and (1.06667,-0.28663) .. (1.1,-0.4641)
    .. controls (1.13333,-0.64157) and (1.16667,-0.8432) .. (1.2,-1.0736);
  \draw[tangent] (.845,.62) -- (1.15,-.6);
  \fill[black!85] (1,0) circle[radius=1.85pt];
  \node[above right] at (1.01,.11) {$t=1$};
  \draw[majorant] (.045,-.27) -- (.21,-.27);
  \draw[obstacle]  (.045,-.585) -- (.21,-.585);
  \draw[tangent]   (.045,-.887) -- (.21,-.887);
  \node[right] at (.238,-.27) {$F/r^4$};
  \node[right] at (.238,-.585) {$\phi(t)=1-t^4$};
  \node[right] at (.238,-.887) {Common tangent};
\end{scope}
\node at (94,7) {$t=\Lambda |u|/r$};
\begin{scope}[shift={(215,36)},x=133pt,y=100pt]
  \foreach \v/\w in {0/1,.5/1.5,1/2}{
    \draw[SteinGrid,line width=.3pt] (0,\v) -- (1.02,\v);
    \draw[frame] (-.019,\v) -- (0,\v);
    \node[tick,left] at (-.026,\v) {$\w$};
  }
  \foreach \v in {0,0.25,0.5,0.75,1}{
    \draw[frame] (\v,-.086) -- (\v,-.111);
    \node[tick,below] at (\v,-.116) {$\v$};
  }
  \draw[guide] (1,-.086) -- (1,1.2);
  \draw[frame] (0,1.2) -- (0,-.086) -- (1.02,-.086);
  \draw[majorant] (0,1.06066)
    .. controls (0.33333,1.06066) and (0.66667,0.70711) .. (1,0);
  \draw[obstacle] (0,0) -- (1.02,0);
  \fill[black!85] (0,1.06066) circle[radius=1.8pt]
                  (1,0) circle[radius=1.8pt];
  \node[above right] at (.012,1.08) {$A$};
  \draw[majorant] (.04,.306) -- (.174,.306);
  \draw[obstacle] (.04,.17) -- (.174,.17);
  \node[right] at (.2,.306) {$F_r/(4r^3)$};
  \node[right] at (.2,.17) {Obstacle derivative};
\end{scope}
\node at (282,7) {$t=\Lambda |u|/r$};
\end{tikzpicture}%
}
\caption{Contact and majorization for $p=4$, in the normalized coordinate
$t=\Lambda_4|u|/r$. On the left, $F/r^4$ meets the obstacle
$1-t^4$ at $t=1$, with equal values and first derivatives, and coincides
with it for $t\ge1$. On the right, the outer normalized radial derivative
$F_r/(4r^3)$ decreases to $1$ at contact and remains at least $1$.
This is the derivative comparison used to prove majorization.
The stretch is absorbed into the coordinate $t$.}
\label{fig:majorant-contact}
\end{figure}
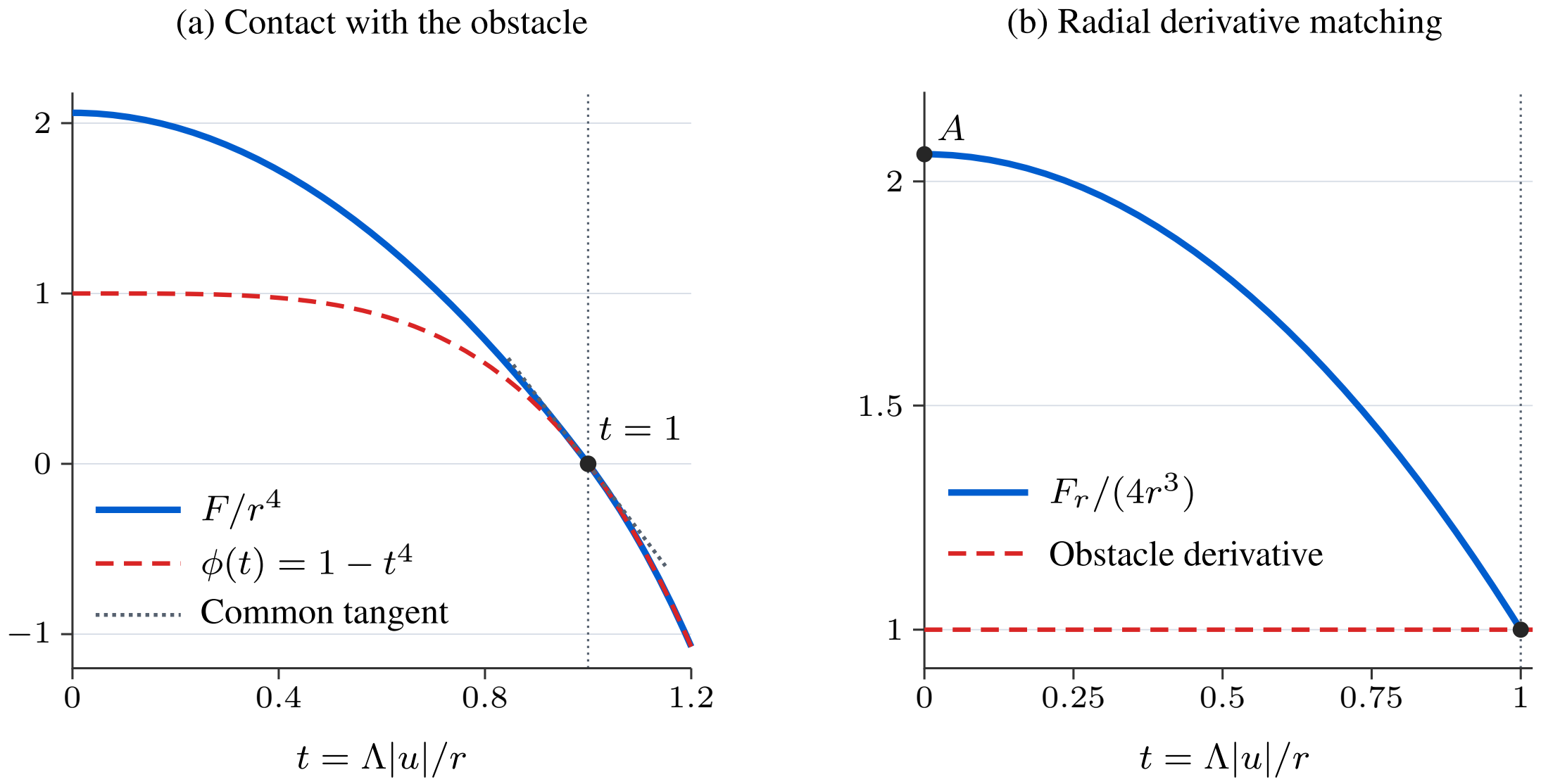

The matching and derivative comparison are illustrated in
Figure~\ref{fig:majorant-contact}.

To cancel the mixed coefficient $J=2F_{ur}+rW_u$ in
\eqref{belowcrit:chain}, we take $W=-2T$ up to a term independent
of $u$. By homogeneity this term must be a multiple of $r^{p-2}$.
Thus we put
\begin{equation}\label{analytic:W}
 W(u,r)=-2T(u,r)+2a r^{p-2}\qquad(r>0).
\end{equation}
At $r=0$ set $W(u,0)=0$, in agreement with the inner formula below.
Since $rT_u=F_{ur}$ and $rT_r=R-T$, we have
\begin{equation}\label{analytic:JQ}
 J=2F_{ur}+rW_u=0,
 \qquad Q=-2(R+T)+2ap r^{p-2}.
\end{equation}
Substituting in~\eqref{belowcrit:det} gives
\begin{equation}\label{analytic:det-expanded}
 D_0=(V+R)\bigl(2aqr^{p-2}-R\bigr)
                  -\bigl(T-apr^{p-2}\bigr)^2.
\end{equation}
\subsubsection{The determinant conditions and the norm estimate}\label{analytic:norm-proof}

The outer cone determines the stretch. We compute second derivatives
separately on the two open cones, taking one-sided limits at their
common boundary away from the origin. On $r>\Lambda|u|$ we obtain
\begin{equation}\label{analytic:UR}
 V=-(1+\delta)R,
 \qquad R=Apq\rho^{p-2}\cos((p-2)\theta)>0.
\end{equation}
For $0\le z\le\tan\alpha$, define
\[
 G(z)=A\operatorname{Re}(1+iz)^{p-2},
 \qquad B(z)=A\operatorname{Re}(1+iz)^{p-1}.
\]
Here $z=\beta|u|/r=\tan\theta$ and $B(z)=B_\theta$.
The endpoint values are
\begin{equation}\label{analytic:angular-endpoints}
 G(0)=B(0)=A,
 \qquad G(\tan\alpha)=\kappa,
 \qquad B(\tan\alpha)=1.
\end{equation}
We have $R=pqr^{p-2}G$ and $T=pr^{p-2}B$, so
\eqref{analytic:det-expanded} becomes
\begin{equation}\label{analytic:det-outer}
 \frac{D_0}{p^2r^{2p-4}}
 =q^2\delta G(G-2a/p)-(B-a)^2.
\end{equation}

The condition $D_0\ge0$ on the outer cone reduces to inequalities
at $z=0$ and $z=\tan\alpha$.

\begin{lemma}\label{analytic:endpoint-maximum}
For $1<a<\min(A,p/2)$, the function
\[
 Q_a(z)=\frac{(B(z)-a)^2}{G(z)(G(z)-2a/p)}
\]
attains its maximum at one of the two endpoints of
$[0,\tan\alpha]$. Consequently, the outer determinant is
nonnegative if and only if
\begin{equation}\label{analytic:endpoint-thresholds}
 \delta\ge\max\{d_0(a),d_1(a)\},\qquad
 d_0(a)=\frac{(A-a)^2}{q^2A(A-2a/p)},\quad
 d_1(a)=\frac{(a-1)^2}{q^2\kappa(\kappa-2a/p)}.
\end{equation}
\end{lemma}

\begin{proof}
The function $B$ decreases strictly from $A$ to $1$. The function
$G$ increases from $A$ to $\kappa$ when $2<p<3$, is constant when
$p=3$, and decreases from $A$ to $\kappa$ when $p>3$.
These assertions follow by differentiation, and $G>1$ throughout. Also
\[
 B(z)=G(z)-Az\operatorname{Im}(1+iz)^{p-2}\le G(z).
\]
The denominator of $Q_a$ is positive because $2a/p<1$.
Writing
\[
 E=\frac{(B-a)(G-a/p)}{G(G-2a/p)},
\]
we obtain
\[
 Q_a'=\frac{2(B-a)}{G(G-2a/p)}\,(B'-EG').
\]
It suffices to show $B'-EG'<0$ for $0<z\le\tan\alpha$.
Then $Q_a$ decreases until $B=a$ and increases afterwards.

Suppose first that $p>3$. Then $G'<0$ and, with
$\theta=\arctan z$,
\[
 \frac{|B'|}{|G'|}
 =\frac{q}{p-2}\bigl(1+z\cot((p-3)\theta)\bigr)>1.
\]
When $B>a$, we have $0<E<1$. The upper bound follows from
\[
 G(G-2a/p)-(B-a)(G-a/p)
 =(G-a/p)(G-B)+\frac ap(qG-a)>0.
\]
Thus $B'-EG'<0$ in this region. When $B\le a$, we have
$E\le0$, and the same conclusion is immediate.

Now suppose that $2<p<3$, so $G'>0$. The conclusion is immediate
when $B\ge a$. When $B<a$, convexity of $\tan$ gives
\[
 \frac{|B'|}{G'}
 =\frac{q}{p-2}\bigl(z\cot((3-p)\theta)-1\bigr)
 \ge\frac{q}{3-p}>\frac p2.
\]
On the other hand, $G\ge A>a$ and $B\ge1$, so
\[
 |E|\le\frac{a-1}{G-2a/p}
       \le\frac{a-1}{a(1-2/p)}
       <\frac{p}{2a}<\frac p2.
\]
Again $B'-EG'<0$. At $p=3$, $G$ is constant and the assertion
follows directly from the strict decrease of $B$.
The endpoint values in \eqref{analytic:angular-endpoints} now give
\eqref{analytic:endpoint-thresholds}.
\end{proof}

We minimize the required stretch by choosing $a$ so that
$d_0(a)=d_1(a)$.

\begin{lemma}\label{analytic:optimal-coefficient}
There is a unique $a=a_p$ in $1<a<\min(A,p/2)$ such that
$d_0(a)=d_1(a)$. This coefficient minimizes
$\max\{d_0(a),d_1(a)\}$ in that interval. The value
$\delta_p=d_0(a_p)=d_1(a_p)$ is positive.
\end{lemma}

\begin{proof}
Differentiation gives
\[
 d_0'(a)=-\frac{2(A-a)(qA-a)}
 {pq^2A(A-2a/p)^2}<0,
 \qquad
 d_1'(a)=\frac{2(a-1)(p\kappa-a-1)}
 {pq^2\kappa(\kappa-2a/p)^2}>0.
\]
To locate their crossing, introduce the comparison coefficient
\begin{equation}\label{analytic:balanced-coefficient}
 a^\circ=\frac{A(\kappa+1)}{A+\kappa}.
\end{equation}
It satisfies $1<a^\circ<A$ and
\[
 \frac{A-a^\circ}{A}
 =\frac{a^\circ-1}{\kappa}
 =\frac{A-1}{A+\kappa}.
\]
The monotonicity of $G$ proved above shows that $A\le\kappa$ for
$2<p\le3$ and $A\ge\kappa$ for $p\ge3$. Hence
$d_0(a^\circ)\ge d_1(a^\circ)$ in the first range, with the reverse
inequality in the second.

For $2<p\le3$, Lemma~\ref{analytic:amplitude-bounds} gives
$A\le p/2$. Since $d_0(A)=0<d_1(A)$, there is a unique crossing in
$[a^\circ,A)$, and it belongs to the required interval.
For $p\ge3$, the same lemma and $\kappa\le2$ give
\begin{equation}\label{analytic:coefficient-upper}
 a^\circ\le\frac{3(4p-3)}{4p+9}<\frac p2,
 \qquad
 1-\frac{2a^\circ}{p}\ge\frac17.
\end{equation}
For the first inequality, the expression in
\eqref{analytic:balanced-coefficient} increases in both $A$ and
$\kappa$. For the strict upper bound, use
$4p^2-15p+18>0$. The final inequality follows from
\[
 1-\frac{6(4p-3)}{p(4p+9)}-\frac17
 =\frac{6(p-3)(4p-7)}{7p(4p+9)}\ge0.
\]
Since $d_0(1)>d_1(1)=0$, the crossing now lies in $(1,a^\circ]$.
Strict monotonicity proves uniqueness and the minimizing assertion.
\end{proof}

\begin{figure}[htbp]
\centering
\resizebox{\linewidth}{!}{%
\begin{tikzpicture}[
  x=1pt,y=1pt,inner sep=1pt,font=\footnotesize,
  frame/.style={SteinGray,line width=.45pt},
  tick/.style={font=\scriptsize,text=SteinGray},
  lower/.style={SteinBlue,line width=1.35pt},
  upper/.style={SteinRed,line width=1.2pt,dash pattern=on 5pt off 3pt},
  envelope/.style={black!85,line width=.85pt,dotted}]
\node at (98,160) {Minimax coefficient, $p=4$};
\node at (289,160) {Angular threshold at $a=a_4$};
\node[rotate=90] at (4,87) {Threshold for $\delta$};
\node[rotate=90] at (190,87) {$Q_{a_4}(\tan(\alpha t))/q^2$};
\begin{scope}[shift={(34,27)},x=128pt,y=1.2pt]
  \foreach \v/\w in {0/0.00,20/0.02,40/0.04,60/0.06,80/0.08,100/0.10}{
    \draw[frame] (-.018,\v) -- (0,\v);
    \node[tick,left] at (-.027,\v) {$\w$};
  }
  \foreach \v/\w in {0/1,.25/1.25,.46468234/a_4,.75/1.75,1/2}{
    \draw[frame] (\v,0) -- (\v,-2);
    \node[tick,below] at (\v,-2.5) {$\w$};
  }
  \draw[frame] (0,100) -- (0,0) -- (1,0);
  \draw[frame,densely dotted] (.46468234,0) -- (.46468234,14.41813);
  \draw[lower] (0,38.86828)
    .. controls (0.04167,36.33335) and (0.08333,33.87672) .. (0.125,31.5086)
    .. controls (0.16667,29.14049) and (0.20833,26.86087) .. (0.25,24.68182)
    .. controls (0.29167,22.50277) and (0.33333,20.42426) .. (0.375,18.46068)
    .. controls (0.40489,17.05189) and (0.43479,15.70231) .. (0.46468,14.41813)
    .. controls (0.50979,12.48049) and (0.55489,10.69149) .. (0.6,9.07642)
    .. controls (0.63333,7.88287) and (0.66667,6.7844) .. (0.7,5.79329)
    .. controls (0.73333,4.80218) and (0.76667,3.91839) .. (0.8,3.15642)
    .. controls (0.83333,2.39446) and (0.86667,1.75428) .. (0.9,1.2531)
    .. controls (0.93333,0.75193) and (0.96667,0.3897) .. (1,0.18706);
  \draw[upper] (0,0)
    .. controls (0.04167,0) and (0.08333,0.28) .. (0.125,0.88851)
    .. controls (0.16667,1.49702) and (0.20833,2.43382) .. (0.25,3.7593)
    .. controls (0.29167,5.08477) and (0.33333,6.79861) .. (0.375,8.9769)
    .. controls (0.40489,10.53974) and (0.43479,12.34194) .. (0.46468,14.41813)
    .. controls (0.50979,17.5508) and (0.55489,21.30499) .. (0.6,25.83098)
    .. controls (0.63333,29.17569) and (0.66667,32.9425) .. (0.7,37.20985)
    .. controls (0.73333,41.4772) and (0.76667,46.2447) .. (0.8,51.61142)
    .. controls (0.83333,56.97814) and (0.86667,62.94351) .. (0.9,69.63454)
    .. controls (0.93333,76.32556) and (0.96667,83.74138) .. (1,92.04746);
  \draw[envelope] (0,38.86828)
    .. controls (0.04167,36.33335) and (0.08333,33.87672) .. (0.125,31.5086)
    .. controls (0.16667,29.14049) and (0.20833,26.86087) .. (0.25,24.68182)
    .. controls (0.29167,22.50277) and (0.33333,20.42426) .. (0.375,18.46068)
    .. controls (0.40489,17.05189) and (0.43479,15.70231) .. (0.46468,14.41813)
    .. controls (0.50979,17.5508) and (0.55489,21.30499) .. (0.6,25.83098)
    .. controls (0.63333,29.17569) and (0.66667,32.9425) .. (0.7,37.20985)
    .. controls (0.73333,41.4772) and (0.76667,46.2447) .. (0.8,51.61142)
    .. controls (0.83333,56.97814) and (0.86667,62.94351) .. (0.9,69.63454)
    .. controls (0.93333,76.32556) and (0.96667,83.74138) .. (1,92.04746);
  \draw[lower] (.042,93) -- (.18,93);
  \draw[upper] (.042,85) -- (.18,85);
  \draw[envelope] (.042,77) -- (.18,77);
  \node[right] at (.205,93) {$d_0(a)$};
  \node[right] at (.205,85) {$d_1(a)$};
  \node[right] at (.205,77) {$\max\{d_0,d_1\}$};
  \node at (.36,54) {Balanced minimum};
  \draw[frame] (.36,49) -- (.46468234,14.41813);
  \fill[black!85] (.46468234,14.41813) circle[radius=2pt];
\end{scope}
\node at (98,6) {Coefficient $a$};
\begin{scope}[shift={(227,27)},x=124pt,y=6.67pt]
  \foreach \v/\w in {0/0.000,5/0.005,10/0.010,15/0.015}{
    \draw[frame] (-.019,\v) -- (0,\v);
    \node[tick,left] at (-.028,\v) {$\w$};
  }
  \foreach \v in {0,0.25,0.5,0.75,1}{
    \draw[frame] (\v,0) -- (\v,-.36);
    \node[tick,below] at (\v,-.45) {$\v$};
  }
  \draw[frame] (0,18) -- (0,0) -- (1,0);
  \draw[lower] (0,14.41813)
    .. controls (0.03333,14.41813) and (0.06667,14.28273) .. (0.1,14.01523)
    .. controls (0.13333,13.74773) and (0.16667,13.34803) .. (0.2,12.82689)
    .. controls (0.23333,12.30574) and (0.26667,11.66291) .. (0.3,10.91934)
    .. controls (0.33333,10.17578) and (0.36667,9.33102) .. (0.4,8.42169)
    .. controls (0.43333,7.51236) and (0.46667,6.5376) .. (0.5,5.55965)
    .. controls (0.53333,4.5817) and (0.56667,3.59899) .. (0.6,2.71712)
    .. controls (0.62667,2.01162) and (0.65333,1.37078) .. (0.68,0.88228)
    .. controls (0.695,0.60751) and (0.71,0.38155) .. (0.725,0.22642)
    .. controls (0.73888,0.08291) and (0.75275,0) .. (0.76663,0)
    .. controls (0.78109,0) and (0.79554,0.08981) .. (0.81,0.30177)
    .. controls (0.82333,0.49726) and (0.83667,0.79662) .. (0.85,1.23241)
    .. controls (0.86333,1.6682) and (0.87667,2.24026) .. (0.89,2.99024)
    .. controls (0.9,3.55273) and (0.91,4.21546) .. (0.92,5.00036)
    .. controls (0.93,5.78525) and (0.94,6.69224) .. (0.95,7.74796)
    .. controls (0.96,8.80369) and (0.97,10.00806) .. (0.98,11.39362)
    .. controls (0.98667,12.31733) and (0.99333,13.32169) .. (1,14.41813);
  \draw[upper,line width=.9pt] (0,14.41813) -- (1,14.41813);
  \fill[SteinRed] (0,14.41813) circle[radius=2pt]
                  (1,14.41813) circle[radius=2pt];
  \node[SteinRed] at (.5,16.12) {Both endpoints equal $\delta_4$};
  \node at (.746,6.5) {$B(z)=a_4$};
  \draw[frame] (.746,5.65) -- (.76663,0);
  \fill[black!85] (.76663,0) circle[radius=2pt];
\end{scope}
\node at (289,6) {$t=\theta/\alpha$};
\end{tikzpicture}%
}
\caption{The endpoint balance at $p=4$. On the left, the decreasing
function $d_0$ and the increasing function $d_1$ cross at
$a_4\approx1.46468234$, where their maximum is minimized.
On the right, the normalized angular quotient
$Q_{a_4}(\tan(\alpha t))/(p-1)^2$, $0\le t\le1$, has the same
maximum $\delta_4\approx0.01441813$ at both endpoints and vanishes
where $B=a_4$. The lemmas above prove the endpoint reduction and
minimization for every $p>2$.}
\label{fig:endpoint-balance}
\end{figure}
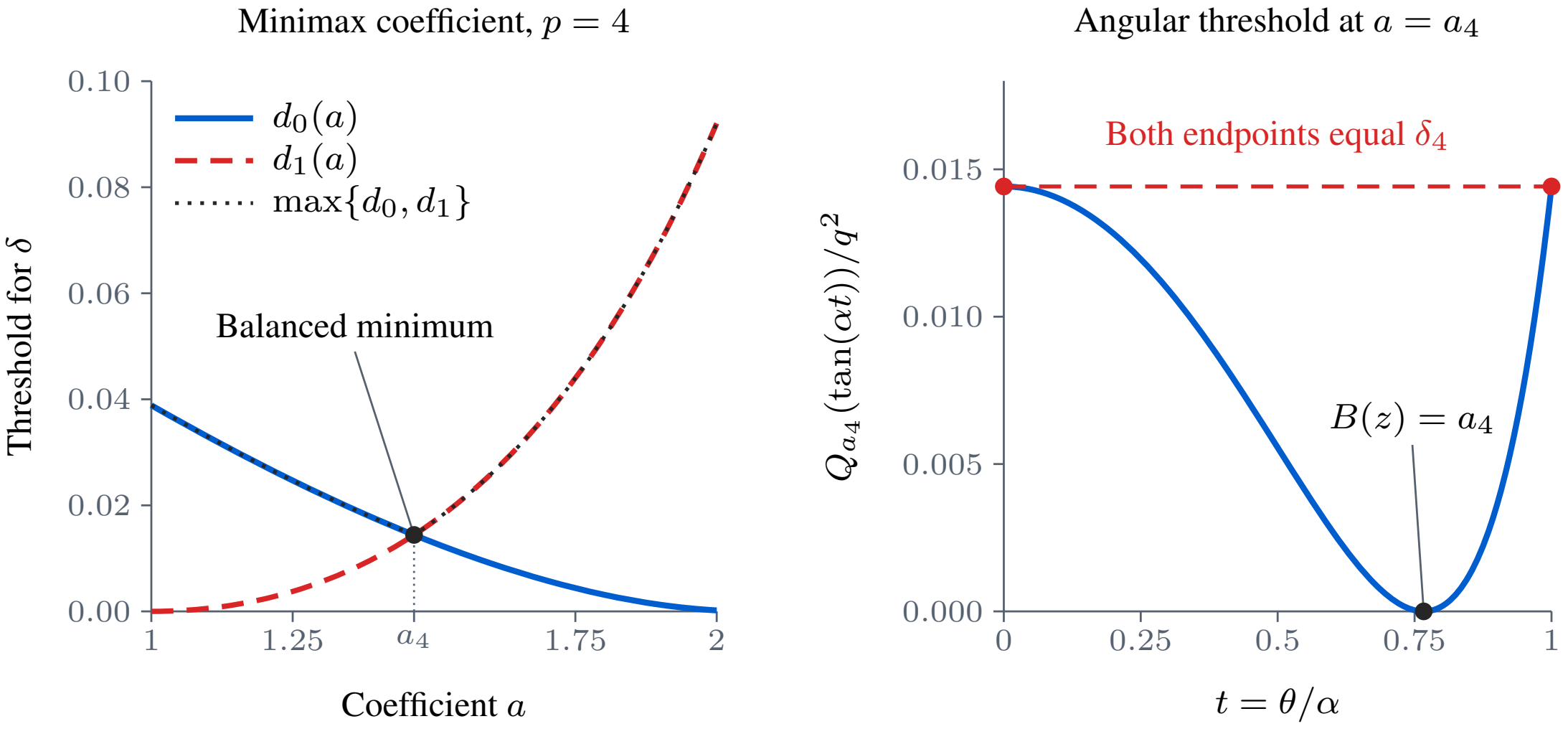

Figure~\ref{fig:endpoint-balance} displays the balancing of the two
endpoint requirements and the resulting angular bound.

For this choice of $a,\delta$, the outer determinant is nonnegative.
The remaining conditions in~\eqref{belowcrit:test} follow from
\[
 \begin{gathered}
 V+R=-\delta R<0,\qquad
 V+T=R\left(-1-\delta+\frac{B}{qG}\right)<0,\\
 T+W=r^{p-2}(2a-pB)<0.
 \end{gathered}
\]
Here $B\le G$, $q>1$, $B\ge1$, and $2a<p$.

On $0<r<\Lambda|u|$, we have
\[
 T=pr^{p-2},\qquad R=qT,\qquad
 W=2(a-p)r^{p-2}.
\]
Write $V=-bT$, where
\begin{equation}\label{analytic:inner-b}
 b=q\Lambda^p\left|\frac ur\right|^{p-2}
       \ge q\Lambda^2>q>1.
\end{equation}
Also $Q/2=(a-p)T$ and $J=0$. Substitution gives
\begin{equation}\label{analytic:inner-factor}
 \frac{D_0}{T^2}
 =q\left(1-\frac{2a}{p}\right)(b-q)-(a-1)^2.
\end{equation}
Since $2a<p$, it suffices to check $b=q\Lambda^2$.

For $p\ge3$, we have $a\le a^\circ$, so
\eqref{analytic:coefficient-upper} gives
$1-2a/p\ge1/7$. Moreover, $C_p^2-1\ge2$ and $a<p/2$.
Consequently
\[
 q^2\left(1-\frac{2a}{p}\right)(\Lambda^2-1)-(a-1)^2
 \ge\frac{2q^2}{7}-\frac{(q-1)^2}{4}>0.
\]
The last inequality follows from $8q^2>7(q-1)^2$ for $q\ge2$.

For $2<p\le3$, put $\gamma=2a/p<1$. Since $A\le p/2$ and $A>1$,
\[
 A-a\le\frac p2(1-\gamma),\qquad A-\gamma\ge1-\gamma.
\]
Consequently
\[
 \delta=\frac{(A-a)^2}{q^2A(A-\gamma)}
 \le\frac{p^2}{4q^2A}(1-\gamma)
 \le1-\gamma.
\]
The other endpoint identity gives
$(a-1)^2=q^2\delta\kappa(\kappa-\gamma)$. Since
$C_p^2=\kappa/(2-\kappa)$, it follows that
\begin{align*}
 &\left(1-\gamma\right)(\Lambda^2-1)
                    -\frac{(a-1)^2}{q^2}\\
 &\qquad=
 \frac{\kappa-1}{2-\kappa}
 \left[2(1-\gamma)+\delta\kappa(\kappa-1-\gamma)\right]>0.
\end{align*}
Indeed, if the last term in brackets is negative, then
\[
 \kappa(\gamma-\kappa+1)
 \le\kappa(2-\kappa)\le1.
\]
The bracket is therefore at least
$2(1-\gamma)-\delta\ge1-\gamma>0$.
The remaining signs are
\[
 V+R=(q-b)T<0,\qquad V+T=(1-b)T<0,
 \qquad T+W=(2a-p)r^{p-2}<0.
\]

To apply Lemma~\ref{belowcrit:integration}, note that the contact conditions
make $F$ continuously differentiable and $Z=Wv$ continuous across the
cone. In the outer region, $r\ge\Lambda|u|$ and homogeneity give
\[
 |D^2F(u,v)|+|DZ(u,v)|\le C(p,d)|(u,v)|^{p-2}
\]
where the classical derivatives exist. On the inner cone,
\[
 F(u,v)=|v|^p-\Lambda^p|u|^p,
 \qquad Z(u,v)=2(a-p)|v|^{p-2}v.
\]
The derivative of $|v|^{p-2}v$ has operator norm at most
$(p-1)|v|^{p-2}$ and extends by zero at $v=0$, proving the same bound
on the inner cone. Matching excludes an interface measure, and the
bound excludes a singular contribution at the origin, for every $p>2$.

Lemma~\ref{belowcrit:integration} and \eqref{analytic:majorization} now give
\[
 \|\,|\RR f|\,\|_p\le\Lambda_p\|f\|_p.
\]
This proves Proposition~\ref{analytic:main}.

\subsubsection{A uniform comparison with the Pichorides constant}\label{analytic:scalar-section}

We first prove the estimates on $A_p$ used to locate the crossing
of $d_0$ and $d_1$. They also allow us to bound $\delta_p$ uniformly
by testing explicit choices of $a$.

\begin{lemma}\label{analytic:amplitude-bounds}
The function $A_p$ satisfies
\begin{equation}\label{analytic:two-amplitude-bounds}
 A_p\le\frac p2\quad(2\le p\le3),
 \qquad A_p'\le\frac2\pi\quad(p\ge2).
\end{equation}
In particular, since $A_3=3/2$,
\begin{equation}\label{analytic:amplitude-line}
 A_p\le\frac32+\frac2\pi(p-3)
       \le\frac{4p-3}{6}\qquad(p\ge3).
\end{equation}
\end{lemma}

\begin{proof}
Write $k=\pi/2$ and $\theta=k/p$. For the first assertion set
$G(p)=\log(2A_p/p)$. Differentiation gives
\[
 p^2G''(p)
 =1-k\theta\sec^2\theta-4\theta\cot(2\theta)
                      +4\theta^2\csc^2(2\theta).
\]
Multiplication by $\cos^2\theta$ puts this expression in the form
\begin{equation}\label{analytic:log-convexity}
\begin{aligned}
 \cos^2\theta\,p^2G''(p)
 &=\cos^2\theta(1-\theta\cot\theta)^2\\
 &\quad+\theta\big[\sin(2\theta)
                  +\theta(1+\cos^2\theta)-k\big].
\end{aligned}
\end{equation}
For $2\le p\le3$ we have $\pi/6\le\theta\le\pi/4$.
On this interval the function
\[
 L(\theta)=\sin(2\theta)+\theta(1+\cos^2\theta)
\]
is strictly increasing, since
\[
 L'(\theta)=2\cos(2\theta)+1+\cos^2\theta
                              -\theta\sin(2\theta)>0.
\]
Indeed, $\cos(2\theta)\ge0$, $\cos^2\theta\ge1/2$ and
$\theta\sin(2\theta)\le\pi/4<1$. At the left endpoint,
\[
 L(\pi/6)-k=\frac{\sqrt3}{2}-\frac{5\pi}{24}>0.
\]
Thus \eqref{analytic:log-convexity} proves $G''>0$ on $[2,3]$.
Since $A_2=1$ and $A_3=3/2$, both endpoint values of $G$ are zero.
Convexity gives $G\le0$ between them, proving $A_p\le p/2$.

For the derivative bound, a direct calculation gives
\begin{equation}\label{analytic:derivative-identity}
 kA_p'=\cos^{p-2}\theta\,
 \big[\theta^2\csc^2\theta+k\theta-2\theta^2
                         +k\cot\theta\log\cos\theta\big].
\end{equation}
For $0<\theta\le\pi/4$, we use
\begin{equation}\label{analytic:elementary-trig}
 \log\cos\theta\le-\frac{\sin^2\theta}{2},\qquad
 \sin\theta\cos\theta\ge\theta-\frac23\theta^3,
 \qquad \theta^2\csc^2\theta\le1+\frac{\theta^2}{2}.
\end{equation}
The first follows by differentiating
$\log\cos\theta+\sin^2\theta/2$. The second follows from
$\sin(2\theta)\ge2\theta-(2\theta)^3/6$.
For the third, $\sin\theta\ge\theta(1-\theta^2/6)$ and, with
$z=\theta^2\le1$,
\[
 (1-z/6)^2(1+z/2)-1
       =\frac{z(12-10z+z^2)}{72}\ge0.
\]

Put $v=(p-2)\theta^2/2$. Applying
\eqref{analytic:elementary-trig} to the bracket in
\eqref{analytic:derivative-identity} bounds it by
\[
 1+v-\theta^2\left(\frac12-\frac{k\theta}{3}\right)
 \le1+v,
\]
because $k\theta\le\pi^2/8<3/2$. Also
$\log\cos\theta\le-\theta^2/2$, as follows from
$\tan\theta\ge\theta$. Consequently
\[
 kA_p'\le\cos^{p-2}\theta(1+v)
       \le e^{-v}(1+v)\le1.
\]
This proves the second assertion of
\eqref{analytic:two-amplitude-bounds}. Integration from $3$ and
$\pi>3$ give \eqref{analytic:amplitude-line}.
\end{proof}

A uniform bound on $\delta_p$ gives the comparison
$\Lambda_p/C_p<\sqrt{37/36}$ used in Theorem~\ref{thm:upper}.

\begin{proposition}\label{analytic:uniform-delta}
For every $p>2$, the optimized coefficient $\delta_p$ in
Proposition~\ref{analytic:main} satisfies
\begin{equation}\label{analytic:delta-cap}
 0<\delta_p<\frac1{36}.
\end{equation}
\end{proposition}

We need not solve for the minimizing coefficient $a_p$.
Any admissible choice of $a$ gives an upper bound for $\delta_p$.
To see how the two endpoints enter, write $q=p-1$, $A=A_p$,
$\kappa=\kappa_p$ and
\begin{equation}\label{analytic:scalar-thresholds}
 d_0(A,a)=\frac{p(A-a)^2}{q^2A(pA-2a)},
 \qquad
 d_1(\kappa,a)=\frac{p(a-1)^2}{q^2\kappa(p\kappa-2a)}.
\end{equation}
By Lemma~\ref{analytic:optimal-coefficient}, any
$1\le a\le A$ with $a<p/2$ gives
\begin{equation}\label{analytic:trial-coefficient}
 \delta_p\le\max\{d_0(A,a),d_1(\kappa,a)\}.
\end{equation}
The endpoint choices $a=1$ and $a=A$ are interpreted by continuity.

For $2<p\le3$ the coefficient $a^\circ$ introduced in
\eqref{analytic:balanced-coefficient} reduces the comparison
to the first endpoint. We keep the dependence on $p$, since
the rate at which $\delta_p$ tends to zero will be important
near two.

\begin{lemma}[The estimate near two]\label{bounds:near}
For $2<p\le3$ we have
\begin{equation}\label{analytic:low-p-cap}
 \delta_p\le\frac{p-2}{4(p-1)^2(p+1)}<\frac1{60}.
\end{equation}
\end{lemma}

\begin{proof}
The function
$\kappa(p)=1+\cos(\pi/p)$ is concave for $p\ge2$, since
\[
 \kappa''(p)
 =-\frac{2\pi}{p^3}\sin\frac\pi p
   -\frac{\pi^2}{p^4}\cos\frac\pi p<0.
\]
Its values at $2$ and $3$ are $1$ and $3/2$, respectively. Hence
Lemma~\ref{analytic:amplitude-bounds} gives
\[
 1<A\le\frac p2\le\kappa.
\]
Use $a^\circ$ from~\eqref{analytic:balanced-coefficient}, so
$1<a^\circ<A\le p/2$ and $d_0(A,a^\circ)\ge d_1(\kappa,a^\circ)$.
Put $z=(A-1)/(\kappa+1)$. Since $a^\circ/A=1/(1+z)$,
\eqref{analytic:trial-coefficient} gives
\[
 \delta_p\le d_0(A,a^\circ)
 =\frac{pz^2}{q^2(1+z)(pz+p-2)},
 \qquad
 0<z\le\frac{p-2}{p+2}.
\]
The last rational function is increasing in $z$. Indeed,
\[
 \frac{\mathrm d}{\mathrm dz}
 \frac{z^2}{(1+z)(pz+p-2)}
 =\frac{2z((p-1)z+p-2)}{(1+z)^2(pz+p-2)^2}>0.
\]
Putting $z=(p-2)/(p+2)$ in the upper bound gives the
first inequality in~\eqref{analytic:low-p-cap}.
For the strict inequality, put $q=p-1$ and note that
\[
 q^3+2q^2-15q+15
 =\left(q-\frac53\right)^2\left(q+\frac{16}3\right)
   +\frac5{27}>0.
\]
\end{proof}

For $p\ge3$ we have $A\ge\kappa$, and the comparison of the
two thresholds at $a^\circ$ is reversed. We replace $A$ and
$\kappa$ by simpler expressions, taking an upper bound for $A$
and a lower bound for $\kappa$. The directions of these two
inequalities are explained in the next lemma.

By~\eqref{analytic:amplitude-line} and the chord bound
$\cos x\ge1-3x/(2\pi)$ on $[0,\pi/3]$ we have, for $p\ge3$,
\begin{equation}\label{analytic:scalar-envelopes}
 A\le B:=\frac{4p-3}{6},\qquad
 \kappa\ge K:=2-\frac3{2p}.
\end{equation}
We use the simple trial coefficient
\begin{equation}\label{analytic:high-p-trial}
 \widehat a=\frac{5(p-1)}{2(p+1)}.
\end{equation}
It agrees with $a^\circ=5/4$ at $p=3$ and stays bounded
as $p$ increases. Since the trial coefficient cannot exceed
$A$, we use $\min\{A,\widehat a\}$.

\begin{lemma}[Reduction to two rational functions]\label{bounds:trial}
For $p\ge3$ we have $\widehat a/p\le5/12$ and
\begin{equation}\label{analytic:surrogate-comparison}
 \delta_p\le\max\{d_0(B,\widehat a),d_1(K,\widehat a)\}.
\end{equation}
\end{lemma}

\begin{proof}
The required parameter comparisons are
\begin{align*}
 \widehat a-1&=\frac{3p-7}{2(p+1)}>0,&
 \frac p2-\widehat a&=\frac{(p-2)^2+1}{2(p+1)}>0,\\
 B-\widehat a&=\frac{(2p-3)(p-2)}{3(p+1)}>0,&
 \frac5{12}-\frac{\widehat a}{p}
 &=\frac{5(p-2)(p-3)}{12p(p+1)}\ge0.
\end{align*}
In particular, $1<\widehat a<\min\{B,p/2\}$.
For fixed $a$, the first threshold increases with $A$ for
$A\ge a$, and the second decreases with $\kappa$. Indeed,
\begin{align*}
 \partial_A d_0(A,a)
 &=\frac{2ap(A-a)(qA-a)}{A^2q^2(pA-2a)^2}\ge0,\\
 \partial_\kappa d_1(\kappa,a)
 &=-\frac{2p(p\kappa-a)(a-1)^2}
 {\kappa^2q^2(p\kappa-2a)^2}\le0.
\end{align*}
Also $d_1$ increases with $a$, as proved in
Lemma~\ref{analytic:optimal-coefficient}.

If $\widehat a\le A$, take $a=\widehat a$ in
\eqref{analytic:trial-coefficient} and use these two monotonicities.
If $A<\widehat a$, take $a=A$. In this case $d_0(A,A)=0$ and
\[
 d_1(\kappa,A)\le d_1(\kappa,\widehat a)
                \le d_1(K,\widehat a).
\]
In either case we obtain~\eqref{analytic:surrogate-comparison}.
\end{proof}

It remains to bound the two rational functions in
\eqref{analytic:surrogate-comparison}. Taking square roots
first allows us to use the same estimate for both denominators.

\begin{lemma}[The two endpoint estimates]\label{bounds:far}
For $p\ge3$ we have
\[
 \sqrt{d_0(B,\widehat a)}<\frac16,\qquad
 \sqrt{d_1(K,\widehat a)}<\frac16 .
\]
\end{lemma}

\begin{proof}
Since $B,K\ge3/2$ and $\widehat a/p\le5/12$, we have
\begin{equation}\label{analytic:square-root-chord}
 \sqrt{1-\frac{2\widehat a}{pB}}\ge\frac23,
 \qquad
 \sqrt{1-\frac{2\widehat a}{pK}}\ge\frac23.
\end{equation}
Taking square roots of the two thresholds therefore gives
\begin{align}
 \sqrt{d_0(B,\widehat a)}
 &\le\frac{3(B-\widehat a)}{2qB}
 =\frac{3(2p-3)(p-2)}{q(p+1)(4p-3)}=:R_0(p),
 \label{analytic:surrogate-zero}\\
 \sqrt{d_1(K,\widehat a)}
 &\le\frac{3(\widehat a-1)}{2qK}
 =\frac{3p(3p-7)}{2q(p+1)(4p-3)}=:R_1(p).
 \label{analytic:surrogate-one}
\end{align}
Thus we only need $R_0,R_1<1/6$.

Put $h=p-3\ge0$ and $\mathcal D=q(p+1)(4p-3)>0$. Subtraction gives
\begin{align}
 \frac16-R_0(p)&=\frac{4h^3-3h^2-4h+18}{6\mathcal D},
 \label{analytic:scalar-positive-zero}\\
 \frac16-R_1(p)&=\frac{4h^3+6h^2-13h+18}{6\mathcal D}.
 \label{analytic:scalar-positive-one}
\end{align}
The following decompositions show that both numerators are positive.
\begin{align*}
 4h^3-3h^2-4h+18
 &=4h\left(h-\frac12\right)^2
   +\left(h-\frac52\right)^2+\frac{47}{4}>0,\\
 4h^3+6h^2-13h+18
 &=4h^3+6\left(h-\frac{13}{12}\right)^2+\frac{263}{24}>0.
\end{align*}
\end{proof}

\begin{proof}[Proof of Proposition~\ref{analytic:uniform-delta}]
Positivity of $\delta_p$ follows from
Lemma~\ref{analytic:optimal-coefficient}. For $2<p\le3$,
Lemma~\ref{bounds:near} gives $\delta_p<1/60$. For $p\ge3$,
Lemmas~\ref{bounds:trial} and~\ref{bounds:far} give
$\delta_p<(1/6)^2=1/36$.
\end{proof}

\begin{remark}
The estimate~\eqref{analytic:square-root-chord} replaces both
square roots by the common lower bound $2/3$. Keeping their
dependence on $p$ allows a closer comparison of the thresholds
in~\eqref{analytic:trial-coefficient} without changing the majorant.
\end{remark}

\subsubsection{Endpoint and linear estimates}\label{analytic:endpoints}\label{analytic:linear}

The trial coefficient $a=1$ in
\eqref{analytic:trial-coefficient} gives
\[
 \delta_p\le
 \frac{(1-A_p^{-1})^2}
 {(p-1)^2(1-2/(pA_p))}
 \le\frac1{(p-1)^2}.
\]
For the last inequality, use
$(1-A_p^{-1})^2\le1-2/(pA_p)$, which follows from
$A_p^{-1}\le1<2-2/p$. Consequently,
\begin{equation}\label{analytic:delta-decay}
 \Lambda_p-C_p\le\frac{C_p}{2(p-1)^2}.
\end{equation}
Since $C_p=2p/\pi+O(p^{-1})$ as $p\to\infty$, we obtain
\[
 \limsup_{p\to\infty}p\big(\vsup(p)-C_p\big)\le\frac1\pi.
\]
At the other endpoint, $A_2=1$ and differentiability of $A_p$ imply
$(1-A_p^{-1})^2=O((p-2)^2)$. Since
$1-2/(pA_p)\ge1-2/p$, the same trial estimate gives
$\delta_p=O(p-2)$ and hence $\Lambda_p\to1$ as $p\downarrow2$.

At $p=3$, we have $A_3=\kappa_3=3/2$. The two endpoint requirements
are equal precisely when $3/2-a_3=a_3-1$, so
\[
 a_3=\frac54,\qquad \delta_3=\frac1{64}.
\]
Thus
\begin{equation}\label{analytic:examples}
 S_d(3)\le\frac{\sqrt{195}}8
       =\sqrt{\frac{65}{64}}\,C_3.
\end{equation}

Combining $\delta_p<1/36$ with its decay as $p\to\infty$ gives
the two strict linear estimates in Theorem~\ref{thm:upper}.

\begin{corollary}\label{analytic:linear-bounds}
For every $p>2$,
\[
 \vsup(p)<\min\left\{p-1,\frac{2p}{\pi}\right\}.
\]
The coefficient $2/\pi$ is best possible in a bound $S_d(p)\le Lp$
valid for all $p\ge2$, even when $d$ is fixed.
\end{corollary}

\begin{proof}
The uniform estimate and the trial coefficient $a=1$ give
\[
 \delta_p\le\min\left\{\frac1{36},\frac1{(p-1)^2}\right\}.
\]
The function $p^2/36$ increases, while $p^2/(p-1)^2$ decreases.
They agree at $p=7$. Hence
\begin{equation}\label{analytic:linear-cap}
 p^2\delta_p\le M:=\frac{49}{36}<\frac32<\frac{\pi^2}{6}.
\end{equation}
For $0<t\le\pi/4$, differentiating
$(1-t^2/3)\sin t-t\cos t$ gives
$(t/3)(\sin t-t\cos t)\ge0$. Since its value at zero is zero,
\[
 t\cot t\le1-\frac{t^2}{3}.
\]
Apply this with $t=\pi/(2p)$ and use
$\sqrt{1+\delta_p}\le1+\delta_p/2$. It follows that
\[
 \vsup(p)\le\Lambda_p\le\frac{2p}{\pi}
 \left(1-\frac{\pi^2}{12p^2}\right)
 \left(1+\frac{M}{2p^2}\right)<\frac{2p}{\pi},
\]
where the last inequality follows from $M<\pi^2/6$.
Since $S_d(p)\ge C_p$ and $C_p/p\to2/\pi$, no smaller
linear coefficient can work.

For $p\ge3$, the preceding estimate gives $\vsup(p)<p-1$ because
$2p/\pi<p-1$. For $2<p\le3$, put $\varepsilon=p-2\in(0,1]$.
The function $C_p=\cot(\pi/(2p))$ is concave on $[2,\infty)$. Indeed, with $t=\pi/(2p)$,
\[
 C_p''=\frac{\pi}{p^3}\csc^2t\,(t\cot t-1)<0.
\]
Since $C_2=1$ and the right derivative at $2$ is $\pi/4$, we have
$C_p\le1+\pi\varepsilon/4$. Equation~\eqref{analytic:low-p-cap}
gives $\delta_p\le\varepsilon/12$. Therefore
\begin{align*}
 \vsup(p)&\le\Lambda_p
 \le\left(1+\frac\pi4\varepsilon\right)
      \left(1+\frac{\varepsilon}{24}\right)\\
 &\le1+\left(\frac{25\pi}{96}+\frac1{24}\right)\varepsilon
 <1+\varepsilon=p-1.
\end{align*}
Here $25\pi/96+1/24<1$, for instance by $\pi<22/7$.
\end{proof}

\subsection{A quadratic majorant near \texorpdfstring{$p=16/5$}{p = 16/5}}
\label{analytic:quadratic-example}

Can we improve $\Lambda_p$ by varying both the majorant and
the coefficient in the divergence term? We give one example.
The majorant comes from the tangent line to a power function,
and a quadratic coefficient suffices.

\begin{proposition}\label{analytic:quadratic-result}
For $p$ in an open interval containing $16/5$ we have
\[
 \vsup(p)\le\sqrt{\frac{1761}{500}}
 <\sqrt{\frac{129}{128}}\,C_p<\Lambda_p .
\]
\end{proposition}

\begin{proof}
We first take $p=16/5$, $q=p-1$, $c=1761/500$ and $X=cu^2/r^2$.
Set
\[
 F=r^p\begin{cases}
 (p/2)(1-X),& X\le1,\\
 1-X^{p/2},& X\ge1,
 \end{cases}
 \qquad\begin{aligned} W&=-2T+2a(X)r^{p-2},\\
 a(X)&=\frac75+\frac4{25}(1-X)_+^2 .\end{aligned}
\]
At $r=0$ put $F(u,0)=-c^{p/2}|u|^p$ and $W(u,0)=0$.
The tangent line to $X^{p/2}$ at one gives first-order contact and
$F\ge r^p-c^{p/2}|u|^p$. With $P=pr^{p-2}$ write
$H=R/P$, $B=T/P$ and $E=-V/P$. Since $rX_r=-2X$ and
$rX_u=2cu/r$, we get
\[
 \frac{Q}{2P}=-H-B+a-\frac{2X}{p}a',\qquad
 \frac{J}{2P}=\frac{2cu}{pr}a'.
\]
Thus the variable-coefficient version of~\eqref{analytic:det-expanded} is
\[
 \frac{D_0}{P^2}=(E-H)\left(H-\frac{2aq}{p}+\frac{4Xa'}p\right)
    -\left(B-a+\frac{2Xa'}p\right)^2-\frac{4cX}{p^2}(a')^2.
\]
For $X<1$ we have $E=c$, $H=[pq-(p-2)(p-3)X]/2$ and
$B=[p-(p-2)X]/2$. Thus $E>H\ge B\ge1$. Clearing denominators gives
\begin{align*}
 10^5D_0/P^2
 &= (60X+1)(36X^2-16X+275)\\
 &\quad-160(X^2-12X+1)^2-14088X(1-X)^2\\
 &=115+6236X+3892X^2-8088X^3-160X^4\\
 &\ge115+1880X^2>0 .
\end{align*}
For $X>1$ we have $H=q$, $B=1$, $E=qcX^{(p-2)/2}$ and $a=7/5$.
Hence $D_0/P^2\ge q^2(c-1)(1-2a/p)-(1-a)^2>0$. On both branches
$T+W=P(2a/p-B)<0$ since $a\le39/25<p/2$. The first derivatives of $F$
and the flux $Wv$ match at $X=1$. Also $D^2F,D(Wv)$ are locally
bounded. Lemma~\ref{belowcrit:integration} yields $\vsup(16/5)^2\le c$.

To compare with the bound in the remark following
Theorem~\ref{thm:dyadic} and with Proposition~\ref{analytic:main},
note that successive squaring gives
\[
 14/9<\kappa=2\cos^2(5\pi/32)
 =1+\tfrac12\sqrt{2-\sqrt{2-\sqrt2}}<39/25.
\]
Thus $C_p^2=\kappa/(2-\kappa)>7/2$ and
$A_p=C_p(\kappa/2)^{3/5}>(28/15)(31/40)^{3/5}>8/5$.
At $b=13/10$ the thresholds in~\eqref{analytic:endpoint-thresholds} satisfy
$d_0(b)>25/1694$ and $d_1(b)>7500/470327$ by substituting
$8/5$ and $39/25$, respectively. By their opposite monotonicities,
$\delta_p\ge\min\{d_0(b),d_1(b)\}>1/70$. Hence
\[
 \vsup(16/5)^2\le\frac{1761}{500}<\frac72\cdot\frac{129}{128}
 <\frac{129}{128}C_p^2<\Lambda_p^2 .
\]
Keep $c$ and $a(X)$ fixed as $p$ varies. The strict signs on the
first branch persist by compactness of $0\le X\le1$, using the
one-sided values at contact. On the other branch the determinant
divided by $P^2$ is increasing in $X$, so it suffices to use its
value at $X=1$. Continuity of $C_p$ and $\Lambda_p$ completes
the proof.
\end{proof}

\section{Cotlar's construction for the Riesz vector}
\label{ch:cotlar}\label{sec:cotlar}

The proof of Theorem~\ref{thm:dyadic} is motivated throughout by
Cotlar's construction for the Hilbert transform. Recall from
Section~\ref{prelimx:cotlar} that squaring $Hf+if$ gives the two
expressions $(Hf)^2-f^2$ and $2fHf$ as its real and imaginary parts.
Cotlar's identity relates these expressions and allows us to double
the exponent at each step. In particular, for $p\ge4$,
\[
 \norm{(Hf)^2-f^2}_{p/2}
 \le 2C_{p/2}C_p\|f\|_p^2=(C_p^2-1)\|f\|_p^2.
\]
In odd dimensions the Cotlar martingale representation also gives
the sharp bounds for the individual Riesz transforms at powers of
two and their conjugate exponents
\cite[Theorem~4.19, (4.30) and Remarks~4.21--4.22]{Cot}.

For the full vector we ask how much of this cancellation survives
when $Hf$ is replaced by $|\RR f|$. The harmonic branch
in~\eqref{analytic:F} suggests where to use Cotlar's squaring
operation. Indeed,
\[
 \Re(r+i\xi)^{2p}=\Re\big((r^2-\xi^2)+2ir\xi\big)^p.
\]
The two entries on the right are precisely the quadratic expressions
in the scalar construction. We shall use this identity to pass from
one sector to the next, starting with $\Re(r+i\xi)^2=r^2-\xi^2$.
The induction controls the radial derivatives of the majorant.
This is the step that permits a sharper estimate in every dimension.

\subsection{The quadratic inequalities}\label{sq:comparison}

We begin with a version valid for all real $p\ge8$. We use $\sigma_p$
for the stretch in this estimate and reserve $c_p$ for the smaller
dyadic stretch in Theorem~\ref{thm:dyadic}.

\begin{proposition}\label{thm:cotlar}
Let $p\ge8$, $q=p-1$ and
\begin{equation}\label{sq:stretch}
 \sigma_p=\sqrt{1+q^{-2}}.
\end{equation}
For $d\ge2$ and real-valued $f\in L^p(\R^d)$,
\begin{equation}\label{intro:cotlar}
 \norm{\sigma_p^{-2}|\RR f|^2-f^2}_{p/2}
 \le (C_p^2-1)\|f\|_p^2 .
\end{equation}
\end{proposition}

For $d\ge2$ we prove the stronger positive-part inequality
\begin{equation}\label{sq:shift}
 \norm{\big(c^{-2}|\RR f|^2-2f^2\big)_+}_{p/2}
 \le (C_p^2-2)\|f\|_p^2
\end{equation}
with $c=\sigma_p$ for $p\ge8$ and $c=c_p$ for $p=2^j$, $j\ge2$.
Indeed, for $a,b\ge0$,
\[
 |a-b|\le(a-2b)_++b,\qquad a\le(a-2b)_++2b .
\]
Thus~\eqref{sq:shift} and the triangle inequality give both
quadratic estimates~\eqref{intro:cotlar} and~\eqref{intro:dyadic},
as well as
\begin{equation}\label{sq:uniform}
 \vsup(p)\le\sigma_p C_p\quad(p\ge8),\qquad
 \vsup(p)\le c_p C_p\quad(p=2^j,\ j\ge2).
\end{equation}
The first norm bound already follows from
Section~\ref{analytic:endpoints}. The second improves on $\Lambda_p$.
The cancellation in the quadratic estimates is significant.
The triangle inequality applied directly to either norm bound would
give $C_p^2+1$ in place of $C_p^2-1$.

\subsection{Squaring and the geometry of the sector}\label{dy:geometry}

Let $p=2^j$, $j\ge1$, and put $H_p(x)=\Re(1+i\sqrt{x})^p$. Squaring gives
\begin{equation}\label{dy:square}
 H_2(x)=1-x,\qquad
 H_{2p}(x)=(1-x)^p H_p\left(\frac{4x}{(1-x)^2}\right),
\end{equation}
where the right-hand side is continued as a polynomial at $x=1$.
Every positive zero $\lambda$ of $H_p$ gives two distinct positive
reciprocal zeros of $H_{2p}$, the solutions of
$4x=\lambda(1-x)^2$. These account for its degree. Induction from
$p=2$ shows that all the zeros are simple and positive.

The smallest zero is $x_p=\tan^2(\pi/(2p))$. Passing to the smaller
of the two new roots gives
\[
 x_{2p}^{-1/2}=x_p^{-1/2}+\sqrt{1+x_p^{-1}},\qquad
 x_p^{-1/2}=C_p .
\]
This is exactly the recursion obtained in
Section~\ref{prelimx:cotlar}. For the vector we also make use of
the other zeros.

As in Section~\ref{sec:analytic}, write
\[
 q=p-1,\quad \alpha=\frac{\pi}{2p},\quad
 A=A_p=\frac{\cos^{p-1}\alpha}{\sin\alpha},\quad
 \kappa=\kappa_p=2\cos^2\alpha .
\]
It is convenient here to use $x=z^2$ as the angular variable.
Write $\mathcal B(x)=B(\sqrt{x})$ and $\mathcal G(x)=G(\sqrt{x})$
for the functions whose endpoint values are given in~\eqref{analytic:angular-endpoints}. Thus
\[
 \mathcal B(x)=A\Re(1+i\sqrt{x})^{p-1},\qquad
 \mathcal G(x)=A\Re(1+i\sqrt{x})^{p-2}.
\]
These formulas also apply to real $p\ge8$ in
Proposition~\ref{thm:cotlar}. As $x$ increases from $0$ to $x_p$, the point
$(\mathcal B,\mathcal G)$ moves from $(A,A)$ to $(1,\kappa)$.

\begin{lemma}\label{dy:chord}
For $p=2^j\ge4$ the function $t=(\mathcal B-1)/(A-1)$ decreases
from $1$ to $0$ on $[0,x_p]$. With primes denoting derivatives
in $x$, we have
\begin{align}
 \mathcal G&\ge(1-t)\kappa+tA,\label{dy:arc}\\
 0\le -xt'&\le1-t,\qquad
 -t'\le -t'(0)=\frac{q(q-1)A}{2(A-1)} .\label{dy:slope}
\end{align}
For $p=4$, $t$ is affine.
\end{lemma}

\begin{proof}
Differentiating the homogeneous harmonic polynomial in the radial
variable gives
\[
 \mathcal B=A\left(H_p-\frac{2x}{p}H_p'\right),\qquad
 \mathcal G=\mathcal B-\frac{2x}{q}\mathcal B'.
\]
Put $N=p/2$. The derivative of $y^N H_p(1/y)$ is
$Ny^{N-1}\mathcal B(1/y)/A$. By Rolle's theorem the zeros of
$\mathcal B$ interlace those of $H_p$. In particular all lie to the
right of $x_p$. Factoring $\mathcal B$ now gives $\mathcal B'<0$
and $\mathcal B''\ge0$ on $[0,x_p]$. Convexity and
$\mathcal B'(0)=-q(q-1)A/2$ prove~\eqref{dy:slope}.

Let $\lambda_i$ denote the zeros of $\mathcal B'$. These too lie
to the right of $x_p$. Hence
\[
 \frac{\dd\mathcal G}{\dd\mathcal B}
 =1-\frac2q\left(1+x\frac{\mathcal B''}{\mathcal B'}\right)
 =1-\frac2q+\frac2q\sum_i\frac{x}{\lambda_i-x}
\]
is nondecreasing in $x$. Since $\mathcal B$ decreases, $\mathcal G$
is concave as a function of $\mathcal B$ and lies above the chord
joining the two endpoints. This proves~\eqref{dy:arc}. At $p=4$,
$H_4(x)=1-6x+x^2$ and $\mathcal B(x)=A(1-3x)$.
\end{proof}

\subsection{The constant at powers of two}\label{dy:constant}

In Proposition~\ref{analytic:main} a single coefficient $a_p$ balances
the determinant conditions at the two ends of the sector. We now allow
the coefficient to vary. The chord in Lemma~\ref{dy:chord} will enable
us to control the cost of this variation.

For $s\ge0$ put
\begin{align}
 n(s)&=As\left(\sqrt{1-\frac2p+\frac{s^2}{p^2}}+\frac{s}{p}\right),
 \nonumber\\
 m(s)&=\kappa s\left(\sqrt{1-\frac{2}{p\kappa}+\frac{s^2}{p^2}}
                            -\frac{s}{p}\right).\label{dy:lengths}
\end{align}
Both functions are strictly increasing from zero, as we see by
rationalizing the expression for $m$. Since $n(1)=A$, there is
a unique $s_p\in(0,1)$ such that
\begin{equation}\label{dy:balance}
 n(s_p)+\frac{41}{20}m(s_p)=A-1.
\end{equation}
The constant of Theorem~\ref{thm:dyadic} is
\begin{equation}\label{dy:stretch}
 c_p=\sqrt{1+\frac{s_p^2}{q^2}}.
\end{equation}

Put $s=s_p$, $m=m(s)$ and $n=n(s)$. We interpolate between
$1+m$ at $t=0$ and $A-n$ at $t=1$ by taking
\begin{equation}\label{dy:angular}
 a(x)=1+m+b\,\frac{t^2(3-t)}2,\qquad b=\lambda m,\qquad \lambda=\frac{21}{20}.
\end{equation}
The balance in~\eqref{dy:balance} gives the prescribed endpoint
values. The cubic makes $a'$ vanish at $t=0$ and allows us to
control the terms involving $a'$ between the endpoints.
We derive~\eqref{dy:lengths} from the dimension-free determinant
$D_0$ in Section~\ref{dy:determinant}.

\smallskip
\noindent\emph{Comparison with the bounds above two.}
At $s=q\sqrt{\delta_p}$, the coefficient $a_p$ of
Proposition~\ref{analytic:main} gives equality in both endpoint
conditions of~\eqref{analytic:endpoint-thresholds}. Solving them
gives $n(s)=A-a_p$ and $m(s)=a_p-1$. Thus $n(s)+m(s)=A-1$,
which implies $s_p<q\sqrt{\delta_p}$ and $c_p C_p<\Lambda_p$.

For $p=4$, we have $A=1+3\sqrt2/4$ and $\kappa=1+\sqrt2/2$.
Substitution in~\eqref{dy:lengths} and~\eqref{dy:balance} gives
$0.24<s_4<0.246$. For $p=8$, we have $4.47<A<4.5$ and
$\kappa>1.91$. Thus $n(1/2)>2.08$ and $m(1/2)>0.83$, so $s_8<1/2$.
For $p\ge16$, $s_p<1$ suffices. Comparing $s_p/(p-1)$ in these
three cases gives $c_p\le c_4<\sqrt{145/144}$.

\subsection{A common majorant for the two estimates}
\label{sq:positive-part}\label{sq:majorant}

We return to the two cases in~\eqref{sq:shift}. Put $r=|v|$,
$\xi=cu$, $x=\xi^2/r^2$ when $r>0$, and
\[
 \mu=p/2,\qquad \omega=C_p^2-2,\qquad K=(C_p^2/\omega)^{\mu-1}.
\]
The obstacle for the positive-part inequality is
\begin{equation}\label{sq:inner}
 \Phi=K\left((r^2-2\xi^2)_+^\mu-\omega^\mu|\xi|^p\right).
\end{equation}
Use the notation $V,R,T,M,Q,J$ of Section~\ref{belowcrit:section}.
On the outer cone $r\ge C_p|\xi|$ take
\begin{equation}\label{sq:harmonic}
 F=A\Re(r+i\xi)^p,\qquad W=-2T+2r^{p-2}a(x).
\end{equation}
For $c=\sigma_p$ take $a(x)=2$. For $c=c_p$ use~\eqref{dy:angular}.
The outer power is defined as in Section~\ref{analytic:amplitude-contact}.

On the inner cone $r\le C_p|\xi|$ take
\begin{equation}\label{sq:matching}
 F=\Phi,\qquad W=-2(1-\rho)T,\qquad \rho=\frac{a(x_p)}p,
 \quad x_p=C_p^{-2}.
\end{equation}
At $r=0$ put $T=W=0$. Both branches of $F$ vanish at contact,
and the normalization $K$ gives $F_r=pr^{p-1}$ on both sides.
Homogeneity then gives equality of the $u$ derivatives. Since
$T=pr^{p-2}$ at contact, the two formulas for $W$ also agree.

To check $F\ge\Phi$ on the outer cone for $p\ge8$, write
$\theta=\arctan(|\xi|/r)$ and $z=\tan\theta$. Then
\[
 \frac{F_r}{pr^{p-1}}=A\frac{\cos(q\theta)}{\cos^q\theta},
 \qquad
 \frac{\Phi_r}{pr^{p-1}}=K(1-2z^2)^{\mu-1}.
\]
The ratio of these derivatives is one at $\theta=\alpha$. Its
logarithmic derivative is
\[
 -q\tan(q\theta)+z+\frac{3(p-2)z}{1-2z^2}
 \le -(q-1)(q-5)z\le0 ,
\]
since $z\le\tan(\pi/16)<1/2$ and $\tan(q\theta)\ge q\tan\theta$.
Thus $F_r\ge\Phi_r$, and integration in $r$ from the common zero
proves the assertion. At $p=4$, direct expansion gives
\[
 F-\Phi=(A-K)(r^2-C_4^2\xi^2)^2\ge0
\]
on the outer cone, since $K<2<A$.

\subsection{The determinant on the outer cone}\label{dy:determinant}
\label{sq:outer}

For both choices of the stretch,
\[
 R=pqr^{p-2}\mathcal G,\qquad T=pr^{p-2}\mathcal B,\qquad
 V=-c^2R .
\]
Since $\mathcal B>0$ and
$\mathcal G-\mathcal B=-2x\mathcal B'/q\ge0$,
we have $V+R<0$ and $V+T<0$.
In both cases we shall verify the dimension-free conditions
$T+W\le0$ and $D_0\ge0$ in~\eqref{belowcrit:test}.

\medskip
\noindent\emph{The estimate at powers of two.}
Let $c=c_p$, $s=s_p$ and use~\eqref{dy:angular}.
The line $a_*=1+m+bt$ joins the two endpoint values of the
coefficient. With $g=1-t/2$, our cubic satisfies
\begin{equation}\label{dy:cubic}
 a_*-a=b\,t(1-t)g,\qquad a'=3btg\,t'.
\end{equation}
Put
\[
 h=a-\frac{2x}{p}a',\qquad L=a-\frac{2x}{q}a'.
\]
Since $V-Q/2=V+R+T-pr^{p-2}h$ and
$J^2/4=4c^2xr^{2p-4}(a')^2$, the determinant in~\eqref{belowcrit:det}
takes the form
\begin{equation}\label{dy:outer-test}
 \frac{D_0}{p^2r^{2p-4}}
 =s^2\mathcal G\left(\mathcal G-\frac{2L}{p}\right)
  -(\mathcal B-h)^2-\frac{4c^2x}{p^2}(a')^2 .
\end{equation}
At $t=0$ we have $a'=0$, and at $t=1$ we have $x=0$. Equality at
the two ends gives precisely
\[
 m^2=s^2\kappa\big(\kappa-2(1+m)/p\big),\quad
 n^2=s^2A\big(A-2(A-n)/p\big),
\]
whose positive roots are given by~\eqref{dy:lengths}. Since $a_*$
is affine in $t$, both $\mathcal G$ and $\mathcal G-2a_*/p$ lie
above the chords joining their positive endpoint values
by~\eqref{dy:arc}. Concavity of the geometric mean gives
\[
 s\sqrt{\mathcal G(\mathcal G-2a_*/p)}\ge m(1-t)+nt.
\]
Since $\mathcal B-a_*=nt-m(1-t)$, squaring and subtracting gives
\begin{equation}\label{dy:mean}
 s^2\mathcal G(\mathcal G-2a_*/p)-(\mathcal B-a_*)^2\ge4mn\,t(1-t).
\end{equation}
We use this difference to control the errors introduced by varying $a$.

Write $N=n/m$. We first record two elementary bounds. For $p\ge8$,
$m<\kappa s<2$, so $1+m<3\le3p/8$.
Furthermore,
\[
 N\ge \frac A\kappa\sqrt{\frac{1-2/p}{1-2/(p\kappa)}}
 \ge \frac A\kappa\sqrt{\frac{p-2}{p-1}}>2 .
\]
Indeed, Bernoulli's inequality gives
$A/\kappa\ge p/\pi-(p-3)\pi/(8p)>9/4$ for $p\ge8$.
The middle expression increases with $p$ and exceeds $9/4$ at $8$,
as follows from $\pi<22/7$.
For $p=4$, the bounds $0.24<s<0.246$ and~\eqref{dy:lengths}
give $m>5s/4$ and $N>7/6$. Indeed, $n(s)/m(s)$ increases with
$s$ and exceeds $1.18$ at $s=0.24$.
In particular $m<(A-1)/(41/20+7/6)<1/2$. Thus $1+m\le3p/8$
in every case. It follows that $2a\le 2a_*\le p\mathcal B$, since the
last inequality is affine in $t$ and holds at the endpoints.
This proves $T+W\le0$.

\smallskip
\noindent\emph{The case $p\ge8$.}
By~\eqref{dy:slope} and~\eqref{dy:cubic}, for $\ell\in\{p,q\}$,
\[
 a_*-\left(a-\frac{2x}{\ell}a'\right)
 =btg\left(1-t+\frac6\ell xt'\right)\in[0,bt(1-t)g].
\]
Thus $L\le a_*$. For $e=a_*-h$ we have $e\le2m(1-t)$ and hence
\[
 (\mathcal B-h)^2-(\mathcal B-a_*)^2
 =e\big(2nt-2m(1-t)+e\big)
 \le nb\,t(1-t),
\]
since $2tg\le1$. Also $x(t')^2\le(1-t)(-t'(0))$. It follows that
\[
 \frac{4c^2x}{p^2}(a')^2
 \le18b^2\frac{c^2q(q-1)A}{p^2(A-1)}\,t^2g^2(1-t)
 \le\frac{16}{3}b^2t(1-t).
\]
Here $c^2q\le p$ and $A\ge 2p/\pi-\pi/4>p/2$ by Bernoulli's
inequality. Hence $c^2q(q-1)A\le p^2(A-1)$, and
$\max_{[0,1]}tg^2=8/27$.
By~\eqref{dy:mean}, it suffices that $(4-\lambda)N\ge16\lambda^2/3$.
This holds since $N>2$ and $2(4-\lambda)-16\lambda^2/3=1/50$.

\begin{samepage}
\smallskip
\noindent\emph{The case $p=4$.}
Now $t=1-C_4^2x$ and $\mathcal G=A(1-x)\le A$.
With $w=bt(1-t)g$, we have $h=a_*+w/2$ and $L=a_*+w$.
We substitute in~\eqref{dy:outer-test} and apply~\eqref{dy:mean}.
Using $\mathcal G\le A$ in the term $-s^2\mathcal G w/2$ gives,
for $0<t<1$,
\begin{align*}
 \frac{D_0}{p^2r^{2p-4}m^2t(1-t)}
 &\ge 4N+\lambda g\big((N+1)t-1\big)-\frac{\lambda s^2 A}{2m}g\\
 &\hspace{12mm}-\frac{\lambda^2}{16}t(2-t)^2\big(9c^2C_4^2+1-t\big).
\end{align*}
Since $N+1>2\lambda$, the second term is at least $\lambda^2 g(2t-1)$.
Also $s^2 A/(2m)<2/9$ and $9c^2C_4^2+1<54$. Finally,
\[
 \frac{27}{8}t(2-t)^2-g(2t-1)\le4 .
\]
For $t\ge1/2$ use $t(2-t)^2\le32/27$. On $[0,1/2]$ the derivative
of the left side is $11-25t+81t^2/8>0$.
Thus the determinant quotient is greater than
$14/3-4\lambda^2-2\lambda/9=7/300>0$. Hence $D_0\ge0$ throughout
the outer cone, including the endpoints by continuity.
\end{samepage}

\medskip
\noindent\emph{The estimate for all real $p\ge8$.}
Here $c=\sigma_p$ and $a(x)=2$. Since $\mathcal B\ge1$, we have $T+W=-T+4r^{p-2}<0$.
Since $2<\min\{A,p/2\}$, Lemma~\ref{analytic:endpoint-maximum}
reduces the condition $D_0\ge0$ to
\begin{equation}\label{sq:endpoints}
 \max\left\{
 \frac{(1-2/A)^2}{q^2(1-4/(pA))},
 \frac1{q^2\kappa(\kappa-4/p)}
 \right\}\le c^2-1=\frac1{q^2}.
\end{equation}
For the first term, with $y=2/A\in(0,1)$,
\[
 1-2y/p-(1-y)^2=y(2-2/p-y)>0.
\]
For the second, $\kappa\ge3/2$ and $4/p\le1/2$, so
$\kappa(\kappa-4/p)>1$.

\subsection{The inner cone and completion of the proof}\label{sq:finish}

The same argument works for both choices of $c$ and $a$.
The coefficient $\rho$ in~\eqref{sq:matching} satisfies
\[
 \frac1p\le\rho\le\frac38 .
\]
For $c=\sigma_p$ we have $\rho=2/p$ with $p\ge8$. For $c=c_p$,
$\rho=(1+m)/p$, where $1+m\le3p/8$ by Section~\ref{dy:determinant}.

On $r^2<2\xi^2$ only $V<0$ contributes to the differential
inequality, and $D_0=D_1=0$. For $2\xi^2<r^2<C_p^2\xi^2$,
put $\nu=p-2$ and $\ell=\xi^2/(r^2-2\xi^2)\ge1/\omega$. Then $T>0$
and differentiation of~\eqref{sq:inner} gives
\begin{align*}
 k&=\frac RT=q+2\nu\ell,\\
 \eta&=-\frac{V}{T}=c^2(2-4\nu\ell+q\omega^\mu\ell^{\mu-1}),\\
 \frac{M^2}{T^2}&=4c^2\nu^2\ell(1+2\ell).
\end{align*}
We claim that $\eta\ge(11/4)c^2k$. Indeed, $\omega\ge p-1/5$ by
direct substitution at $p=4$ and by $C_p>p/2$ for $p\ge8$.
Since $\omega^\mu\ell^{\mu-1}\ge \omega^2\ell$ and $q\omega^2>19\nu/2$,
\begin{align*}
 \eta/c^2-\tfrac{11}4 k
 &\ge 2-\tfrac{11}4 q+(q\omega^2-\tfrac{19}2\nu)\ell\\
 &\ge 2+q(\omega-\tfrac{11}4)-\tfrac{19\nu}{2\omega}\\
 &>2+q(p-3)-\tfrac52\nu
 =(p-4)(p-\tfrac52)\ge0.
\end{align*}
In particular $\eta>k>1$, so the two diagonal signs hold and
$T+W=(2\rho-1)T<0$.

For the inner correction, $Q=-2(1-\rho)(R+T)$ and $J=2\rho M$.
Substitution in~\eqref{belowcrit:det} gives
\[
 \frac{D_0}{T^2}
 =(1-2\rho)k(\eta-k)-(1-\rho(k+1))^2
   -4\rho^2c^2\nu^2\ell(1+2\ell).
\]
Since $\rho(k+1)\ge1$, we have $|1-\rho(k+1)|\le\rho k$.
Also $4\nu^2\ell(1+2\ell)\le2k^2$. Thus
\[
 \frac{D_0}{k^2T^2}
 \ge\frac14\left(\frac{11}4c^2-1\right)-\frac9{64}(1+2c^2)
 =\frac{26c^2-25}{64}>0.
\]
This proves the differential inequality on the inner cone in every dimension.

Across the contact cone, $F$ is $C^1$ and the field $Wv$ is continuous. At the other interface $r^2=2\xi^2$, the function
$y\mapsto y_+^\mu$ has locally Lipschitz derivative even when
$\mu=2$. Thus no singular measure occurs at either interface.
The angular correction is smooth on the closed outer cone away
from the origin. Homogeneity gives
\[
 |D^2F|+|D(Wv)|\le C(|u|+r)^{p-2}
\]
almost everywhere, with no contribution at the origin.
Lemma~\ref{belowcrit:integration} therefore gives
\[
 \int_{\R^d}\Phi(f,|\RR f|)\dd x
 \le\int_{\R^d}F(f,|\RR f|)\dd x\le0.
\]
Dividing by $Kc^p$ and taking the power $2/p$ proves~\eqref{sq:shift}.
This completes the proofs of Theorem~\ref{thm:dyadic} and
Proposition~\ref{thm:cotlar}.

\begin{remark}\label{sq:variations}
For the constant correction $a=2$ in Proposition~\ref{thm:cotlar}
one may take $c^2-1$ equal to the maximum on the left of
\eqref{sq:endpoints}. The inner estimate requires only $c\ge1$.
The choice in~\eqref{sq:stretch} keeps the formula independent of
the two endpoint values.
\end{remark}

\begin{exercise}
For $p>2$ let $\beta_p=\Lambda_p/C_p$ as in~\eqref{riesz:analytic-lambda}.
Show that the norm estimate in Proposition~\ref{analytic:main} alone gives
\[
 \norm{\beta_p^{-2}|\RR f|^2-f^2}_{p/2}
 \le(C_p^p+1)^{2/p}\|f\|_p^2.
\]
\emph{Hint.} Use $|a-b|^{p/2}\le a^{p/2}+b^{p/2}$ for $a,b\ge0$.
\end{exercise}

\section{Comparison of the estimates and related problems}
\label{ch:comparisons}

To complete the comparison in~\eqref{intro:below} we need the
dimension-free bounds of Section~\ref{ch:analytic}. We then examine
the one-sided derivatives at two and the effect of restricting
Stein's inequality to radial functions. The questions at the end of
this section are suggested by the geometric and analytic proofs.

\subsection{Comparison at conjugate exponents}\label{strict:comparison}

It remains to prove the following inequality in Theorem~\ref{thm:strict}.
\begin{equation}\label{comparison:goal}
 \vsup(p')<\frac1{z_p},\qquad 1<p<2.
\end{equation}
Throughout this subsection put $z=z_p$, $\beta=2-p$, and
$m=-I'/I$, with $I$ as in~\eqref{low:J}. We use $q=p'$ for
the conjugate exponent. This local notation differs from $q=p-1$
in the preceding upper-bound constructions.

To compare the constants on the two sides of~\eqref{comparison:goal}
we express both estimates in terms of the distance of $1/q$
from $1/2$. More precisely, put
\begin{equation}\label{comparison:envelope}
 x=1-\frac2q\in(0,1),\qquad a=\frac9{14},\qquad
 F(x)=\sqrt{1-(1-a^2)x^2}+ax.
\end{equation}
The reason for the value of $a$ will become clear in the proof
of the next lemma.

\begin{lemma}[A lower bound for Davis's constant]\label{comp:lower}
For $1<p<2$ we have
\begin{equation}\label{comparison:davis-lower}
 \frac1z\ge\frac{F(x)}{1-x}.
\end{equation}
\end{lemma}

\begin{proof}
By~\eqref{low:moments}, $z^2+zm(z)=p-1$. Thus a lower bound
on $m(z)$ gives an upper bound on $z$. We show that
$m(z)\ge9\beta/14$.

For each integer $j\ge0$, let $a_j$ be the mean of the probability
measure on $(0,\infty)$ with density proportional to
$t^{\beta+j-1}e^{-zt-t^2/2}$.
Thus $a_0=m(z)$. Integration by parts and nonnegativity of the
variance give
\[
 a_j(z+a_{j+1})=\beta+j,\qquad a_j(z+a_j)\le\beta+j.
\]
In particular $m(z)=\beta/(z+a_1)$. To bound $a_1$ from above
we use a lower bound on $a_2$, which in turn follows from an
upper bound on $a_3$.

By~\eqref{low:moments}, $\beta\le1-z^2$. Hence
$a_3(z+a_3)\le4-z^2$, and $z+a_3\le7/3$ since
\[
 (7/3)(7/3-z)-(4-z^2)=(z-7/6)^2+1/12>0.
\]
Using the recurrence twice gives
\[
 z+a_1\le z+\frac{1+\beta}{z+3(2+\beta)/7}
 \le z+\frac{2-z^2}{z+3(3-z^2)/7}\le\frac{14}{9}.
\]
The first fraction increases with $\beta$. For the last inequality,
\[
 \frac{14}{9}-z-\frac{2-z^2}{z+3(3-z^2)/7}
 =\frac{z(27z^2-42z+17)}{9(9+7z-3z^2)}\ge0,
 \qquad 0\le z\le1.
\]
The quadratic in the numerator has discriminant $-72$, and the denominator
is positive. Consequently
$m(z)=\beta/(z+a_1)\ge9\beta/14$.

In terms of $x$ we have $p-1=(1-x)/(1+x)$ and
$\beta=2x/(1+x)$. Substituting $m(z)\ge a\beta$ into
$z^2+zm(z)=p-1$ therefore gives
\[
 (1+x)z^2+2axz\le1-x.
\]
Solving for $z$ and rationalizing the positive root gives
$z\le(1-x)/F(x)$, as desired.
\end{proof}

It remains to show that $(1-x)\vsup(q)<F(x)$. At $q=2$
both sides are one. Close to two we compare their rates of
growth by interpolating between $2$ and $5/2$. We record
the exponential bounds since we shall use them again in
Section~\ref{sec:endpoint-ratio}.

\begin{lemma}[Interpolation near two]\label{comp:near}
If $2<q\le5/2$, then
\[
 \vsup(q)<e^{(23/14)x}<\frac{F(x)}{1-x}.
\]
\end{lemma}

\begin{proof}
Equation~\eqref{analytic:low-p-cap}, evaluated at $q=5/2$, gives
\[
 \vsup(5/2)\le L:=\sqrt{\frac{64}{63}}\cot\frac\pi5.
\]
A useful elementary bound is
\begin{equation}\label{comparison:interpolation-endpoint}
 \log L<\frac{23}{70}.
\end{equation}
To verify it, use $\cot^2(\pi/5)=1+2/\sqrt5$ and
$\sqrt5>38/17$. Then
\[
 L^2<\frac{256}{133}<\frac{77}{40}
 <\sum_{j=0}^{4}\frac1{j!}\left(\frac{23}{35}\right)^j
 <e^{23/35}.
\]

The interpolation argument in Section~\ref{gap:two}, together with
$\vsup(2)=1$, yields
\begin{equation}\label{comparison:interpolation}
 \vsup(q)\le L^{5x}<e^{(23/14)x},\qquad 2<q\le5/2.
\end{equation}
For completeness, the interpolation parameter is $5x$, since
$1/q=(1-5x)/2+(5x)/(5/2)$.

To see why the same exponent gives a lower bound for
$F(x)/(1-x)$, put $y=\operatorname{arctanh}x$.
Direct substitution gives
\[
 \log\frac{F(x)}{1-x}
 =y+\operatorname{arsinh}(a\sinh y).
\]
The derivative of the second term is
\[
 \frac{a\cosh y}{\sqrt{1+a^2\sinh^2y}}\ge a.
\]
Both terms vanish at zero and $y>x$ for $x>0$. Hence
\begin{equation}\label{comparison:exponential-lower}
 \log\frac{F(x)}{1-x}\ge(1+a)y>(1+a)x=\frac{23}{14}x.
\end{equation}
\end{proof}

For $q$ away from two we can use the estimates of
Section~\ref{analytic:scalar-section} directly. The variable $x$
is particularly useful here. After multiplication by $1-x$,
we can compare the two bounds by concavity, and it suffices to
check just three values of $x$.

\begin{lemma}[The intermediate range]\label{comp:middle}
If $5/2\le q\le8$, then $(1-x)\vsup(q)<F(x)$.
\end{lemma}

\begin{proof}
For $5/2\le q\le8$, we use the two simple scalar bounds
\[
 \sqrt{1+\delta_q}<
 \begin{cases}
  121/120,&5/2\le q\le3,\\
  73/72,&3\le q\le8.
 \end{cases}
\]
They follow respectively from $\delta_q<1/60$ in
\eqref{analytic:low-p-cap} and $\delta_q<1/36$ in
Proposition~\ref{analytic:uniform-delta}, using
$\sqrt{1+t}\le1+t/2$.
The bound $t\cot t\le1-t^2/3$ from the proof of
Corollary~\ref{analytic:linear-bounds}, and $\pi>157/50$, imply
\[
 (1-x)C_q\le\frac4\pi-\frac\pi{12}(1-x)^2
 <P(x):=\frac{200}{157}-\frac{157}{600}(1-x)^2.
\]
For either
$k=121/120$ or $k=73/72$,
\[
 \big(F-kP\big)''(x)
 =-\frac{115/196}{(1-(115/196)x^2)^{3/2}}
    +\frac{157k}{300}<0,
\]
since $157k/300<11/20<115/196$.

The intervals $5/2\le q\le3$ and $3\le q\le8$ correspond to
$1/5\le x\le1/3$ and $1/3\le x\le3/4$, respectively.
We compare $kP$ and $F$ at their endpoints. At $x=1/3$ we
use the larger of the two values of $k$.
\[
 \begin{array}{c|c|c}
 x&\text{upper comparison}&\text{lower comparison}\\ \hline
 1/5&(121/120)P(1/5)<67/60&67/60<F(1/5)\\
 1/3&(73/72)P(1/3)<47/40&47/40<F(1/3)\\
 3/4&(73/72)P(3/4)<9/7&9/7<F(3/4).
 \end{array}
\]
For the upper comparisons, substitution gives
$P(1/5)<31/28$, $P(1/3)<22/19$, and $P(3/4)<63/50$.
Multiplying by the corresponding $k$ leaves the positive gaps
$1/3360$, $7/6840$, and $23/2800$ to the middle bounds in the table.
For the lower comparisons, subtract $ax$ and square the positive
sides. The resulting differences are, respectively,
$1/5040$, $1193/100800$, and $19/784$.
Since $P>0$, concavity now gives $F>(121/120)P$ on
$[1/5,1/3]$ and $F>(73/72)P$ on $[1/3,3/4]$. In each case
$(1-x)\vsup(q)<kP(x)$, which proves the lemma.
\end{proof}

For $q\ge8$ the linear bound $2q/\pi$ suffices. After
multiplication by $1-x=2/q$ it becomes the constant $4/\pi$.

\begin{proof}[Completion of the proof of Theorem~\ref{thm:strict}]
By Lemma~\ref{comp:lower} it suffices to prove
$(1-x)\vsup(q)<F(x)$. Lemmas~\ref{comp:near} and~\ref{comp:middle}
give this inequality for $2<q\le8$. For $q\ge8$, we have
$3/4\le x<1$. By Corollary~\ref{analytic:linear-bounds}
and the concavity of $F$,
\[
 (1-x)\vsup(q)<\frac4\pi<\frac97
 =\min\{F(3/4),F(1)\}\le F(x).
\]
This proves~\eqref{comparison:goal} and completes the chain of
inequalities in~\eqref{intro:below}.
\end{proof}

\subsection{Endpoint behavior and the one-sided derivatives at two}
\label{sec:endpoint-ratio}

The ratios $S_2(p)/C_p$ and $\vsup(p)/C_p$ both tend to one as
$p\uparrow2$, by~\eqref{intro:dimension-free-near-two}. At the same time
$z_pS_2(p)\to1$ by~\eqref{intro:planar-davis}. We compare the
rates at the two ends of $(1,\infty)$ before turning to the
different slopes at $p=2$.

Let $c\in(0,1)$ be the absolute constant in
Proposition~\ref{low:quantitative-prop}. By~\eqref{low:zero} and
$C_p\sim 2/(\pi(p-1))$, we have $C_pz_p\to\sqrt{2/\pi}$ as
$p\downarrow1$. Thus~\eqref{low:quantitative} and dimension
monotonicity give
\[
 \liminf_{p\downarrow1}\inf_{d\ge2}\frac{S_d(p)}{C_p}
 \ge\frac{\sqrt{\pi/2}}{1-c}>\sqrt{\pi/2}.
\]
As $p\to\infty$, on the other hand, even the difference
$\vsup(p)-C_p$ tends to zero, by~\eqref{analytic:delta-decay}.

The same constant $c$ also gives a separation of the one-sided
derivatives at $p=2$. These derivatives exist by the interpolation
argument in Section~\ref{gap:two}. For $0<t<1$, put $p=2-t$.
Then $x=1-2/p'=t/(2-t)$. By~\eqref{low:quantitative},
\eqref{comparison:davis-lower} and~\eqref{comparison:exponential-lower},
\[
 \log S_d(2-t)>
 \frac{23}{14}\frac{t}{2-t}-\log(1-ct).
\]
Dividing by $t$ and letting $t\downarrow0$ gives
$-S_d'(2-)\ge23/28+c$, since $S_d(2)=1$.
On the other hand, with $L=\sqrt{64/63}\cot(\pi/5)$ as in
the proof of Lemma~\ref{comp:near}, \eqref{comparison:interpolation} gives
$S_*'(2+)\le(5/2)\log L<23/28$.
Combining these estimates with~\eqref{slope} and dimension
monotonicity, we obtain, for every $d\ge2$,
\[
 \frac{\pi}{4}<S_d'(2+)\le S_*'(2+)<\frac{23}{28}
 <\frac{23}{28}+c\le -S_d'(2-).
\]

\subsection{Radial functions and the vector-norm conjecture}
\label{sec:radial}

The examples in Section~\ref{ch:lower} exploit more than one
direction. What happens if we impose radial symmetry?

For $d\ge2$, let $S_d^{\mathrm{rad}}(p)$ denote the best
constant in Stein's inequality~\eqref{intro:stein} when $f$
is restricted to radial functions. Thus
\[
 S_d^{\mathrm{rad}}(p)
 =\sup_{\substack{f\ne0\\ f\ \text{radial}}}
 \frac{\|\,|\RR f|\,\|_p}{\|f\|_p}.
\]
By~\cite[(1.1)]{BOBessel}, if $f(x)=g(|x|)$, then for
almost every $x\ne0$ we have
\begin{equation}\label{radial:bessel}
 \RR f(x)=\frac{x}{|x|}\,
 \mathcal H_{(d-1)/2}g(|x|),
\end{equation}
where $\mathcal H_\lambda$ is the Bessel conjugate operator
associated with the Bessel differential operator $L_\lambda$,
\[
 \mathcal H_\lambda=-\partial_r L_\lambda^{-1/2},
 \qquad
 L_\lambda=-\partial_r^2-\frac{2\lambda}{r}\partial_r,
\]
on the half-line with measure
$\dd\mu_\lambda(r)=r^{2\lambda}\dd r$.
We use the natural self-adjoint realization of $L_\lambda$
given by the Hankel transform~\cite[Section~3.1]{BOBessel}.
It follows from polar coordinates and~\eqref{radial:bessel}
that
\[
 S_d^{\mathrm{rad}}(p)
 =\|\mathcal H_{(d-1)/2}\|_{p\to p}.
\]

Ba\~nuelos and Os\k{e}kowski~\cite[Theorem~1.1]{BOBessel} proved that,
for every $\lambda>0$,
\[
 \|\mathcal H_\lambda\|_{p\to p}=C_p,
 \qquad p=2\quad\text{or}\quad 3\le p<\infty.
\]
The proof adapts the Calder\'on--Zygmund method of rotations
to the Bessel conjugate operator and reduces the problem to
a family of weighted inequalities for the Hilbert transform
acting on even functions. The latter are proved by means of
a modification of the Bellman function constructed by
Os\k{e}kowski~\cite{Ose} for Hilbert-space-valued orthogonal
martingales.

Combining this result with Theorem~\ref{thm:strict}, we obtain
\begin{equation}\label{radial:strict}
 S_d^{\mathrm{rad}}(p)=C_p<S_d(p),
 \qquad 3\le p<\infty,\quad d\ge2.
\end{equation}
Thus the conjecture with the Pichorides constant holds for radial
functions in this range, and no sequence of radial functions can
be extremizing for the unrestricted inequality.
By~\cite[Theorem~1.3]{BOBessel},
\[
 \lim_{p\downarrow1}
 \frac{S_d^{\mathrm{rad}}(p)}{C_p}=1
\]
uniformly in $d\ge2$. Hence the lower bound in
Section~\ref{sec:endpoint-ratio} gives
\begin{equation}\label{radial:near-one}
 \liminf_{p\downarrow1}\inf_{d\ge2}
 \frac{S_d(p)}{S_d^{\mathrm{rad}}(p)}
 \ge\frac{\sqrt{\pi/2}}{1-c}>\sqrt{\pi/2}.
\end{equation}
At the other endpoint, it follows from~\eqref{radial:strict}
and~\eqref{analytic:delta-decay} that
\begin{equation}\label{radial:infinity}
 0<S_d(p)-S_d^{\mathrm{rad}}(p)
 \le\frac{C_p}{2(p-1)^2}
 =O\left(\frac1p\right),
 \qquad p\to\infty,
\end{equation}
uniformly in $d\ge2$.

We also observe that the strict inequality
$S_d^{\mathrm{rad}}(p)<S_d(p)$ extends to an interval
immediately below three. Indeed, by
\cite[Corollary~1.4]{BOBessel},
\[
 S_d^{\mathrm{rad}}(p)
 \le C_p\exp\left(\frac{(3-p)^2}{8}\right),
 \qquad \frac{23}{8}<p<3.
\]
Since $S_2(3)>C_3$, the continuity of $S_2(p)$ and $C_p$,
together with dimension monotonicity, gives
$0<\varepsilon<1/8$, independent of $d$, such that
\[
 S_d^{\mathrm{rad}}(p)<S_d(p),
 \qquad 3-\varepsilon<p<\infty,\quad d\ge2.
\]

Near $p=1$ we can give an explicit interval on which the two
norms differ. In the notation of Section~\ref{strict:comparison},
$a_1=k(z)/m(z)\le\sqrt{\pi/2}$ by~\eqref{below:mean-ratio}. Thus
\[
 z+m(z)=z+\frac{\beta}{z+a_1}
 \ge z+\frac{\beta}{z+\sqrt{\pi/2}}
 \ge\beta\sqrt{2/\pi},
\]
where the last inequality follows by monotonicity in $z$.
By~\eqref{low:moments}, for $q=p'\ge22$ we obtain
\[
 \frac1{z_p}=(q-1)(z+m(z))\ge(q-2)\sqrt{2/\pi}
 >7+\frac{2(q-8)}{\pi}.
\]
The last inequality holds at $q=22$ and the difference between
the two linear functions increases with $q$, since $\sqrt{2/\pi}>0.797$ and $2/\pi<0.637$.
By~\cite[Theorem~1.3]{BOBessel} and Theorem~\ref{thm:strict},
\[
 S_d^{\mathrm{rad}}(p)<\frac{1}{z_p}<S_d(p),
 \qquad 1<p\le\frac{22}{21},\quad d\ge2.
\]

Two questions remain. Does the conjecture in~\cite{BOBessel}
hold for the parameters $\lambda=(d-1)/2$, $d\ge2$?
Equivalently, do we have
\[
 S_d^{\mathrm{rad}}(p)=C_p,\qquad 1<p<\infty,\quad d\ge2?
\]
Even if the radial norm exceeds $C_p$ at some exponents, do we
still have
\[
 S_d^{\mathrm{rad}}(p)<S_d(p),
 \qquad 1<p<\infty,\quad p\ne2,\quad d\ge2?
\]
In the range where the two norms differ, it would be interesting to
identify which departures from radial symmetry account for the gap.

\subsection{Which features persist in geometric settings?}

Stochastic representations and comparisons of the
scalar and differential-form semigroups are available on many
weighted Riemannian manifolds
\cite{Bakry1987,BO,CDBakry,BBManifolds,DPSparse}.
For the present estimates a more specific question arises.
The columns of $(\tr H)I-H$, where $H$ is the spatial Hessian of
a harmonic potential, have zero divergence in Euclidean space.
What curvature terms enter this calculation on a manifold, and
under what hypotheses can the resulting terms be controlled in
the proof of~\eqref{belowcrit:ineq}?

\subsection{The sharp constant and its dependence on dimension}\label{sec:questions}

\begin{remark}\label{analytic:scope}
Proposition~\ref{analytic:main} optimizes the divergence correction
over constant coefficients $1<a<\min(A_p,p/2)$.
Theorem~\ref{thm:dyadic} improves the dimension-free bound at
powers of two by allowing this coefficient to vary with the
angle while retaining the harmonic branch of the majorant.
Proposition~\ref{analytic:quadratic-result} shows that varying
both the majorant and the coefficient can improve the estimate
near $p=16/5$. Can one obtain such an improvement throughout
$p>2$?
\end{remark}

The argument of Section~\ref{ch:cotlar} raises a question closer
to Cotlar's original proof. Can one pass directly from an estimate
for the Riesz vector at $p$ to one at $2p$? The induction
in~\eqref{dy:square} propagates the geometry of the majorant.
A direct relation between the operator norms would give additional
information about the sharp constant.

For fixed $d\ge2$ and a power of two $p\ge4$, does~\eqref{intro:dyadic}
hold with $S_d(p)/C_p$ in place of $c_p$? Consider $p=4$.
With a trial constant $c>0$ in place of $c_4$ and $L=cC_4$,
squaring~\eqref{intro:dyadic} and regrouping terms gives the
equivalent inequality
\[
 \norm{|\RR f|^2-L^2 f^2}_2^2
 \le (C_4^2-1)\big(L^4\|f\|_4^4-\norm{\RR f}_4^4\big).
\]
If this estimate holds with $L=S_d(4)$, then every extremizing
sequence with $\|f_n\|_4=1$ must satisfy
\[
 \norm{|\RR f_n|^2-S_d(4)^2 f_n^2}_2\longrightarrow0 .
\]

Finally, Theorem~\ref{thm:strict} gives $S_1(p)<S_2(p)$ for
$p\ne2$. Does the norm increase further with dimension, or is
\[
 S_d(p)=S_2(p)\qquad\text{for every }d\ge2?
\]
In the latter case it would suffice to determine the norm of
$R_1+iR_2$ on real-valued functions in the plane.

Regardless of whether $S_d(p)$ increases with dimension
for $d\ge2$, the fundamental problem of determining the
sharp constant in the plane remains open. How much larger
is $S_2(p)$ than $C_p$? In the next section we return to
the Bellman function of Section~\ref{strict:bellman} and
consider this question from a different perspective.

\section{The planar norm and the discrete Hilbert transform}
\label{sec:discrete}

For rational $p\ge3$, we express $S_2(p)^p-C_p^p$ in terms
of a single value of the discrete Hilbert transform of a sequence
$b\in\ell^2(\mathbb Z)$. We obtain $b$ from the angular function
of the least Bellman majorant in
Proposition~\ref{low:bellman-characterization} at $C=S_2(p)$.
The representation is exact. The problem that remains is to
evaluate this transform value independently of the unknown norm.
The discrete Hilbert transform arises by evaluating the Fourier
series at $\theta=\pi/(2p)$ and using partial fractions.

\subsection{The angular function and its first zero}
\label{sec:angular}

For $p\ge3$, the Pichorides constant $C_p$ is the cotangent
of the first positive zero of the function
$f(\theta)=\cos(p\theta)$.  As we will see, $S_2(p)$ is
likewise the cotangent of the first positive zero of the
angular function $h$ defined below. Interestingly, to
determine the difference $S_2(p)^p-C_p^p$, it suffices to
evaluate $h$ at the first positive zero of $f$, namely
$\pi/(2p)$.

Recall from Section~\ref{strict:bellman} that for $A>0$
we write
\[
 P_A(x,v)=|v|^p-A^p|x|^p,
 \qquad (x,v)\in\mathbb R\times\mathbb R^2.
\]
For $1<p<\infty$ put $C=S_2(p)$ and consider the angular
functions associated with $B_C$ and $P_C$, respectively,
\[
 \begin{aligned}
 h(\theta)&=B_C(\sin\theta,\cos\theta\,e_1),\\
 P(\theta)&=P_C(\sin\theta,\cos\theta\,e_1)
 =|\cos\theta|^p-C^p|\sin\theta|^p.
 \end{aligned}
\]
Since $h\ge P$, we have $h(\theta)>0$ for
$0\le\theta<\arctan(1/C)$. Does $h$ vanish at $\arctan(1/C)$?

\begin{proposition}\label{prop:angular-contact}
For $p>2$ we have $B_C(1,0)=-C^p$. For $p\ge3$,
\begin{equation}\label{angular:cone}
 B_C(x,v)=|v|^p-C^p|x|^p\qquad\text{if } |v|\le C|x|.
\end{equation}
In particular, for $p\ge3$ the first positive zero $\theta_*$ of
$h$ satisfies $S_2(p)=\cot\theta_*$.
\end{proposition}

\begin{proof}
For $p>2$ we first prove contact at $(1,Re_1)$ for some $R\ge C$.
Taking $f=t\cos u_1$ in~\eqref{gap:step} gives
\[
 B_C(0,e_1)\ge\E |1+t\sin u_1|^p-C^p\E |t\cos u_1|^p
 =1+\tfrac14p(p-1)t^2+o(t^2).
\]
Thus $B_C(0,e_1)>1$. If there were no such contact, evenness in
$x$, radiality in $v$ and homogeneity would give $B_C-P_C>0$
on $|v|=1$, $|x|\le1/C$. By compactness and continuity,
$B_C-P_C\ge\delta$ on $|v|=1$, $|x|\le1/L$ for some
$\delta>0$ and $0<L<C$.
By homogeneity and majorization,
$B_C-P_C\ge\delta(|v|^p-L^p|x|^p)$ everywhere. But $B_C/(1+\delta)$
would then satisfy~\eqref{gap:step} and majorize $P_{C'}$ with
$(C')^p=(C^p+\delta L^p)/(1+\delta)<C^p$, contrary to
Proposition~\ref{low:bellman-characterization}.

For each terminal pair $(X,Y)$ of Lemma~\ref{low:transfer}, average
the inequalities $G_{X,Y}\le B_C$ at $(1,\pm Re_1)$. Since
\[
 \tfrac12\big(|Y+Re_1|^p+|Y-Re_1|^p\big)
 \ge (|Y|^2+R^2)^{p/2}\ge |Y|^p+R^p,
\]
we obtain $\E|Y|^p\le C^p(\E|1+X|^p-1)$. Taking the supremum
gives $B_C(1,0)=-C^p$.

For $p\ge3$ we claim that $D(r)=B_C(1,re_1)-|r|^p+C^p$ is convex.
Indeed, for $w=(a,b)\ne0$,
\[
 \partial_{11}|w|^p
 =p\big((p-1)a^2+b^2\big)(a^2+b^2)^{(p-4)/2}
 \ge p(p-1)|a|^{p-2}.
\]
The derivative with respect to $b^2$ has the sign of
$(p-3)a^2+b^2$. At $w=0$ use continuity. Since $\E Y=0$, Jensen's
inequality gives
\[
 \frac{\dd^2}{\dd r^2}\E|re_1+Y|^p
 \ge p(p-1)\E|r+Y\cdot e_1|^{p-2}\ge p(p-1)|r|^{p-2}.
\]
Thus $D$ is a supremum of convex functions. Since $D\ge0$ and
$D(\pm R)=0$, it vanishes on $[-R,R]$. This proves~\eqref{angular:cone}
and gives $h(\arctan(1/C))=0$.
\end{proof}

\subsection{A discrete Hilbert transform formula}
\label{sec:dht-formula}

Recall that $h$ is even and $\pi$-periodic. By~\eqref{gap:circle},
$h''+p^2h\le0$ in the sense of distributions. Define the positive
measure $\mu$ on $\R/\pi\mathbb Z$ and its moments by
\[
 \mu=-\frac{h''+p^2h}{\pi},\qquad
 \mu_n=\int\cos(2nt)\dd\mu(t),\qquad n\in\mathbb Z.
\]
Testing against the cosines gives
\begin{equation}\label{angular:series}
 h(\theta)=-\frac{\mu_0}{p^2}
 +2\sum_{\substack{n\ge1\\2n\ne p}}
 \frac{\mu_n\cos(2n\theta)}{4n^2-p^2}+\lambda\cos(p\theta).
\end{equation}
Here $\lambda=0$ unless $p=2k$, in which case $\mu_k=0$ and the
differential equation leaves $\lambda$ undetermined. The series converges
absolutely and uniformly since $|\mu_n|\le\mu_0$.

\smallskip\noindent
\emph{Square summability of the moments.}
For $p\ge3$ we claim that $\mu$ has bounded density, so that
$(\mu_n)\in\ell^2(\mathbb Z)$ by Parseval. With $Y=\RT f$, write
\[
 B_C(x,v)=\sup_f G_f(x,v),\qquad
 G_f(x,v)=\E|v+Y|^p-C^p\E|x+f|^p,
\]
where $f\in L^p(\T^2)$ is real and has mean zero. The shifted moment approximation in the proof of
Lemma~\ref{low:transfer} bounds $B_C$ from above by this supremum.
The reverse inequality follows by taking a single increment
and using density.

On the unit ball we need only retain those $f$ with $G_f\ge B_C-1$
at some point $(x,v)$ of the ball. There the second difference
$G_f(x,v+e_1)+G_f(x,v-e_1)-2G_f(x,v)$ is bounded above uniformly
by continuity of $B_C$ on the ball of radius two. Since
\[
 |z+w|^p+|z-w|^p-2|z|^p
 \ge 2\big((|z|^2+|w|^2)^{p/2}-|z|^p\big)
 \ge p|z|^{p-2}|w|^2 ,
\]
we obtain a uniform bound on $\E|Y|^{p-2}$. For $p>3$,
$f=\RT^*Y$ and boundedness of $\RT^*$ on $L^{p-2}$ give a
uniform bound on $\E|f|^{p-2}$ as well.

For $p=3$ put $g=\operatorname{sgn}f-\E\operatorname{sgn}f$ and
$Z=\RT g$. At the same point, $G_{f+g}+G_{f-g}-2G_f\le2$.
Applying the preceding inequality to $v+Y$ and $Z$, and using
$|a+t|^3+|a-t|^3-2|a|^3\le6(|a|+|t|)t^2$, we obtain
\[
 3\E\big[|v+Y|\,|Z|^2\big]
 \le 2+6C^3\E\big[(|x+f|+|g|)g^2\big]\le K(1+\E|f|).
\]
Since $\E|Z|^2=\E g^2\le4$, the same estimate holds with $|Y|$ in
place of $|v+Y|$ and a different constant. By Plancherel and
Cauchy--Schwarz,
\[
 (\E|f|)^2=(\E fg)^2=(\E(Y\cdot Z))^2
 \le \E|Y|\,\E\big[|Y|\,|Z|^2\big]\le K'(1+\E|f|).
\]
This bounds $\E|f|$ uniformly.

Thus $(G_f)_{xx}=-p(p-1)C^p\E|x+f|^{p-2}$ is bounded below
uniformly on the ball. Since $G_f$ is convex in $v$ and has zero
mixed derivatives, $B_C+Ax^2$ is convex there for some $A$.
For $U(y+ix)=B_C(x,ye_1)$, superharmonicity gives
$-2A\le\Delta U=r^{p-2}(h''+p^2h)\le0$ in distributions on an
interior annulus. Testing against $\eta(r)\psi(\theta)$ with
a fixed nonzero, nonnegative smooth cutoff $\eta$ supported in the
annulus gives $\int\psi\dd\mu\le K\int_0^\pi\psi(\theta)\dd\theta$
for every smooth nonnegative $\pi$-periodic $\psi$. Thus $\mu$
has bounded density and $h\in W^{2,\infty}(\R/\pi\mathbb Z)$.

\smallskip\noindent
\emph{The discrete Hilbert transform.}
For rational $p\ge3$, let $N_p$ be the smallest positive integer
such that $pN_p/2$ is an integer. Thus $N_p$ is the denominator
of $p/2$ in lowest terms. In particular, $N_p=1$ for even
integers $p$ and $N_p=2$ for odd integers $p$.

To evaluate~\eqref{angular:series} at $\pi/(2p)$, define the
sequence $b=\{b_j\}_{j\in\mathbb Z}$ by
\[
 b_{nN_p}=\mu_n\cos\frac{n\pi}{p},\qquad n\in\mathbb Z,
\]
and set $b_j=0$ for all other indices. Since
$\{\mu_n\}_{n\in\mathbb Z}\in\ell^2(\mathbb Z)$, we have
$b\in\ell^2(\mathbb Z)$. Following Ba\~nuelos and
Kwa\'snicki~\cite{BKdiscrete}, we define the discrete Hilbert
transform of $b$ by
\[
 (H_{\rm dis}b)(m)=\frac1\pi\sum_{j\ne m}\frac{b_j}{m-j},
 \qquad m\in\mathbb Z.
\]
Since $\sum_{j\ne m}|m-j|^{-2}=\pi^2/3$, the Cauchy--Schwarz
inequality gives
\[
 \frac1\pi\sum_{\substack{|j|>J\\j\ne m}}
 \frac{|b_j|}{|m-j|}
 \le \frac1{\sqrt3}\left(\sum_{|j|>J}|b_j|^2\right)^{1/2}.
\]
Thus the series converges absolutely and uniformly in $m$.

\begin{proposition}\label{prop:angular-dht}
For every rational $p\ge3$,
\begin{equation}\label{angular:dht}
 S_2(p)^p=C_p^p+
 \frac{\pi N_p}{2p\sin^p\!\big(\frac{\pi}{2p}\big)}
 (H_{\rm dis}b)\left(\frac{pN_p}{2}\right).
\end{equation}
\end{proposition}

\begingroup
\setlength{\abovedisplayskip}{6pt plus 2pt minus 2pt}
\setlength{\belowdisplayskip}{6pt plus 2pt minus 2pt}
\setlength{\belowdisplayshortskip}{4pt plus 2pt minus 2pt}
\begin{proof}
The angle $\pi/(2p)$ plays two roles. Since
$C_p=\cot(\pi/(2p))\le C$, \eqref{angular:cone} gives
\[
 h\left(\frac{\pi}{2p}\right)
 =-(C^p-C_p^p)\sin^p\left(\frac{\pi}{2p}\right).
\]
At this angle the term $\lambda\cos(p\theta)$ in
\eqref{angular:series} also vanishes. By partial fractions,
\begin{equation}\label{angular:fractions}
 h(\theta)-\lambda\cos(p\theta)
 =-\frac1p\sum_{\substack{n\in\mathbb Z\\2n\ne p}}
 \frac{\mu_n\cos(2n\theta)}{p-2n}.
\end{equation}
Indeed, $(p-2n)^{-1}+(p+2n)^{-1}=2p/(p^2-4n^2)$, and when
$p=2k$ both $\mu_k$ and $\mu_{-k}$ vanish. The series converges
absolutely and uniformly in $\theta$ by Cauchy--Schwarz.

Taking $\theta=\pi/(2p)$ and writing $p-2n=2(pN_p/2-nN_p)/N_p$, we obtain
\[
 h\left(\frac{\pi}{2p}\right)
 =-\frac{N_p}{2p}
 \sum_{\substack{n\in\mathbb Z\\2n\ne p}}
 \frac{\mu_n\cos(n\pi/p)}{pN_p/2-nN_p}
 =-\frac{\pi N_p}{2p}
 (H_{\rm dis}b)\left(\frac{pN_p}{2}\right).
\]
Indeed, for $j=nN_p$ the condition $2n\ne p$ is precisely
$j\ne pN_p/2$, and $b_j=0$ whenever $j$ is not a multiple of $N_p$.
Comparing the two expressions for $h(\pi/(2p))$ gives~\eqref{angular:dht}.
\end{proof}

For every real $p\ge3$ we also have
\[
 S_2(p)^p=C_p^p+
 \frac{\pi}{2p\sin^p\!\big(\frac{\pi}{2p}\big)}
 \int_{-\pi/(2p)}^{\pi/(2p)}\cos(pt)\dd\mu(t).
\]
Indeed, integrate $(h'\cos(pt)+p h\sin(pt))'=-\pi\cos(pt)\,\mu$
over this interval. Since $\cos(pt)$ vanishes at both endpoints,
the boundary term is $2p h(\pi/(2p))$.

For $2<p<3$ we use contact at $(1,0)$ instead. Here we need
no square summability of the moments. Set $\theta=\pi/2$ in
the absolutely convergent series~\eqref{angular:series} and apply
partial fractions to each finite sum before taking the limit.
Since $h(\pi/2)=-C^p$, we obtain
\[
 S_2(p)^p=\frac1p\lim_{K\to\infty}
 \sum_{|n|\le K}\frac{(-1)^n\mu_n}{p-2n}.
\]

\begin{samepage}
\subsection{Examples and higher dimensions}
\label{sec:angular-examples}

For $p=3$, $N_3=2$, $b_{2n}=\mu_n\cos(n\pi/3)$ and $b_{2n+1}=0$.
Proposition~\ref{prop:angular-dht} gives
\[
 S_2(3)^3=3\sqrt3+\frac{8\pi}{3}(H_{\rm dis}b)(3).
\]
For $p=4$, $N_4=1$ and $b_n=\mu_n\cos(n\pi/4)$. Since $\mu$ is even,
Subsection~\ref{sec:dht-formula} gives
\begin{equation}\label{angular:four}
 S_2(4)^4=C_4^4+\pi C_4^2(H_{\rm dis}b)(2)
 =C_4^4+2\pi C_4^2\int_0^{\pi/8}\cos(4t)\dd\mu(t).
\end{equation}
\end{samepage}
\endgroup

\begin{remark}[Higher dimensions]\label{rem:angular-dimension}
The proof of Proposition~\ref{prop:angular-dht} applies in $\T^d$ with $S_d(p)$ in place of
$S_2(p)$. In the proof of Lemma~\ref{low:transfer}, replace
$M^{-2/p}$ by $M^{-d/p}$ and $(-L/2,L/2)^2$ by $(-L/2,L/2)^d$.
For radiality, approximate a reflection taking one unit vector to
another by reflections with rational normals. In
Proposition~\ref{prop:angular-contact} take $a=w_1$, $b=|(w_2,\ldots,w_d)|$.
The moments may depend on $d$. Write $b^{(d)}$ for the resulting
sequence in dimension $d$. By~\eqref{angular:four},
the question of dimension independence raised in
Section~\ref{sec:questions} amounts, for $p=4$,
to asking whether
$(H_{\rm dis}b^{(d)})(2)=(H_{\rm dis}b^{(2)})(2)$ for every $d\ge2$.
\end{remark}

\begingroup
\setlength{\abovedisplayskip}{7pt plus 2pt minus 2pt}
\setlength{\belowdisplayskip}{7pt plus 2pt minus 2pt}
\subsection{The probabilistic discrete Hilbert transform}
\label{sec:angular-probabilistic}

By~\eqref{angular:cone} and~\eqref{angular:fractions}, the difference $h(\pi/8)-h(3\pi/8)$
also gives a formula for $S_2(4)^4$ involving the Riesz--Titchmarsh
transform~\cite{BKshift} of the odd-indexed subsequence $(b_{2k+1})_{k\in\mathbb Z}$.

A potentially more useful connection is with the probabilistic
discrete Hilbert transform. We recover $S_2(4)^4$ as a limit whose
rate of convergence also determines the second moment of the
measure $\cos(4t)\dd\mu(t)$ on $[0,\pi/8]$.

Ba\~nuelos and Kwa\'snicki~\cite{BKdiscrete} used the periodic Poisson
kernel to condition Brownian motion in the upper half-plane to exit
on $\mathbb Z$. For this Doob $h$-process, projection of the martingale
transform onto the exit point gives
\[
 (\mathcal J f)(m)=\sum_{k\ne0}\mathcal J_k f(m-k),\qquad
 \mathcal J_k=\frac1{\pi k}\left(1+
 \int_0^\infty\frac{2y^3}{(y^2+\pi^2 k^2)\sinh^2 y}\dd y\right).
\]
They proved that $H_{\rm dis}f=\mathcal P*(\mathcal J f)$ for a probability
kernel $\mathcal P$. Their convolution series~\cite[Section~2.3]{BKdiscrete}
and the Fourier formula of Ba\~nuelos, Kim and
Kwa\'snicki~\cite[Section~8]{BKKdiscrete} give
\[
 \mathcal P=\alpha\sum_{r=0}^\infty G^{*r},\qquad
 \widehat{\mathcal P}(\xi)=\frac{\alpha}{1-\widehat G(\xi)}
 =\frac{1-2\xi}{1+[\xi(1-\xi)\phi(\xi)]'},\quad 0<\xi<\tfrac12,
\]
where $G\ge0$, $G_0=0$, $\sum_jG_j=1-\alpha<1$, $G^{*0}=\delta_0$ and
$\phi(\xi)=\psi(1+\xi)+\psi(1-\xi)-2\psi(1)$ with $\psi=\Gamma'/\Gamma$.
Thus~\eqref{angular:four} gives
\begin{equation}\label{angular:prob-average}
 S_2(4)^4=C_4^4+\pi C_4^2\sum_{j\in\mathbb Z}\mathcal P(j)(\mathcal J b)(2-j).
\end{equation}

For each integer $q\ge1$ put $b^{[q]}_{qn}=b_n$ for $n\in\mathbb Z$
and $b^{[q]}_j=0$ for $j\notin q\mathbb Z$.
By~\cite[(1.8) and~(9.7)]{BKKdiscrete},
\[
 \left|q\mathcal J_{qk}-\frac1{\pi k}\right|
 \le\frac{2}{\pi^3q^2|k|^3}\int_0^\infty\frac{y^3}{\sinh^2 y}\dd y
 =\frac{3\zeta(3)}{\pi^3q^2|k|^3},\qquad k\ne0.
\]
We have $q(H_{\rm dis}b^{[q]})(2q)=(H_{\rm dis}b)(2)$ for every $q$.
Put $T_q=q(\mathcal J b^{[q]})(2q)=\sum_{k\ne0}q\mathcal J_{qk}b_{2-k}$.
Since $b\in\ell^2(\mathbb Z)$, dominated convergence gives
\[
 \lim_{q\to\infty}q^2\big[T_q-(H_{\rm dis}b)(2)\big]
 =\frac{3\zeta(3)}{\pi^3}\sum_{k\ne0}\frac{b_{2-k}}{k^3}.
\]
Let $\beta=\pi/8$. By the evenness of $\mu$ we have
$b_n=\int\cos(2n(\beta+t))\dd\mu(t)$. Pair the terms with indices
$k$ and $-k$ in the sum on the right. Using
$\sum_{k\ge1}k^{-3}\sin(2kx)=x(\pi-x)(\pi-2x)/3$ for $0\le x\le\pi$,
we see that the contribution from $|t|\le\beta$ is
\[
 \int_0^\beta \left(\frac{7\pi^3}{64}-3\pi t^2\right)\cos(4t)\dd\mu(t).
\]
By~\eqref{angular:cone}, $h=P$ for $\beta\le |t|\le\pi/2$, which determines
the remaining contribution. Since~\eqref{angular:four} gives the total mass,
we can now recover the second moment.

By Theorems~\ref{thm:strict} and~\ref{thm:dyadic},
$C_4<S_2(4)\le c_4 C_4$. At $s=0.2452428$,
$n(s)+\frac{41}{20}m(s)>1.0606603>A-1$.
Hence~\eqref{dy:balance}--\eqref{dy:stretch} give $s_4<s$ and
$c_4^4=(1+s_4^2/9)^2<1.01341$.
Thus $0<\lim_{q\to\infty}T_q<0.024879$ and
\begin{equation}\label{angular:prob-limit}
 \boxed{\displaystyle
 C_4^4<S_2(4)^4
 =C_4^4+\pi C_4^2\lim_{q\to\infty}q(\mathcal J b^{[q]})(2q)
 <1.01341\,C_4^4.}
\end{equation}
\endgroup

\section*{Acknowledgments and use of AI}
\addcontentsline{toc}{section}{Acknowledgments and use of AI}

This exposition updates the lecture notes~\cite{Cot},
which R.~Ba\~nuelos developed while teaching an advanced
graduate course in harmonic analysis in the fall of 2024.
He thanks the students for their stimulating discussions
and presentations on related topics. He also thanks
Joan Verdera and Mateusz Kwa\'snicki for their many helpful
suggestions, which improved the original paper and have
benefited the present revision.

Ba\~nuelos is especially grateful to Prabhu Janakiraman
for his careful reading of the earlier paper and for his
many detailed comments and suggestions. Their joint efforts
to improve the bounds obtained in~\cite{Cot} led to the
refinements of the method of rotations presented in
Section~\ref{classic:rotations}, including the use of the
operator $\RR^{*}$.

In developing the methods used in this paper, working out
the initial proofs, and carrying out many of the calculations,
the authors drew on more than thirty years of discussions
and collaborations with colleagues and coauthors, many of
whose works are cited in the references.

\Needspace{8\baselineskip}
No AI tools were used in preparing the earlier lecture notes.

In preparing the present manuscript, the authors used
OpenAI's ChatGPT extensively for mathematical discussion
and exploration. This included assistance in the further
development and verification of several arguments whose
initial ideas and techniques originated with the authors.
It was also used to refine proofs, check calculations,
search the literature, and prepare, review, and proofread
the manuscript.

The authors take full responsibility for the mathematical
content of the manuscript and its presentation.

\begingroup
\fontsize{9.5}{11}\selectfont

\endgroup

\Needspace{140pt}
\medskip
\begingroup
\small
\printauthor{Rodrigo Ba\~nuelos}
  {Department of Mathematics, Purdue University, 150 N. University Street,\\
   West Lafayette, IN 47907, USA}
  {banuelos@purdue.edu}
\printauthor{Adam Os\k{e}kowski}
  {Faculty of Mathematics, Informatics and Mechanics, University of Warsaw,\\
   Banacha 2, 02-097 Warsaw, Poland}
  {A.Osekowski@mimuw.edu.pl}
\endgroup
\end{document}